\documentclass[11pt,a4paper]{article}

\usepackage[margin=23mm]{geometry}
\usepackage{microtype}
\usepackage{mathtools,amssymb,amsthm}
\usepackage{booktabs,array}
\usepackage{float}
\numberwithin{equation}{section}

\usepackage[numbers,sort&compress]{natbib}
\usepackage[colorlinks=true,linkcolor=black,citecolor=blue,urlcolor=black]{hyperref}
\usepackage[nameinlink,noabbrev]{cleveref}
\newcommand{\paperkeywords}{nonconvex optimization, box constraints, oracle complexity,
  \mbox{second-order information}, first-order stationarity}
\hypersetup{bookmarksdepth=2,bookmarksnumbered=true,bookmarksopen=true,bookmarksopenlevel=2}
\hypersetup{pdftitle={Deterministic Query Complexity for Box-Constrained First-Order Stationarity in Fixed Dimension with an Exact Second-Order Oracle},pdfauthor={Yuwen Sun and Chenglong Bao}}
\hypersetup{pdfkeywords={\paperkeywords}}
\newtheorem{theorem}{Theorem}[section]
\newtheorem{lemma}[theorem]{Lemma}
\newtheorem{proposition}[theorem]{Proposition}
\theoremstyle{definition}
\newtheorem*{definition}{Definition}
\theoremstyle{plain}
\AddToHook{env/lemma/begin}{\crefalias{theorem}{lemma}}
\AddToHook{env/proposition/begin}{\crefalias{theorem}{proposition}}

\title{\large Deterministic Query Complexity for Box-Constrained First-Order Stationarity\\
in Fixed Dimension with an Exact Second-Order Oracle}
\author{%
  \setcounter{footnote}{1}%
  Yuwen Sun\thanks{Qiuzhen College, Tsinghua University, Beijing, China
    (\href{mailto:sunyw24@mails.tsinghua.edu.cn}{\texttt{sunyw24@mails.tsinghua.edu.cn}}).}
  \and
  Chenglong Bao\thanks{Corresponding author. Yau Mathematical Sciences Center, Tsinghua University,
    Beijing, China, and Beijing Institute of Mathematical Sciences and
    Applications, Beijing, China (\href{mailto:clbao@tsinghua.edu.cn}{\texttt{clbao@tsinghua.edu.cn}}).}%
}
\date{}

\begin{document}
\maketitle
\vspace{-2\baselineskip}
\begin{abstract}
For an integer $d\ge1$ and $L,\epsilon>0$, we study the problem of finding an
$\epsilon$-approximate first-order stationary point of a function $f$ with an
$L$-Lipschitz Hessian on $[0,1]^d$. That is, we seek a point $\boldsymbol{x}$ in the cube at which
the distance from $-\nabla f(\boldsymbol{x})$ to the normal cone at $\boldsymbol{x}$ is at most $\epsilon$.
Each query at $\boldsymbol{y}\in[0,1]^d$ returns the exact triple $(f(\boldsymbol{y}),\nabla f(\boldsymbol{y}),\nabla^2 f(\boldsymbol{y}))$.
The deterministic query complexity is the smallest integer $k$ such that a single
deterministic algorithm can find such a point for every function in this class using at most $k$ queries.
Let $\lambda\coloneqq L\epsilon^{-1}$.
As $\lambda\to\infty$ with $d$ fixed, the deterministic query
complexity is, up to positive constant factors depending only on $d$,
$\log\lambda$ for $d=1$, $\lambda^{1/3}$ for $d=2$, and
$\lambda^{3(d-1)/(2(d+2))}$ for $d\ge3$.
A single subdivision algorithm attains the upper bounds in all dimensions.
\end{abstract}

{\small
  \vspace{1.5\baselineskip}
  \setlength{\leftskip}{1.2em}
  \setlength{\rightskip}{1.2em plus 1fil}
  \noindent\textbf{Keywords.}\hspace{.75em}\paperkeywords\par}

{\setlength{\parskip}{0.35em}\tableofcontents}

\setlength{\parskip}{3pt plus 1pt minus 1pt}
\section{Introduction}
\label{sec:introduction}

Let $\mathcal{X}\subseteq\mathbb{R}^d$ be nonempty, closed, and convex, and let $f$ be a $C^p$ function on an open neighborhood of $\mathcal{X}$ for some integer $p\ge1$. We consider the constrained optimization problem
\[
    \min_{\boldsymbol{x}\in \mathcal{X}}f(\boldsymbol{x}).
\]
We use the Euclidean inner product, norm, and distance unless specified otherwise. Complexity analyses of nonconvex problems with convex constraints use several measures of first-order stationarity~\cite{cartis2012convex,birgin2018active,amaral2022coordinate}. To state our criterion, we define the normal cone at $\boldsymbol{x}\in \mathcal{X}$ by
\[
    N_{\mathcal{X}}(\boldsymbol{x})\coloneqq\{\boldsymbol{n}\in\mathbb{R}^d:\langle \boldsymbol{n},\boldsymbol{y}-\boldsymbol{x}\rangle\le0\ \text{for every }\boldsymbol{y}\in \mathcal{X}\}.
\]
Given $\epsilon>0$, our goal is to find an $\epsilon$-approximate first-order Karush--Kuhn--Tucker (KKT) point, that is,
\[
    \boldsymbol{x}\in \mathcal{X}\quad\text{s.t.}\quad \operatorname{dist}(-\nabla f(\boldsymbol{x}),N_{\mathcal{X}}(\boldsymbol{x}))\le\epsilon.
\]
We call the distance in this condition the stationarity residual on $\mathcal{X}$. The algorithm learns about $f$ only through oracle queries. Depending on the information model, a query at $\boldsymbol{x}$ returns $f(\boldsymbol{x})$, derivatives of specified orders at $\boldsymbol{x}$, or both. We measure query complexity by the number of queries needed to find an $\epsilon$-KKT point. We focus on deterministic algorithms for box-constrained problems in fixed dimension.

The complexity bounds in this background discussion are stated up to positive constant factors for sufficiently small $\epsilon$, with the stated regularity and initial-gap parameters fixed. Unless otherwise stated, these factors are absolute when the dimension is not fixed and depend only on $d$ when the dimension is fixed. We use $\log$ for the logarithm to base $\mathrm{e}$ unless another base is specified.

For unconstrained problems, we first review upper bounds valid in every dimension and lower bounds that allow the dimension to grow. For $L_1,\Delta>0$ and $f:\mathbb{R}^d\to\mathbb{R}$ with an $L_1$-Lipschitz gradient and $f(\boldsymbol{x}_0)-\inf f\le\Delta$, gradient descent finds $\|\nabla f(\boldsymbol{x})\|\le\epsilon$ with gradient-query upper bound $\Delta L_1\epsilon^{-2}$, as reviewed by Carmon et al.~\cite{carmon2021firstorder}. Carmon et al.~\cite{carmon2020lower} prove a matching lower bound for deterministic algorithms querying $(f(\boldsymbol{x}),\nabla f(\boldsymbol{x}))$, when the dimension is allowed to grow. First-order methods can exploit additional smoothness to improve on this rate~\cite{carmon2017convex,marumo2024parameterfree,marumo2025universal}. For $L_2>0$, with both an $L_1$-Lipschitz gradient and an $L_2$-Lipschitz Hessian and the same initial-gap bound, the restarted accelerated gradient method of Li and Lin~\cite{li2022restarted} has the gradient-query upper bound $\Delta L_1^{1/2}L_2^{1/4}\epsilon^{-7/4}$ for the same target.

For second-order methods, we distinguish worst-case iteration bounds~\cite{cartis2011adaptive,curtis2017trust,royer2018linesearch} from bounds on oracle queries. For $f:\mathbb{R}^d\to\mathbb{R}$ with an $L_2$-Lipschitz Hessian and $f(\boldsymbol{x}_0)-\inf f\le\Delta$, Nesterov and Polyak~\cite{nesterov2006cubic} prove that cubic regularization finds $\|\nabla f(\boldsymbol{x})\|\le\epsilon$ with query upper bound $\Delta L_2^{1/2}\epsilon^{-3/2}$, using function values, gradients, and Hessians. Under these conditions, Carmon et al.~\cite{carmon2020lower} establish the matching lower bound $\Delta L_2^{1/2}\epsilon^{-3/2}$ for deterministic algorithms whose queries return the function value and derivatives of every order. Their hard instances have dimension growing with $\epsilon^{-1}$. With gradient and Hessian queries counted separately, Adil et al.~\cite{adil2025balancing} obtain the same stationarity target using one exact Hessian query and a gradient-query upper bound of $\Delta^{3/2}L_2^{3/4}\epsilon^{-9/4}$ times a polynomial in $\log(\epsilon^{-1})$.
How many queries are needed if the dimension stays fixed as $\epsilon$ tends~to~zero?

Even in one dimension, the answer for unconstrained problems depends on what the oracle returns. For $f:\mathbb{R}\to\mathbb{R}$ with a $1$-Lipschitz derivative and $f(0)-\inf f\le1$, Chewi et al.~\cite{chewi2023onedimensional} show that the optimal deterministic query counts for finding $|f'(x)|<\epsilon$ are $\epsilon^{-2}$ with derivative-only queries and $\log(\epsilon^{-1})$ with function-value and derivative queries. Fix $p\ge1$, $\beta_p\in(0,1]$, and $L_p,\Delta>0$. For $f\in C^p(\mathbb{R})$ with $f(0)-\inf f\le\Delta$ and
\[
    |f^{(p)}(x)-f^{(p)}(y)|\le L_p|x-y|^{\beta_p}
    \qquad\text{for all }x,y\in\mathbb{R},
\]
Zhou and Suzuki~\cite{zhou2026onedimensional} obtain a deterministic function-value query upper bound $\log(\epsilon^{-1})$ for the same target. Under simultaneous H\"older bounds with fixed $L_r>0$ and $\beta_r\in(0,1]$ for every derivative order $1\le r\le p$, their matching lower bound holds for deterministic algorithms using queries returning $(f(x),f'(x),\ldots,f^{(p)}(x))$. The constant factors in these two bounds depend only on $p$ and the H\"older exponents. In dimension two, the construction of Kontogiannis et al.~\cite{kontogiannis2024secondorder} gives a deterministic query lower bound $\epsilon^{-1}$ for finding $\|\nabla f(\boldsymbol{x})\|\le\epsilon$ on $\mathbb{R}^2$, with $|f|\le1$ and Lipschitz constants of $f,\nabla f,\nabla^2f$ bounded by one, using exact function-value, gradient, and Hessian queries.

For box-constrained problems in fixed dimension, Vavasis~\cite{vavasis1993blackbox} studies functions $f$ on $[0,1]^d$ whose gradient is $L_1$-Lipschitz in the $\ell_\infty$ norm, using queries returning $(f(\boldsymbol{x}),\nabla f(\boldsymbol{x}))$. For every fixed $d\ge2$, the deterministic upper bound for finding a point satisfying the coordinatewise $\epsilon$-KKT conditions is $(L_1\epsilon^{-1})^{2d/(d+2)}$. Here $\boldsymbol{x}\in[0,1]^d$ satisfies the coordinatewise conditions if and only if, for every $i\in\{1,\ldots,d\}$, $\frac{\partial f}{\partial x_i}(\boldsymbol{x})\le\epsilon$ whenever $x_i>0$ and $\frac{\partial f}{\partial x_i}(\boldsymbol{x})\ge-\epsilon$ whenever $x_i<1$. In~dimension two with $L_1=1$, the path construction gives the lower bound~$\epsilon^{-1/2}$. Using function-value queries, Bubeck and Mikulincer~\cite{bubeck2024trap} develop gradient flow trapping on $[0,1]^2$ for functions with a $1$-Lipschitz gradient, obtaining the upper bound $\bigl(\epsilon^{-1}\log(\epsilon^{-1})\bigr)^{1/2}$ for an $\epsilon$-KKT point. For every fixed $d\ge2$, Hollender and Zampetakis~\cite{hollender2025stationary} obtain the function-value query upper bound $(L_1\epsilon^{-1})^{(d-1)/2}$ under an $L_1$-Lipschitz gradient on $[0,1]^d$.

Higher-order models offer one way to exploit additional smoothness in both unconstrained and constrained optimization~\cite{birgin2017highorder,martinez2017regularization,cartis2020sharp}. In fixed dimension, Zhou et al.~\cite{zhou2026higherordertrapping} use only function values in their deterministic trapping method for lower-bounded $C^p(\mathbb{R}^d)$ functions whose $p$th derivative is H\"older continuous. For optimization over $[0,1]^d$ with an $L_2$-Lipschitz Hessian, they obtain the total-query upper bound $(L_2\epsilon^{-1})^{(d-1)/3}$ for each fixed $d\ge2$. Let $\operatorname{proj}_{[0,1]^d}$ denote Euclidean projection and fix $\gamma>0$ independently of $\epsilon$. Their stationarity criterion for $\boldsymbol{x}\in[0,1]^d$ is $\|\boldsymbol{x}-\operatorname{proj}_{[0,1]^d}(\boldsymbol{x}-\gamma\nabla f(\boldsymbol{x}))\|_2\le\gamma\epsilon$. For the point $\boldsymbol{z}$ returned by their algorithm, the proof of~\mbox{\cite[Lemma~3.9]{zhou2026higherordertrapping}} also gives $\operatorname{dist}(-\nabla f(\boldsymbol{z}),N_{[0,1]^d}(\boldsymbol{z}))\le 7\epsilon/8$.

An upper bound based on function values alone does not determine how many queries are necessary when derivatives are also available. We seek matching upper and lower bounds for deterministic $\epsilon$-KKT search on the unit cube in each fixed dimension. Given $L>0$, we study functions $f$ that are twice continuously differentiable on an open neighborhood of $\mathcal{Q}_d\coloneqq[0,1]^d$ and have an $L$-Lipschitz Hessian on $\mathcal{Q}_d$. Each query at $\boldsymbol{x}\in \mathcal{Q}_d$ returns the exact triple $(f(\boldsymbol{x}),\nabla f(\boldsymbol{x}),\nabla^2f(\boldsymbol{x}))$. A deterministic algorithm must return $\boldsymbol{x}\in \mathcal{Q}_d$ satisfying $\operatorname{dist}(-\nabla f(\boldsymbol{x}),N_{\mathcal{Q}_d}(\boldsymbol{x}))\le\epsilon$ for every function in this class. We let $\epsilon\to0$ with $d,L$ fixed and write $\lambda\coloneqq L\epsilon^{-1}$. Section~\ref{sec:problem-setup} defines the algorithm class and the complexity measure.

\paragraph{Our contributions.}
For each fixed $d$, our upper and lower bounds on deterministic query complexity match up to positive constant factors as $\lambda\to\infty$. These factors and the threshold for $\lambda$ depend only on $d$. A single subdivision algorithm attains these upper bounds.
We have formally verified \Cref{result:deterministic-complexity} in Lean~4.
The source code is available in the supplementary material.
\begin{itemize}
    \item For $d=1$, the complexity is of order $\log\lambda$. Our algorithm reduces to bisection. Specializing the function-value algorithm in~\cite[Theorem~3.1]{zhou2026higherordertrapping} to $[0,1]$ gives an upper bound of the same order. For the lower bound, we construct functions with pairwise disjoint sets of $\epsilon$-KKT points. Each query has at most three possible answers on this family.
    \item For $d=2$, the complexity is of order $\lambda^{1/3}$. Function values alone suffice for an upper bound of this order~\cite[Theorem~3.1]{zhou2026higherordertrapping}. Our second-order algorithm samples the parts of the square that may become new boundary edges finely enough to skip descent. For the lower bound, we construct a $C^3$ function along a planar path. Its gradient norm is bounded away from zero outside a square centered at the endpoint.
    \item For fixed $d\ge3$, the complexity is of order $\lambda^{3(d-1)/(2(d+2))}$. We choose the mesh size to balance the upper bounds on sampling and descent queries. For the lower bound, we connect selected grid locations in a prescribed order while preserving earlier answers.
\end{itemize}

\paragraph{Method overview.}
For the upper bounds, we adapt subdivision methods for box-constrained search~\cite{bubeck2024trap,hollender2025stationary}. A cut can remove feasible descent directions and lower the stationarity residual on a new facet. We penalize distance from a reference point in the current cube. Wherever the residual is smaller on this cube than on $\mathcal{Q}_d$, the penalized objective must be higher than at the reference point. This invariant and a bound on the penalty weight let us stop once the cube is small enough. We use quadratic Taylor models built from the samples to bound the penalized objective from below on the sections where the cube may be cut. Adding a tolerance to this bound gives the threshold for preserving the invariant under a cut. If necessary, we take cubic regularization steps until the threshold is met or we find an $\epsilon$-KKT point.

For the one-dimensional lower bound, we count the query histories needed to distinguish the inputs. For $d\ge2$, we answer adaptive queries up to a prescribed limit. We reserve one test for the output, which the algorithm may not have queried. Each extended history is consistent with a function in our class for which the $\epsilon$-KKT condition fails at every queried point and at the output. In the plane, we build on~\cite{vavasis1993blackbox,bubeck2024trap} and extend the grid path only as needed to answer queries, leaving many possible endpoints. For $d\ge3$, a grid location may be queried before we know whether a connection will pass through it. We answer using a common background function and retain enough entrance and exit choices for later connections.

\paragraph{Notation.}
We write $\mathbb{Z}$ and $\mathbb{R}$ for the integers and real numbers, and $\mathbb{Z}_{\ge0}$ and $\mathbb{Z}_{\ge1}$ for the nonnegative and positive integers, respectively.

For $\boldsymbol{x}\in\mathbb{R}^d$ we write $\|\boldsymbol{x}\|\coloneqq\|\boldsymbol{x}\|_2=(\sum_{i=1}^d x_i^2)^{1/2}$ and $\|\boldsymbol{x}\|_\infty\coloneqq\max_{1\le i\le d}|x_i|$. We write $\langle \boldsymbol{x},\boldsymbol{y}\rangle$ for the Euclidean inner product and $\|T\|_{\mathrm{op}}\coloneqq\sup_{\|\boldsymbol{x}\|=1}\|T\boldsymbol{x}\|$ for the induced operator norm.
We write $\boldsymbol{e}_i$ for the $i$th coordinate unit vector, $\#\mathcal S_{\mathrm{fin}}$ for the cardinality of a finite set $\mathcal S_{\mathrm{fin}}$, and $\sqcup$ for disjoint union. A box in $\mathbb{R}^d$ is a set of the form $\prod_{i=1}^d[a_i,b_i]$, where $a_i\le b_i$ for every $i\in\{1,\ldots,d\}$. For $\boldsymbol{x}\in\mathbb{R}^d$ and $r>0$, we denote the open ball by $B(\boldsymbol{x},r)\coloneqq \{\boldsymbol{y}\in\mathbb{R}^d:\|\boldsymbol{y}-\boldsymbol{x}\|<r\}$. For a real function $g_{\mathrm{aux}}$ on a nonempty set $\mathcal K$, $\operatorname*{arg\,min}_{\boldsymbol{x}\in \mathcal K}g_{\mathrm{aux}}(\boldsymbol{x})$ denotes its set of minimizers on $\mathcal K$.

For real-valued functions $u,v$ with $v\ge0$, we write $u=O_d(v)$ if there exists $C_d>0$ such that $|u|\le C_d v$ throughout the stated range.
For $u,v\ge0$, we write $u=\Omega_d(v)$ if there exists $c_d>0$ such that $u\ge c_d v$ throughout that range, and $u=\Theta_d(v)$ if both bounds hold.
The constants and any asymptotic threshold depend only on $d$. Other subscripts likewise specify the allowed dependence. In complexity bounds without subscripts, constants and thresholds are absolute. In other estimates without subscripts, they may depend only on the parameters held fixed for that estimate.
For eventually positive $v$, we write $u=o(v)$ if $u/v\to0$ in the stated limit. Uniformity in a parameter requires the same constants and thresholds for all its allowed values.
Generic constants $c,C$ may change between estimates. Constants chosen within a construction remain fixed throughout that construction.

Recall that $\mathcal{Q}_d\coloneqq[0,1]^d$ and, for $L,\epsilon>0$, $\lambda\coloneqq L\epsilon^{-1}$. When the dimension is fixed, we write $\mathcal{Q}\coloneqq \mathcal{Q}_d$. For a twice continuously differentiable function on a neighborhood of $\mathcal{Q}_d$, we set
\[
    \operatorname{Lip}_{\mathcal{Q}_d}(\nabla^2f)\coloneqq
    \sup_{\substack{\boldsymbol{x},\boldsymbol{y}\in \mathcal{Q}_d\\\boldsymbol{x}\ne \boldsymbol{y}}}
    \frac{\|\nabla^2f(\boldsymbol{x})-\nabla^2f(\boldsymbol{y})\|_{\mathrm{op}}}{\|\boldsymbol{x}-\boldsymbol{y}\|}.
\]
We use the same notation on other sets with the supremum taken over distinct points of the indicated set.
We write $\mathrm D^j V$ for the $j$th derivative of a map $V$ as a multilinear map, with the norm induced by the Euclidean norms, and set $\mathrm D^0V\coloneqq V$.

\section{Problem formulation and main theorem}
\label{sec:problem-setup}

Given $d\in\mathbb{Z}_{\ge1}$ and $\epsilon>0$, we consider
\[
    \min_{\boldsymbol{x}\in \mathcal{Q}_d}f(\boldsymbol{x}),\qquad \mathcal{Q}_d=[0,1]^d.
\]
The goal is to find an $\epsilon$-KKT point, that is,
\[
    \boldsymbol{x}\in \mathcal{Q}_d \quad \text{s.t.}\quad
    \chi_f(\boldsymbol{x})\coloneqq\operatorname{dist}(-\nabla f(\boldsymbol{x}),N_{\mathcal{Q}_d}(\boldsymbol{x}))
    =\inf_{\boldsymbol{n}\in N_{\mathcal{Q}_d}(\boldsymbol{x})}\|-\nabla f(\boldsymbol{x})-\boldsymbol{n}\|\le\epsilon.
\]
We call $\chi_f(\boldsymbol{x})$ the stationarity residual of $f$ at $\boldsymbol{x}$ on $\mathcal{Q}_d$.

\subsection{Objective class and stationarity residual}
\label{sec:first-order-condition}

At the boundary of the cube, a coordinate equal to zero can increase but cannot
decrease. We first specify the regularity required of the objective and then
express the stationarity residual in coordinates to account for the boundary restrictions.

\pagebreak[2]
\begin{definition}[Admissible objective functions]
For $L>0$, the class $\mathcal F_{d,L}$ consists of all real-valued functions $f$ satisfying the following two conditions.
\begin{enumerate}
    \item $f$ is defined and twice continuously differentiable on an open neighborhood of $\mathcal{Q}_d$.
    \item The Hessian satisfies
          \begin{equation}
              \|\nabla^2f(\boldsymbol{x})-\nabla^2f(\boldsymbol{y})\|_{\mathrm{op}}
              \le L\|\boldsymbol{x}-\boldsymbol{y}\|\qquad\text{for all }\boldsymbol{x},\boldsymbol{y}\in \mathcal{Q}_d.
              \label{eq:hessian-lipschitz-condition}
          \end{equation}
\end{enumerate}
\end{definition}

Let $\boldsymbol{x}\in \mathcal{Q}_d$ and $i\in\{1,\ldots,d\}$. Write $\nabla_i f(\boldsymbol{x})$ for the $i$th component of $\nabla f(\boldsymbol{x})$ and define the residual vector $G_f(\boldsymbol{x})$ by
\begin{equation}
    [G_f(\boldsymbol{x})]_i\coloneqq
    \begin{cases}
        \min\{0,\nabla_i f(\boldsymbol{x})\}, & x_i=0,   \\
        \nabla_i f(\boldsymbol{x}),           & 0<x_i<1, \\
        \max\{0,\nabla_i f(\boldsymbol{x})\}, & x_i=1.
    \end{cases}
    \label{eq:residual-components}
\end{equation}

To express the output condition in coordinates, we need to
relate the norm of $G_f(\boldsymbol{x})$ to the distance from
$-\nabla f(\boldsymbol{x})$ to the normal cone. The next lemma
also establishes the existence of an $\epsilon$-KKT point.

\begin{lemma}\label{result:residual-and-optimality}
Let $f\in\mathcal F_{d,L}$. Then
\[
    \chi_f(\boldsymbol{x})=\|G_f(\boldsymbol{x})\|
    \qquad\text{for all }\boldsymbol{x}\in\mathcal{Q}_d.
\]
In particular, the output condition is $\|G_f(\boldsymbol{x})\|\le\epsilon$.
Moreover, $f$ attains a minimum on $\mathcal{Q}_d$, and every
$\boldsymbol{x}_*\in\operatorname*{arg\,min}_{\boldsymbol{x}\in \mathcal{Q}_d}f(\boldsymbol{x})$ satisfies
\[
    G_f(\boldsymbol{x}_*)=0,\qquad \chi_f(\boldsymbol{x}_*)=0.
\]
\end{lemma}

Appendix~\ref{app:box-model-estimates} proves
\Cref{result:residual-and-optimality}. Given the
gradient at a proposed point, we can now check the
output condition. The question that remains is how
many queries are needed to find a point satisfying it.

\subsection{Deterministic query model}
\label{sec:function-class-and-oracle}

At each stage a deterministic algorithm must either return a point or choose where to
query the exact second-order oracle. To measure the cost of an execution, we distinguish
calls to the oracle from computations on the given parameters, the points already queried
and the answers at those points.

\begin{definition}[Deterministic algorithms and query cost]
The class $\mathcal A^{\mathrm{det}}_{d,L,\epsilon}$ consists of deterministic algorithms specified by the following data and rules.
\begin{enumerate}
    \item \textbf{Input.} The algorithm is given $d\in\mathbb{Z}_{\ge1}$ and $L,\epsilon>0$.

    \item \textbf{Oracle access.} Write $\mathcal L(\mathbb{R}^d,\mathbb{R}^d)$ for the space of linear maps from $\mathbb{R}^d$ to itself. Let $\mathcal Y_d\coloneqq\mathbb{R}\times\mathbb{R}^d\times\mathcal L(\mathbb{R}^d,\mathbb{R}^d)$ be the ambient space for oracle answers. The unknown function $f\in\mathcal F_{d,L}$ is accessed only through the oracle
          \[
              \operatorname{Oracle}_f(\boldsymbol{x})\coloneqq\bigl(f(\boldsymbol{x}),\nabla f(\boldsymbol{x}),\nabla^2f(\boldsymbol{x})\bigr),
              \qquad \boldsymbol{x}\in \mathcal{Q}_d.
          \]
          Each query at $\boldsymbol{x}$ returns the exact triple $\operatorname{Oracle}_f(\boldsymbol{x})$.

    \item \textbf{State, transition, and execution.} An algorithm $\mathsf{A}$ consists of a state set $\mathcal{S}_{\mathsf{A}}$, an initial state $s_{\mathsf{A}}^0\in \mathcal{S}_{\mathsf{A}}$, and an arbitrary total transition map
          \[
              \delta_{\mathsf{A}}:\mathcal{S}_{\mathsf{A}}\to \mathcal{Q}_d\sqcup\bigl(\mathcal{Q}_d\times(\mathcal Y_d\to \mathcal{S}_{\mathsf{A}})\bigr).
          \]
          The state set $\mathcal{S}_{\mathsf{A}}$, initial state $s_{\mathsf{A}}^0$, and transition map $\delta_{\mathsf{A}}$ may depend on $d,L,\epsilon$ but are fixed independently of the unknown function $f$.

          Execution starts at $s_{\mathsf{A}}^0$. For $s\in \mathcal{S}_{\mathsf{A}}$, the two summands correspond to the actions
          \[
              \begin{gathered}
                  \delta_{\mathsf{A}}(s)=\operatorname{stop}(\boldsymbol{x})
                  \qquad \text{with output }\boldsymbol{x}\in \mathcal{Q}_d,\\
                  \delta_{\mathsf{A}}(s)=\operatorname{query}(\boldsymbol{q}_s,\tau_s)
                  \qquad \text{with next state }\tau_s\bigl(\operatorname{Oracle}_f(\boldsymbol{q}_s)\bigr).
              \end{gathered}
          \]
          In the second case, $s$ determines both $\boldsymbol{q}_s\in \mathcal{Q}_d$ and $\tau_s:\mathcal Y_d\to \mathcal{S}_{\mathsf{A}}$ before the oracle answer is received.

          Each query counts once, including repetitions. All internal computations have zero query cost and may depend on $f$ only through the oracle answers received so far.

    \item \textbf{Exact auxiliary minimization.} In particular, the following operation has zero query cost. Let $m_{\mathrm{aux}}\in\mathbb{Z}_{\ge1}$, let $\mathcal K\subseteq\mathbb{R}^{m_{\mathrm{aux}}}$ be nonempty and compact, and let $g_{\mathrm{aux}}:\mathcal K\to\mathbb{R}$ be continuous. The description of $\mathcal K$ must be explicit and may depend on $f$ only through previous oracle answers. An explicit formula for $g_{\mathrm{aux}}$ must be given using only the known parameters, query points, and previous oracle answers. The algorithm may obtain
          \[
              \boldsymbol{x}_{\mathrm{aux}}\in\operatorname*{arg\,min}_{\boldsymbol{x}\in \mathcal K}g_{\mathrm{aux}}(\boldsymbol{x}),\qquad
              g_{\mathrm{aux}}(\boldsymbol{x}_{\mathrm{aux}})=\min_{\boldsymbol{x}\in \mathcal K}g_{\mathrm{aux}}(\boldsymbol{x})
          \]
          exactly. If there are multiple minimizers, the algorithm selects $\boldsymbol{x}_{\mathrm{aux}}$ according to a fixed deterministic rule depending only on the available information.
\end{enumerate}
\end{definition}

For a lower bound, we need to compare executions on different functions that give the same
answers at the points queried so far. We will also compare direct access to a function
with a procedure that supplies its answers using another oracle. In both comparisons, the
relevant data are the successive query points and the answers returned there.

\begin{definition}[Query histories and oracle simulation]
For an execution of $\mathsf{A}\in\mathcal A^{\mathrm{det}}_{d,L,\epsilon}$ on $f\in\mathcal F_{d,L}$, the history after $k\in\mathbb{Z}_{\ge0}$ queries at $\boldsymbol{x}^{[1]},\ldots,\boldsymbol{x}^{[k]}$ is $\bigl((\boldsymbol{x}^{[i]},\operatorname{Oracle}_f(\boldsymbol{x}^{[i]}))\bigr)_{i=1}^k$. A history at which the algorithm stops is terminal.

An oracle simulation computes $\operatorname{Oracle}_f(\boldsymbol{x})$ at each requested point from the stated known data and explicitly counted queries to another oracle. All answers in a simulated execution must agree with the oracle of a single function $f$ in the stated class.
\end{definition}

\begin{lemma}\label{result:deterministic-histories}
Consider two executions of the same algorithm $\mathsf{A}\in\mathcal A^{\mathrm{det}}_{d,L,\epsilon}$ on $f,g\in\mathcal F_{d,L}$ with the same input parameters. Fix $k\in\mathbb{Z}_{\ge0}$ such that both executions make at least $k$ queries. Denote the query sequences by $(\boldsymbol{x}^{[i]})_{i=1}^k,(\boldsymbol{y}^{[i]})_{i=1}^k$ and the states after these queries by $s_f^k,s_g^k$, respectively. Then
\[
    \bigl((\boldsymbol{x}^{[i]},\operatorname{Oracle}_f(\boldsymbol{x}^{[i]}))\bigr)_{i=1}^k
    =\bigl((\boldsymbol{y}^{[i]},\operatorname{Oracle}_g(\boldsymbol{y}^{[i]}))\bigr)_{i=1}^k
    \quad\Longrightarrow\quad s_f^k=s_g^k .
\]
When the histories agree, the next queries agree or both executions stop with the same output.

A simulation agreeing with the oracle of a single admissible $f$ gives the same queries and stopping decision as direct access to $f$, with the same output in case of stopping. For an algorithm correct on every admissible input, the output at a terminal history must be valid for every admissible input consistent with that history.
\end{lemma}

Appendix~\ref{app:box-model-estimates} proves \Cref{result:deterministic-histories}. Its
last assertion is particularly useful when the algorithm returns a point it has never
queried. To rule out that output, we look for an admissible function that agrees with
every answer in the terminal history and for which the proposed point fails the output
condition.

\paragraph{Selection conventions.}
For our constructions, we fix in advance how to
choose a point when an auxiliary function has
several minimizers and how to select an entry
when several members of a finite list qualify.

\begin{enumerate}
    \item \textbf{Auxiliary minimizers.} For $\mathcal K,g_{\mathrm{aux}}$ as in the exact minimization rule, use lexicographic order on the coordinates. Set
          \[
              \mathcal K_0\coloneqq\operatorname*{arg\,min}_{\boldsymbol{x}\in \mathcal K}g_{\mathrm{aux}}(\boldsymbol{x}),\qquad
              \mathcal K_i\coloneqq\left\{\boldsymbol{x}\in \mathcal K_{i-1}:x_i=\min_{\boldsymbol{y}\in \mathcal K_{i-1}}y_i\right\}
              \quad(1\le i\le m_{\mathrm{aux}}).
          \]
          Choose $\boldsymbol{x}_{\mathrm{aux}}\in \mathcal K_{m_{\mathrm{aux}}}$.

    \item \textbf{Finite lists.} For $N\in\mathbb Z_{\ge1}$, fix the indexing of $(A_j)_{j=1}^N$ before selection. Given a nonempty set of entries $\mathcal B_{\mathrm{sel}}\subseteq\{A_1,\ldots,A_N\}$, choose $A_{j_*}$ with
          \[
              j_*\coloneqq\min\{j\in\{1,\ldots,N\}:A_j\in\mathcal B_{\mathrm{sel}}\}.
          \]
\end{enumerate}

For a finite list the indexing specifies which entry to take when several entries qualify.
In the minimization rule, however, we successively restrict a set of points by minimizing
one coordinate at a time. We need to check that each of these choices is possible and that
the final set contains just one point.

\begin{lemma}\label{result:lexicographic-minimizer}
Let $m_{\mathrm{aux}}\in\mathbb{Z}_{\ge1}$, let $\mathcal K\subseteq\mathbb R^{m_{\mathrm{aux}}}$ be nonempty and compact, and let $g_{\mathrm{aux}}:\mathcal K\to\mathbb R$ be continuous. The sets $\mathcal K_i$ in the selection rule are nonempty and compact for $0\le i\le m_{\mathrm{aux}}$. The set $\mathcal K_{m_{\mathrm{aux}}}$ consists of the unique lexicographically smallest minimizer of $g_{\mathrm{aux}}$ in coordinate order.
\end{lemma}

Appendix~\ref{app:box-model-estimates} proves \Cref{result:lexicographic-minimizer}. We use these selection conventions
for the upper bound. The lower bounds apply to all deterministic choices allowed by the query model.

\subsection{Deterministic query complexity and main theorem}
\label{sec:complexity-conventions}

The points queried by a deterministic algorithm and the number of queries it makes before
stopping may depend on the answers it receives. A worst-case budget must cover all of
these executions. For fixed $d,L,\epsilon$, we seek the smallest such budget under which a
single algorithm can find an $\epsilon$-KKT point for every $f\in\mathcal F_{d,L}$.

\begin{definition}[Worst-case deterministic query complexity]
We set
\[
    T_d^{\mathrm{det}}(\epsilon,L)\coloneqq
    \min\left\{k\in\mathbb{Z}_{\ge0}:
    \begin{array}{c}
        \text{there exists } \mathsf{A}\in\mathcal A^{\mathrm{det}}_{d,L,\epsilon}
        \text{ such that for every } f\in\mathcal F_{d,L},\\
        \mathsf{A}\text{ stops after at most }k\text{ queries to }\operatorname{Oracle}_f\\
        \text{and returns }\boldsymbol{x}\in \mathcal{Q}_d\text{ with }\chi_f(\boldsymbol{x})\le\epsilon
    \end{array}\right\}.
\]
We use the convention $\min\varnothing\coloneqq+\infty$.
\end{definition}

For fixed $d$, the constant $L$ restricts the variation of the Hessian, whereas $\epsilon$
sets the accuracy required of the output. To compare problems with different values of
these parameters, we ask how rescaling the objective affects the stationarity residual,
the answers returned by the oracle and the query count.

\begin{proposition}\label{result:complexity-normalization}
Fix $d\in\mathbb Z_{\ge1}$ and $L,\epsilon>0$. For every real function $f$ twice continuously differentiable on an open neighborhood of $\mathcal{Q}_d$,
\[
    \chi_{\alpha f}(\boldsymbol{x})=\alpha\chi_f(\boldsymbol{x})\quad(\alpha>0,\ \boldsymbol{x}\in \mathcal{Q}_d),\qquad
    f\in\mathcal F_{d,L}\iff f/\epsilon\in\mathcal F_{d,L/\epsilon}.
\]
The deterministic query complexity satisfies
\[
    T_d^{\mathrm{det}}(\epsilon,L)=T_d^{\mathrm{det}}(1,L/\epsilon).
\]
For fixed $d$, it suffices to study $\lambda=L\epsilon^{-1}\to+\infty$ by letting $\epsilon\to0$ for any fixed $L>0$.
\end{proposition}

\pagebreak[2]
Appendix~\ref{app:box-model-estimates} proves \Cref{result:complexity-normalization},
which reduces the dependence on $L$ and $\epsilon$ to their ratio $\lambda$. We can now
ask how the required number of queries grows with $\lambda$ for a fixed dimension. The
\emph{main theorem} gives matching upper and lower bounds and specifies which constants
and thresholds can be chosen independently of $L$ and $\epsilon$.

\begin{theorem}\label{result:deterministic-complexity}
For $d\in\mathbb{Z}_{\ge1}$ and $\lambda>1$, let
\begin{equation}\label{eq:dimension-dependent-rate}
 r_d(\lambda)\coloneqq
 \begin{cases}
 \log\lambda,&d=1,\\
 \lambda^{1/3},&d=2,\\
 \lambda^{3(d-1)/(2(d+2))},&d\ge3.
 \end{cases}
\end{equation}
For each $d$, there exist constants $0<c_d\le C_d<\infty$ and $\lambda_d>1$, depending only on $d$, such that for all $L,\epsilon>0$ with $\lambda=L\epsilon^{-1}\ge\lambda_d$,
\begin{equation}\label{eq:deterministic-query-bounds}
 c_d r_d(\lambda)\le T_d^{\mathrm{det}}(\epsilon,L)\le C_d r_d(\lambda).
\end{equation}
\end{theorem}

We prove the two bounds in \eqref{eq:deterministic-query-bounds} separately.
Section~\ref{sec:main-theorem-and-upper-bound} presents a single algorithm
that attains the upper bound for all $d\ge1$. Appendix~\ref{app:subdivision} proves its
correctness and bounds its query count.
Section~\ref{sec:tests} treats the lower bounds for $d=1$ and $d=2$,
with proofs in Appendix~\ref{app:planar-construction}.
The proof for $d=2$ uses a general criterion for query lower bounds
that we also use for $d\ge3$. Appendix~\ref{app:testing-output}
proves this criterion.

For $d\ge3$, Section~\ref{sec:ordered-boxes} reduces the lower bound
to a local problem and describes the constructions that solve it.
Appendix~\ref{app:local-estimates} supplies the estimates used in
the reduction and the local constructions. Appendix~\ref{app:ordered-boxes} proves the reduction.
Appendix~\ref{app:straight-segments} gives the construction
for $d\ge4$ and Appendix~\ref{app:three-dimensional} for $d=3$.
Appendix~\ref{app:verifying-the-local-requirements} verifies the local
requirements, and Appendix~\ref{app:proof-of-the-main-theorem} combines
the bounds to prove \Cref{result:deterministic-complexity}.
Section~\ref{sec:conclusion} summarizes the results.

\section{Upper bound for \texorpdfstring{$d\ge1$}{d ≥ 1}}
\label{sec:main-theorem-and-upper-bound}

To prove the upper bound in \Cref{result:deterministic-complexity}, we successively shrink
the cube in which we search for a point. The difficulty is to decide when to stop, since a
point that is stationary on a smaller cube need not be stationary on the original cube. We
first develop estimates for checking stationarity on the original cube and then use them
to design the algorithm and bound its query count.

\subsection{Taylor estimates and stationarity on subboxes}
\label{sec:box-estimates}

A single query gives the value, gradient and Hessian at one point. We want to use this
information to estimate the objective and its gradient at other points of the current box.
To understand how the error in the gradient affects the stopping decision, we first
describe stationarity in terms of the directions available at a point of the box.

\begin{definition}[Feasible directions and the residual on a box]
A box $\mathcal{R}=\prod_{i=1}^d[a_i,b_i]$ in $\mathbb{R}^d$ is nondegenerate if and only if $a_i<b_i$ for every $i\in\{1,\ldots,d\}$. For $\boldsymbol{x}\in \mathcal{R}$, a vector $\boldsymbol{w}\in\mathbb{R}^d$ is a feasible direction for $\mathcal{R}$ at $\boldsymbol{x}$ if and only if $\boldsymbol{x}+t\boldsymbol{w}\in \mathcal{R}$ for all sufficiently small $t>0$. For a nondegenerate box $\mathcal{R}$, a point $\boldsymbol{x}\in \mathcal{R}$ and a function $g$ differentiable near $\boldsymbol{x}$, define the stationarity residual on $\mathcal{R}$ by
$\chi_{g,\mathcal{R}}(\boldsymbol{x})\coloneqq\operatorname{dist}(-\nabla g(\boldsymbol{x}),N_{\mathcal{R}}(\boldsymbol{x}))$.
For $f\in\mathcal F_{d,L}$, we use $\chi_{f,\mathcal{Q}}=\chi_f$.
\end{definition}

Fix $f\in\mathcal F_{d,L}$. From a query at $\boldsymbol{x}_{\mathrm{ref}}\in \mathcal{Q}$, we form the quadratic Taylor model
\[
 T_{\boldsymbol{x}_{\mathrm{ref}}}(\boldsymbol{y})\coloneqq f(\boldsymbol{x}_{\mathrm{ref}})+\langle\nabla f(\boldsymbol{x}_{\mathrm{ref}}),\boldsymbol{y}-\boldsymbol{x}_{\mathrm{ref}}\rangle
 +\tfrac12\langle \boldsymbol{y}-\boldsymbol{x}_{\mathrm{ref}},\nabla^2 f(\boldsymbol{x}_{\mathrm{ref}})(\boldsymbol{y}-\boldsymbol{x}_{\mathrm{ref}})\rangle,\qquad \boldsymbol{y}\in\mathbb{R}^d.
\]

We use estimates of function values to compare points before
a cut and estimates of gradients to assess stationarity.
For the latter, we need to know how replacing the objective
by its Taylor model affects the residual on a fixed box.

\pagebreak[2]
\begin{lemma}\label{result:taylor-and-residual-estimates}
For $\boldsymbol{x}_{\mathrm{ref}},\boldsymbol{y}\in \mathcal{Q}$,
\begin{equation}\label{eq:taylor-remainder}
 |f(\boldsymbol{y})-T_{\boldsymbol{x}_{\mathrm{ref}}}(\boldsymbol{y})|\le\frac L6\|\boldsymbol{y}-\boldsymbol{x}_{\mathrm{ref}}\|^3,\qquad
 \|\nabla f(\boldsymbol{y})-\nabla T_{\boldsymbol{x}_{\mathrm{ref}}}(\boldsymbol{y})\|\le\frac L2\|\boldsymbol{y}-\boldsymbol{x}_{\mathrm{ref}}\|^2 .
\end{equation}
Let $\mathcal{R}\subseteq\mathbb{R}^d$ be a nondegenerate box, $\boldsymbol{x}\in\mathcal{R}$, and $g,h$ be differentiable near $\boldsymbol{x}$. Then
\begin{equation}\label{eq:residual-stability}
 |\chi_{g,\mathcal{R}}(\boldsymbol{x})-\chi_{h,\mathcal{R}}(\boldsymbol{x})|\le\|\nabla g(\boldsymbol{x})-\nabla h(\boldsymbol{x})\|.
\end{equation}
Moreover,
\[
 \chi_{g,\mathcal{R}}(\boldsymbol{x})=
 \max\bigl\{-\langle\nabla g(\boldsymbol{x}),\boldsymbol{w}\rangle:
 \|\boldsymbol{w}\|\le1\text{ and }\boldsymbol{x}+t\boldsymbol{w}\in\mathcal{R}\ \text{for all sufficiently small }t>0\bigr\}.
\]
\end{lemma}

Appendix~\ref{app:box-model-estimates} proves \Cref{result:taylor-and-residual-estimates}.
In \eqref{eq:residual-stability} we compare the stationarity residuals of two functions on
the same box. After a cut we face a different question. We keep the function and the point
fixed, but the residual may decrease if the cut removes a direction of descent that was
available on the original cube.

Let $\mathcal{R}\subseteq \mathcal{Q}$ be a nondegenerate subbox. A facet of $\mathcal{R}$ is artificial if its defining endpoint differs from the corresponding endpoint of $\mathcal{Q}$. For $f\in\mathcal F_{d,L}$, let
\[
 \varGamma(\mathcal{R})\coloneqq\{\boldsymbol{y}\in \mathcal{R}:\chi_{f,\mathcal{R}}(\boldsymbol{y})<\chi_f(\boldsymbol{y})\}.
\]

At a point of $\varGamma(\mathcal{R})$, a small residual on the current box alone would
not justify stopping. To guard against this loss of residual, we compare the objective
value at each such point with the value at a queried reference point. The following
invariant takes the distance between the two points into account.

\begin{definition}[Subdivision invariant]
For a queried reference point $\boldsymbol{x}_{\mathrm{ref}}\in \mathcal{R}$ and $a\ge0$, the penalized objective is $f(\boldsymbol{y})+a\|\boldsymbol{y}-\boldsymbol{x}_{\mathrm{ref}}\|$ on $\mathcal{R}$. The invariant is the condition
\begin{equation}\label{eq:subbox-invariant}
 f(\boldsymbol{y})+a\|\boldsymbol{y}-\boldsymbol{x}_{\mathrm{ref}}\|>f(\boldsymbol{x}_{\mathrm{ref}})\qquad\text{for every }\boldsymbol{y}\in\varGamma(\mathcal{R}).
\end{equation}
\end{definition}

The set $\varGamma(\mathcal{R})$ is useful in the analysis, but the stopping decision must
rely on information available to the algorithm. We therefore seek an upper bound on the
residual on the original cube at a minimizer of the model. The bound should depend on the
penalty coefficient and the distance from the point at which the model was formed.

\begin{lemma}\label{result:penalized-model}
Suppose that \eqref{eq:subbox-invariant} holds. Assume further that either $\sigma\ge1$ or both $\sigma=0$ and $\varGamma(\mathcal{R})=\varnothing$. For any
\[
 \boldsymbol{x}_{\mathrm{mod}}\in\operatorname*{arg\,min}_{\boldsymbol{y}\in \mathcal{R}}
 \left\{T_{\boldsymbol{x}_{\mathrm{ref}}}(\boldsymbol{y})+\frac{\sigma L}{6}\|\boldsymbol{y}-\boldsymbol{x}_{\mathrm{ref}}\|^3+a\|\boldsymbol{y}-\boldsymbol{x}_{\mathrm{ref}}\|\right\}
\]
we have
\[
 \begin{gathered}
 f(\boldsymbol{x}_{\mathrm{mod}})+a\|\boldsymbol{x}_{\mathrm{mod}}-\boldsymbol{x}_{\mathrm{ref}}\|+\frac{(\sigma-1)L}{6}\|\boldsymbol{x}_{\mathrm{mod}}-\boldsymbol{x}_{\mathrm{ref}}\|^3\le f(\boldsymbol{x}_{\mathrm{ref}}),\\
 \chi_f(\boldsymbol{x}_{\mathrm{mod}})\le a+\frac{(\sigma+1)L}{2}\|\boldsymbol{x}_{\mathrm{mod}}-\boldsymbol{x}_{\mathrm{ref}}\|^2 .
 \end{gathered}
\]
\end{lemma}

\emph{We outline the proof of \Cref{result:penalized-model}.} For $\sigma\ge1$, we compare the model minimum with the model value at the reference point to rule out a minimizer in $\varGamma(\mathcal{R})$. For $\sigma=0$, the hypothesis already excludes any loss of residual. We can then estimate the original residual using feasible directions on the smaller box. The full proof is in Appendix~\ref{app:box-model-estimates}.

\subsection{Algorithm and query complexity}
\label{sec:subdivision}

Each round begins with a test for approximate stationarity on the original cube. If the
test fails, we need to decide how much to decrease the penalized objective before
shrinking the current cube. To prepare for this decision, we first specify which parts of
the current cube can become new boundary faces and how to divide these regions for
sampling.

\subsubsection*{Cutting sections and cells}
Let $\mathcal{R}=\prod_{i=1}^d[A_i,B_i]\subseteq\mathcal{Q}$ be a cube
of side $r>0$ and center $\boldsymbol{c}$. Put $\xi\coloneqq(d-1)/(6d)$.
The cutting sections are the distinct sets
\[
 \mathcal{S}_{i,\eta}\coloneqq
 \{\boldsymbol{y}\in\mathcal{R}:y_i=c_i+\eta\xi r\},\qquad 1\le i\le d,\quad \eta\in\{-1,1\}.
\]
For $n_{\mathrm{cut}}\in\mathbb{Z}_{\ge1}$, divide each free coordinate
interval into $n_{\mathrm{cut}}$ equal closed subintervals. Choosing one
subinterval per free coordinate gives a cell on the section.
For $d=1$, there is one cell $\{\boldsymbol{c}\}$.

For $d\ge2$, fix in advance a deterministic numbering of the subintervals
on each axis by distinct integers and an order of the free coordinates.
List the cells in lexicographic order of $(i,\eta,\boldsymbol{k})$,
where $\boldsymbol{k}$ lists the subinterval indices in the fixed coordinate order.

On each cell we minimize a Taylor model with the distance penalty.
Adjusting the least of these minima for model error gives a lower bound on
the penalized objective over all cutting sections. We use this bound to decide
when to cut.

\subsubsection*{Subdivision algorithm}
\emph{Input.} $d\in\mathbb{Z}_{\ge1}$, $L,\epsilon>0$, and access to $\operatorname{Oracle}_f$ for $f\in\mathcal{F}_{d,L}$.
Recall that $\lambda=L\epsilon^{-1}$.\newline
\emph{Output.} A point $\boldsymbol{x}\in\mathcal{Q}$ with $\chi_f(\boldsymbol{x})\le\epsilon$.

\emph{Queries.} Start with no stored triples.
$\operatorname{Get}(\boldsymbol{z})$ retrieves the triple at $\boldsymbol{z}$
or, if absent, queries $\operatorname{Oracle}_f(\boldsymbol{z})$ and stores
the answer. Evaluate $f$ and its derivatives only from stored triples.

\emph{Initialization.}
\[
 \mathcal{R}\gets\mathcal{Q},\qquad r\gets1,\qquad a\gets0,\qquad
 \theta\coloneqq\tfrac12+\xi .
\]
In each round use the current endpoints $A_i,B_i$ and center $\boldsymbol{c}$
of $\mathcal{R}$. Apply the conventions of Section~\ref{sec:function-class-and-oracle}
to auxiliary minimizers and to the ordered list of cell indices.
For the current $\mathcal{R}$ and $a$, use the following selection
for $\sigma\in\{0,1,2\}$ and any $\boldsymbol{z}\in\mathcal{R}$
with a stored triple.
\[
 \boldsymbol{p}_\sigma(\boldsymbol{z})\in
 \operatorname*{arg\,min}_{\boldsymbol{y}\in\mathcal{R}}
 \left\{T_{\boldsymbol{z}}(\boldsymbol{y})
 +\frac{\sigma L}{6}\|\boldsymbol{y}-\boldsymbol{z}\|^3
 +a\|\boldsymbol{y}-\boldsymbol{z}\|\right\}.
\]

\begin{enumerate}
\item \textbf{Stopping.}
If $a=0$, set $\boldsymbol{x}_{\mathrm{ref}}\gets\boldsymbol{c}$.
Otherwise retain $\boldsymbol{x}_{\mathrm{ref}}$ from the preceding cut.
\[
 \operatorname{Get}(\boldsymbol{x}_{\mathrm{ref}}),\qquad
 \sigma\gets\mathbf{1}_{\{a>0\}} .
\]
\[
 \text{\bfseries if}\;
 a+\frac{(\sigma+1)L}{2}
 \max_{\boldsymbol{y}\in\mathcal{R}}\|\boldsymbol{y}-\boldsymbol{x}_{\mathrm{ref}}\|^2
 \le\epsilon
 \quad\text{\bfseries then return}\;
 \boldsymbol{p}_\sigma(\boldsymbol{x}_{\mathrm{ref}}).
\]

\item \textbf{Sampling.}
\[
 \begin{gathered}
 t\coloneqq(d\lambda r)^{1/2},\qquad
 \Delta a\coloneqq\frac{3\xi\epsilon r}{4},\qquad
 \delta\coloneqq\frac{(\Delta a)\xi r}{2},\\
 P(\boldsymbol{y})\coloneqq a\|\boldsymbol{y}-\boldsymbol{x}_{\mathrm{ref}}\|,
 \qquad \varPhi(\boldsymbol{y})\coloneqq f(\boldsymbol{y})+P(\boldsymbol{y})
 \qquad(\boldsymbol{y}\in\mathcal{R}).
 \end{gathered}
\]
For $d=1$, take $n_{\mathrm{cut}}=1$. For $d\ge2$, put
\[
 \begin{gathered}
 W_{d-1}(u)\coloneqq u^{\min\{2(d-1)/3,\,3(d-1)/(d+2)\}}
 \qquad(u\ge1),\\
 N_s\coloneqq
 \begin{cases}
  1,&s=1,\\
  2ds^{d-1},&s\ge2
 \end{cases}
 \quad(s\in\mathbb{Z}_{\ge1}),\\
 n_{\mathrm{cut}}\coloneqq
 \max\{s\in\mathbb{Z}_{\ge1}:N_s\le32W_{d-1}(t)\}.
 \end{gathered}
\]
Here $N_s$ allows one sample for $s=1$ and one per cell for $s\ge2$.
Appendix~\ref{app:subdivision-query-count} proves the maximum exists on this branch.
List the cells $(\mathcal{C}_j)_{j=1}^{N_{\mathrm{cell}}}$ in the prescribed order. Set
\[
 \boldsymbol{z}_j\coloneqq
 \begin{cases}
 \boldsymbol{c},&n_{\mathrm{cut}}=1,\\
 \text{the center of }\mathcal{C}_j,&n_{\mathrm{cut}}\ge2.
 \end{cases}
\]
When $n_{\mathrm{cut}}=1$, all cells share the sample at the cube center.
Call $\operatorname{Get}(\boldsymbol{z}_j)$ at each distinct sample point in order
of first occurrence. Only missing triples require new queries. Compute
\[
 \begin{gathered}
 M_j\coloneqq\min_{\boldsymbol{y}\in\mathcal{C}_j}
 \{T_{\boldsymbol{z}_j}(\boldsymbol{y})+P(\boldsymbol{y})\}
 \qquad(1\le j\le N_{\mathrm{cell}}),\\
 j_*\in\operatorname*{arg\,min}_{j\in\{1,\ldots,N_{\mathrm{cell}}\}}M_j,
 \qquad M_*\coloneqq M_{j_*},\\
 \boldsymbol{v}_*\in
 \operatorname*{arg\,min}_{\boldsymbol{y}\in\mathcal{C}_{j_*}}
 \{T_{\boldsymbol{z}_{j_*}}(\boldsymbol{y})+P(\boldsymbol{y})\},
 \qquad \operatorname{Get}(\boldsymbol{v}_*).
 \end{gathered}
\]
\[
 E\coloneqq\frac{L(d-1)^{3/2}r^3}{3n_{\mathrm{cut}}^3},\qquad
 \boldsymbol{x}\gets
 \begin{cases}
 \boldsymbol{x}_{\mathrm{ref}},
   &\varPhi(\boldsymbol{x}_{\mathrm{ref}})\le\varPhi(\boldsymbol{v}_*),\\
 \boldsymbol{v}_*,&\text{otherwise}.
 \end{cases}
\]

\item \textbf{Descent.}
Keep $\boldsymbol{x}_{\mathrm{ref}}$ fixed in $\varPhi$.
\[
 \begin{array}{@{}l@{}}
 \text{\bfseries while}\;\varPhi(\boldsymbol{x})>M_*-E/2+\delta
       \;\text{\bfseries do}\\
 \quad \boldsymbol{x}_{\mathrm{mod}}\gets\boldsymbol{p}_2(\boldsymbol{x})\\
 \quad \operatorname{Get}(\boldsymbol{x}_{\mathrm{mod}})\\
 \quad \text{\bfseries if}\;\chi_f(\boldsymbol{x}_{\mathrm{mod}})\le\epsilon
      \;\text{\bfseries then return}\;\boldsymbol{x}_{\mathrm{mod}}\\
 \quad \boldsymbol{x}\gets\boldsymbol{x}_{\mathrm{mod}}\\
 \text{\bfseries end while}
 \end{array}
\]

\item \textbf{Cut.} For $1\le i\le d$, put
\[
 \mathcal{I}_i\coloneqq
 \begin{cases}
 {[A_i,c_i+\xi r]},
    &\text{if }x_i<c_i\text{ or if }x_i=c_i\text{ and }\nabla_i f(\boldsymbol{x})\ge0,\\
 {[c_i-\xi r,B_i]},&\text{otherwise}.
 \end{cases}
\]
\[
 (\mathcal{R},\boldsymbol{x}_{\mathrm{ref}},r,a)
 \gets\left(\prod_{i=1}^d\mathcal{I}_i,\boldsymbol{x},\theta r,a+\Delta a\right).
\]
Start the next round.
\end{enumerate}

\begin{proposition}\label{result:subdivision-guarantee}
For $d\in\mathbb{Z}_{\ge1}$ and $L,\epsilon>0$, the algorithm of Section~\ref{sec:subdivision} is well defined and terminates on every $f\in\mathcal F_{d,L}$ with an output $\boldsymbol{x}\in \mathcal{Q}_d$ satisfying $\chi_f(\boldsymbol{x})\le\epsilon$. For fixed $d$, its worst-case query count is $O_d(r_d(\lambda))$ as $\lambda\to+\infty$.
\end{proposition}

\emph{We outline the proof of \Cref{result:subdivision-guarantee}.}
We use \Cref{result:penalized-model} to justify stopping on the original cube.
When the stopping test fails, we compare the penalized objective with the lower bound
$M_*-E/2$ on the cutting sections.
Adding the tolerance $\delta$ sets the threshold for a cut that preserves
\eqref{eq:subbox-invariant}.

During descent the Taylor model may be formed at a new point, while progress is measured
relative to the same reference point throughout the round. To apply
\Cref{result:penalized-model} at the new point, we need \eqref{eq:subbox-invariant} with
that point in the role of the reference point. Appendix~\ref{app:box-model-estimates}
explains how the invariant can be transferred from one point to the other.

The cost of a round depends on how finely we sample the cutting sections and how many
descent steps are needed before the cut. In one dimension we bisect the interval. In two dimensions the grid is
fine enough to skip descent. In higher dimensions we balance sampling
and descent costs over the shrinking cubes.
Appendix~\ref{app:subdivision-query-count} proves
\Cref{result:subdivision-guarantee} and the upper bound in
\Cref{result:deterministic-complexity}.

\section{Lower bounds for \texorpdfstring{$d=1$}{d=1} and \texorpdfstring{$d=2$}{d=2}}
\label{sec:tests}

A lower bound must apply to every deterministic choice of queries and stopping rule
allowed by the model. For $d=1$, we count the terminal histories needed to distinguish a
family of inputs. For $d=2$, we study how to answer successive queries while leaving open
the choice of a function on which the algorithm's output fails the stationarity condition.

\subsection{Lower bound for \texorpdfstring{$d=1$}{d=1}}
\label{sec:interval-count}

We seek a family of functions whose sets of valid outputs are pairwise disjoint, while
each query admits at most three distinct oracle answers. To construct such a family, we
vary the interval over which two fixed affine functions are joined. We use the following
function to control the transition between the two affine pieces.
For $t\in[0,1]$, put
\[
 S_3(t)\coloneqq 140\int_0^t v^3(1-v)^3\,\mathrm{d}v
\]
and extend $S_3$ by $0$ to the left and $1$ to the right.

\begin{lemma}\label{result:interval-distinguishability}
Let $L,\epsilon>0$ with $\lambda=L\epsilon^{-1}\ge15360$.
Set $b_{\mathrm{int}}\coloneqq(240\lambda^{-1})^{1/3}$ and
$N\coloneqq\lfloor1/(2b_{\mathrm{int}})\rfloor$.
There exist $f_1,\ldots,f_N\in\mathcal F_{1,L}$ with the following two properties.
\begin{enumerate}
\item The sets $\{x\in[0,1]:\chi_{f_i}(x)\le\epsilon\}$, $1\le i\le N$, are pairwise disjoint.
\item For every $x\in[0,1]$, we have $\#\{\operatorname{Oracle}_{f_i}(x):1\le i\le N\}\le3$.
\end{enumerate}
\end{lemma}

\emph{We outline the proof of the one-dimensional lower bound in
\Cref{result:deterministic-complexity}.} By \Cref{result:interval-distinguishability}, the
sets of valid outputs for distinct members of the family are disjoint. We compare the
number of terminal histories needed to distinguish these inputs with the number possible
when each query has at most three answers. Appendix~\ref{app:interval-family} gives the
construction, proves \Cref{result:interval-distinguishability} and completes the counting
argument.

\subsection{Lower bound for \texorpdfstring{$d=2$}{d=2}}
\label{sec:planar-tests}

We begin with a criterion for query lower bounds that we will also use for $d\ge3$. An
algorithm may return a point it has never queried.
We therefore need to account for the proposed output as well as the
queries, keeping all answers consistent with a single function.
We formulate the criterion on an auxiliary cube in arbitrary dimension.

\begin{definition}[Adaptive tests and completions]
For $\boldsymbol{z}\in\mathbb{R}^d$ and $l>0$, let $\mathcal{Q}_{\mathrm{test}}\coloneqq \boldsymbol{z}+[0,l]^d$. For $\boldsymbol{y}\in\mathcal{Q}_{\mathrm{test}}$ and a function $V$ twice differentiable at $\boldsymbol{y}$, write $\operatorname{Oracle}_V(\boldsymbol{y})\coloneqq(V(\boldsymbol{y}),\nabla V(\boldsymbol{y}),\nabla^2V(\boldsymbol{y}))$.
\begin{enumerate}
    \item \textbf{Tests and test histories.} A test at $\boldsymbol{y}$ requests a triple of the form $\operatorname{Oracle}_V(\boldsymbol{y})$. A test history $((\boldsymbol{y}^{[i]},\mathrm{ans}_i))_{i=1}^k$ records the successive test points $\boldsymbol{y}^{[i]}$ and answers $\mathrm{ans}_i\in\mathcal Y_d$. Its length $k\in\mathbb{Z}_{\ge0}$ counts every test, including repetitions. A prefix consists of the first $j$ pairs for some $0\le j\le k$. In an adaptive sequence, each test point may depend on the preceding history.

    \item \textbf{Adaptive answering rules.} An adaptive answering rule uses only the data fixed for the construction, the preceding history and the current test point. A resulting history is one in which the rule supplies each recorded answer.

    \item \textbf{Completions.} Let $((\boldsymbol{y}^{[i]},\mathrm{ans}_i))_{i=1}^k$ be a test history.
          A completion of this history is a function $V$ satisfying
          $\operatorname{Oracle}_V(\boldsymbol{y}^{[i]})=\mathrm{ans}_i$ for $1\le i\le k$.
          For a prefix of the test history, the completion may depend on that prefix.
\end{enumerate}
\end{definition}

To obtain the lower bound in \Cref{result:deterministic-complexity},
we must convert a count of tests on the auxiliary cube
into a lower bound on the number of oracle queries on the
unit cube. The next lemma specifies how the side length
and the bounds on the completions enter this conversion.

\begin{lemma}\label{result:testing-output}
Let $q_{\mathrm{test}}>1$ and $M,\mu>0$. Suppose there is an adaptive answering rule on $\mathcal{Q}_{\mathrm{test}}$ under which, for every resulting test history, each prefix $((\boldsymbol{y}^{[i]},\mathrm{ans}_i))_{i=1}^k$ of length $0\le k<q_{\mathrm{test}}$ admits a $C^2$ completion $V$ on an open neighborhood of $\mathcal{Q}_{\mathrm{test}}$ satisfying
\[
 \operatorname{Lip}_{\mathcal{Q}_{\mathrm{test}}}(\nabla^2V)\le M,\qquad
  \chi_{V,\mathcal{Q}_{\mathrm{test}}}(\boldsymbol{y}^{[i]})\ge\mu\qquad(1\le i\le k).
\]

If $2Ml^2\mu^{-1}\le\lambda$, then $T_d^{\mathrm{det}}(\epsilon,L)\ge\lceil q_{\mathrm{test}}\rceil-1$.
\end{lemma}

\emph{We outline the proof of \Cref{result:testing-output}.} We simulate each query by one
test on the auxiliary cube and append a final test at the point on that cube corresponding
to the proposed output. After rescaling, a single
completion of the extended history must reproduce the simulated run and show that the
output fails the stationarity condition. The full proof is in Appendix~\ref{app:testing-output}.

We now specialize to $d=2$. To apply \Cref{result:testing-output}, we must keep the
residual large at every tested point. We build a function along a path and postpone
choosing its endpoint. As tests arrive, we keep track of the endpoints still available.
This leaves us some freedom in placing the region where the gradient may be small.

\begin{definition}[Path prefixes and candidate centers]
For $n_{\mathrm{pl}}\in\mathbb Z_{\ge1}$, consider paths from the origin in $\{0,\ldots,n_{\mathrm{pl}}-1\}^2$ with steps $\boldsymbol{e}_1,\boldsymbol{e}_2$. A path prefix is an initial segment of such a path. Given a map from the grid to the plane and a collection of paths extending a fixed prefix, the candidate centers are the images of the terminal vertices of these paths.
\end{definition}

To build the function along the path, we need to join adjacent pieces smoothly and restrict the region in which the function is changed. We use rescaled versions of the switch $S_3$ from Section~\ref{sec:interval-count}. For $a,b\in\mathbb{R}$ with $a<b$ and $t\in\mathbb{R}$, put
\[
 S(t)\coloneqq S_3(2t-1/2),\quad
 S_{a,b}(t)\coloneqq S\left(\frac{t-a}{b-a}\right),\quad
 \varphi(t)\coloneqq1-S_3(2t-1).
\]
For $r>0$, write $C_r(t)\coloneqq\varphi(|t|/r)$. We also use these cutoffs in higher dimensions.

To apply \Cref{result:testing-output} in the plane,
we need the test budget and the side length of
the square for the same construction. The next
proposition gives both in terms of the grid size.

\pagebreak[2]
\begin{proposition}\label{result:planar-test-budget}
There exist absolute constants $c\in(0,1/32]$ and $C>0$ for which the following property holds.

For every sufficiently large $n_{\mathrm{pl}}\in\mathbb{Z}_{\ge1}$, put
\[
 b_{\mathrm{pl}}\coloneqq n_{\mathrm{pl}}^{1/2},\qquad
 D_0\coloneqq n_{\mathrm{pl}}b_{\mathrm{pl}},\qquad
 \mathcal{Q}_{\mathrm{test}}\coloneqq[-10D_0,10D_0]^2.
\]
There is an adaptive answering rule on $\mathcal{Q}_{\mathrm{test}}$ under which every resulting history $((\boldsymbol{y}^{[i]},\mathrm{ans}_i))_{i=1}^q$ with $q\in\mathbb{Z}_{\ge0}$ and $q\le cn_{\mathrm{pl}}$ admits a completion $g\in C^3(\mathbb{R}^2)$ satisfying
\[
  \operatorname{Lip}_{\mathcal{Q}_{\mathrm{test}}}(\nabla^2g)\le C,\qquad
  \chi_{g,\mathcal{Q}_{\mathrm{test}}}(\boldsymbol{y}^{[i]})\ge1/8\qquad(1\le i\le q).
\]
\end{proposition}

\emph{We outline the proof of \Cref{result:planar-test-budget}.} We extend the path only as needed to answer tests. We need both a completion for each remaining candidate center and a count showing that the tests cannot exclude every center. We also check feasible descent at boundary points, where the gradient norm alone would not suffice. The construction begins in Appendix~\ref{app:planar-path}. Appendix~\ref{app:reading-planar-tests} completes the proof of
\Cref{result:planar-test-budget} and applies \Cref{result:testing-output}
to obtain the lower bound for $d=2$ in \Cref{result:deterministic-complexity}.

\section{Lower bound for \texorpdfstring{$d\ge3$}{d ≥ 3}}
\label{sec:ordered-boxes}

Fix $d\ge3$. We again use \Cref{result:testing-output}, this time by assembling answers
from different parts of the auxiliary cube. For a sufficiently large
$n\in8\mathbb{Z}_{\ge1}$, we arrange $n^d$ locations in the cube, with $n$ locations along
each axis. We may receive tests at a location before we know whether a connection will pass through
it. If we later use that location, the connection must preserve all the answers already
given there. We separate the requirements at one location from the argument that combines
the answers across the cube.

\begin{definition}[Locations, rows, blocks and layers]
We index locations by $\boldsymbol{v}=(i_1,\ldots,i_d)\in\{0,\ldots,n-1\}^d$.
A row consists of the locations obtained by varying $i_1$ with $i_2,\ldots,i_d$ fixed. For $2\le j\le d$, fixing the indices $i_k$ with $j<k\le d$ gives a $j$-dimensional block. Within that block each value of $i_j$ specifies a layer.
\end{definition}

\subsection{Requirements at a single grid location}
\label{sec:local-problem}

We must be ready to answer further tests at a location before
deciding where the connection will leave it. To relate the
number of tests at one location to the number on the entire
cube, we express the relevant scales in terms of $n$. Set
\begin{equation}\label{eq:outer-scales}
 \begin{gathered}
 p\coloneqq n^{(d^2-d+3)/(2d-5)},\quad U\coloneqq 10^5p,\\
 h\coloneqq n^{(d-1)^2/(2d-5)},\quad J\coloneqq h^3,\quad l\coloneqq (n+1)250(d-1)^2 U .
 \end{gathered}
\end{equation}
The local test budget has scale $p$. \Cref{result:outer-scale-identities} identifies
$n^dp$ with $J$, the scale used for both the global test budget and the gap in function
values. The same lemma relates $J$ to $np$, the scale of the side length $l$. To specify
how neighboring connections agree at their ends, we introduce coordinates at a single
location and describe how to interpolate between two functions.

\begin{definition}[Data for the local problem]
We call $[-U,U]\times\mathbb{R}^{d-1}$ the strip and write its points as $(t,\boldsymbol{Y})$, with longitudinal coordinate $t$ and transverse coordinate vector $\boldsymbol{Y}$.

We extend the cutoff of Section~\ref{sec:planar-tests} to $k_{\mathrm{blk}}\in\{1,2\}$ orthogonal coordinate blocks $([\boldsymbol{Y}]^{(i)})_{i=1}^{k_{\mathrm{blk}}}$ of $\boldsymbol{Y}$. For $r>0$, define the cutoff of radius $r$ and write the interpolation of two functions $G,H$ with weight $F$ as follows.
\[
 C_r(\boldsymbol{Y})\coloneqq\prod_{i=1}^{k_{\mathrm{blk}}}\varphi\left(\frac{\|[\boldsymbol{Y}]^{(i)}\|}{r}\right),
 \qquad \operatorname{Interp}_F(G,H)\coloneqq (1-F)G+FH .
\]
For $d=3$, take $k_{\mathrm{blk}}=2$ and let $[\boldsymbol{Y}]^{(1)}$ and $[\boldsymbol{Y}]^{(2)}$ be the two scalar coordinates of $\boldsymbol{Y}$. For $d\ge4$, take $k_{\mathrm{blk}}=1$ and $[\boldsymbol{Y}]^{(1)}=\boldsymbol{Y}$.

Fix $K>20$. For $G_0,H_0\in\mathbb{R}$, let the background be $G(t)\coloneqq G_0+t$ and the lower function be $H(t)\coloneqq H_0-t$. On the strip we regard $G$ and $H$ as functions of $(t,\boldsymbol{Y})$ independent of $\boldsymbol{Y}$. Assume
\[
 20J\le G(t)-H(t)\le KJ\qquad\text{for every }t\in[-U,U].
\]
\end{definition}

The strip has longitudinal half-length $U$. At its two ends we use $h$ as the cutoff
radius for the interpolation between $G$ and $H$. Some tests on the strip may already
have been answered using $G$. We must choose how to enter the strip before further
tests arrive and keep enough exits available as we answer them. We use probability
laws on the available entrances and exits to show that neighboring locations can be
connected without changing earlier answers. The algorithm whose queries we count
remains deterministic.

\begin{definition}[Local requirements]
Use the tests, histories and completions of Section~\ref{sec:planar-tests} on the strip. Write $\operatorname{vol}_{d-1}$ for $(d-1)$-dimensional Lebesgue measure and $\mathbb P$ for probability under the law indicated below. We require constants $b,\mu,M,C>0$ depending only on $d$ and $K$.

Let $k_0\in\mathbb{Z}_{\ge0}$ satisfy $k_0<bp$. Fix any list of $k_0$ tests on the strip already answered with the triples of $G$. These are the old tests. The new tests are those received on the strip during this local construction.

For every such list, the following three requirements must hold jointly with the same constants.
\begin{enumerate}
\item \textbf{Entrance and answering rule.} Choose a set of entrance parameters to retain and a probability law on this set. The entrance center $\boldsymbol{Z}_-$ is a measurable function of the retained parameter. For each such parameter, fix a rule that answers new tests adaptively while $k_0+j<bp$, where $j$ counts the new tests up to and including the current test.
\item \textbf{Exits after each prefix.} For each retained entrance parameter, a prefix of $j$ new tests and their answers is allowed if and only if $k_0+j<bp$ and the rule gives the recorded answers.

For each allowed prefix, including the empty prefix ($j=0$), choose a set of exits to retain and a probability law on this set. The exit set and its probability law may depend on the entrance parameter and the prefix.

For each choice of exit set and law, the exit center $\boldsymbol{Z}_+$ is a measurable function of the retained exit. The bounds below must hold for $\boldsymbol{Z}_-$ under the entrance law and for $\boldsymbol{Z}_+$ under each exit law.
\[
 \boldsymbol{Z}_-,\boldsymbol{Z}_+\in[-U,U]^{d-1},\qquad
 \mathbb{P}[\boldsymbol{Z}_\pm\in \mathcal E]\le\frac{C}{U^{d-1}}\operatorname{vol}_{d-1}(\mathcal E)
 \quad\text{for every Borel } \mathcal E\subseteq\mathbb{R}^{d-1} .
\]
\item \textbf{Completion for every retained choice.} For every retained entrance parameter, every allowed prefix and every exit retained for that parameter and prefix, there must be a $C^3$ completion $V$ on a neighborhood of the strip that agrees with all $k_0+j$ test answers. Write $\operatorname{supp}(V-G)$ for the closure in the strip of the set where $V\ne G$. On the strip $V$ must satisfy
\[
 \operatorname{supp}(V-G)\subseteq\{(t,\boldsymbol{Y}):\|\boldsymbol{Y}\|_\infty\le U\},\qquad
 \|\nabla V\|\ge\mu,\qquad \|\mathrm D^3V\|\le M .
\]
With $\boldsymbol{Z}_-$ at the entrance face $t=-U$ and $\boldsymbol{Z}_+$ at the exit face $t=U$, we require
\[
 V(t,\boldsymbol{Y})=\operatorname{Interp}_{C_h(\boldsymbol{Y}-\boldsymbol{Z}_\pm)}(G(t),H(t))\qquad\text{near }t=\pm U .
\]
\end{enumerate}
\end{definition}

\subsection{From local requirements to the query lower bound}
\label{sec:local-constructions}

We first relate the number of tests we can answer at one location
to the number we can answer on the whole cube. We then use the side
length restriction in \Cref{result:testing-output} to obtain a query
lower bound under the local requirements of Section~\ref{sec:local-problem}.
Finally, we describe how to meet these requirements for $d=3$ and
for $d\ge4$.

\pagebreak[2]
\begin{proposition}\label{result:outer-box}
For each fixed integer $d\ge3$, there exists a constant $K_d>20$ for which the following implication holds.

\textup{Hypothesis.} The local requirements of Section~\ref{sec:local-problem} hold for $K=K_d$.

\textup{Conclusion.} One can choose constants $c_{\mathrm{box},d},M_d,\mu_d>0$ depending only on $d$ and, for each sufficiently large $n\in8\mathbb{Z}_{\ge1}$, an adaptive answering rule on $\mathcal{Q}_{\mathrm{test}}=[0,l]^d$. For every test history generated by this rule, each prefix of length $k<c_{\mathrm{box},d}J$ admits a $C^2$ completion $V$ on a neighborhood of $\mathcal{Q}_{\mathrm{test}}$ satisfying
\[
 \operatorname{Lip}_{\mathcal{Q}_{\mathrm{test}}}(\nabla^2V)\le M_d,\qquad
 \chi_{V,\mathcal{Q}_{\mathrm{test}}}(\boldsymbol{y}^{[i]})\ge\mu_d\qquad(1\le i\le k).
\]
\end{proposition}

\emph{We outline the proof of \Cref{result:outer-box}.} We traverse successive rows in alternating directions. Within a row we budget separately for passing through a location without disturbing earlier answers and for answering new tests there. When we need to move on, we choose an exit for the preceding history before answering the next test. We repeat this strategy across layers and check feasible descent at the boundary. The full proof is in Appendix~\ref{app:outer-boundary}.

Increasing $n$ changes both the test budget in \Cref{result:outer-box} and the side length
$l$ of the cube on which that budget is available. For a given $\lambda$, we must choose
$n$ so that the side length satisfies the restriction in \Cref{result:testing-output}. The
next proposition gives the resulting query lower bound under the same local hypothesis.

\begin{proposition}\label{result:conditional-query-lower-bound}
Fix an integer $d\ge3$, and let $K_d$ be as in
\Cref{result:outer-box}. Suppose that the local requirements
of Section~\ref{sec:local-problem} hold for $K=K_d$.
For $L,\epsilon>0$, as $\lambda=L\epsilon^{-1}\to+\infty$,
\[
  T_d^{\mathrm{det}}(\epsilon,L)
  =\Omega_d\!\left(\lambda^{3(d-1)/(2(d+2))}\right).
\]
The implied constant and the threshold for $\lambda$ depend only on $d$.
\end{proposition}

\pagebreak[2]
Appendix~\ref{app:outer-boundary} proves \Cref{result:conditional-query-lower-bound}. To
apply it, we still need to verify the local requirements for the particular constant $K_d$
in \Cref{result:outer-box}. The constant $K$ controls the upper bound on the gap between
$G$ and $H$ in Section~\ref{sec:local-problem}. The next proposition treats every fixed
$K>20$ and thus covers the required choice. The proof distinguishes between $d=3$ and
$d\ge4$.

\begin{proposition}\label{result:local-requirements-all-dimensions}
Fix an integer $d\ge3$ and $K>20$.
There exist $b,\mu,M,C>0$ and $n_0\in\mathbb{Z}_{\ge1}$
depending only on $d$ and $K$ such that for every
$n\in8\mathbb{Z}_{\ge1}$ with $n\ge n_0$,
the local requirements of Section~\ref{sec:local-problem}
hold with these constants and the scales in \eqref{eq:outer-scales}.
\end{proposition}

Appendix~\ref{app:verifying-the-local-requirements} proves
\Cref{result:local-requirements-all-dimensions}. For each retained entrance parameter
and each allowed prefix, including the empty one, the law of the exit center
$\boldsymbol{Z}_+$ must satisfy the probability bound in Section~\ref{sec:local-problem}
for every Borel set. The two constructions differ in how they keep the exit centers
spread out in the $d-1$ transverse coordinates.

\emph{For $d\ge4$, the proof of \Cref{result:local-requirements-all-dimensions} uses straight segments to join shorter strips.}
At each stage we need both a compatible next strip if the construction continues and enough exits if it ends here.
On each shorter strip we use a cutoff to keep the modification away from old test points.
For a straight connection across a gap, we compare the radius within which a test answer can change with the radius available for choosing a center.
In the probability estimate, the exponent of the ratio of these two radii is $d-1\ge3$.
The full proof for this case is in Appendices~\ref{app:straight-construction}--\ref{app:straight-answers}.

\smallskip
\emph{For $d=3$, with only two transverse coordinates, the proof of \Cref{result:local-requirements-all-dimensions} uses a planar search.}
We fix the strip entrance before answering new tests.
Leaving the planar endpoint undecided lets us defer the choice of entrance to a smaller box inside the strip.
To join locations inside it, we use the induction hypothesis at a strictly smaller scale.
We must then connect its exits back to the strip without changing earlier answers.
For the full proof, see Appendices~\ref{app:three-induction}--\ref{app:three-outer-application}.

\medskip
For each fixed $d\ge3$, \Cref{result:local-requirements-all-dimensions} verifies the local
requirements for the constant $K_d$ in \mbox{\Cref{result:outer-box}}, so
\Cref{result:conditional-query-lower-bound} gives the lower bound.
Appendix~\ref{app:proof-of-the-main-theorem} combines this bound with the lower bounds
for $d=1$ and $d=2$ and the upper bound from subdivision.

\section{Conclusion}
\label{sec:conclusion}

We developed a single subdivision algorithm for finding an $\epsilon$-KKT point of a function with an $L$-Lipschitz Hessian on $[0,1]^d$.
In one dimension, the algorithm reduces to bisection, and we obtain the lower bound by counting terminal query histories.
In two dimensions, sufficiently fine sampling on the cutting sections eliminates the need for descent steps.
The lower bound relies on delaying the choice of the endpoint of a planar path.
For $d\ge3$, the algorithm balances the query costs of sampling and descent.
For the lower bound, we connect grid locations in a prescribed order while preserving earlier oracle answers.
The local construction uses a planar search for $d=3$ and recursively joins shorter strips by straight segments for $d\ge4$.

With an exact second-order oracle, the worst-case deterministic query complexity depends on $L$ and $\epsilon$ only through $\lambda=L\epsilon^{-1}$.
As $\lambda\to+\infty$ with $d$ fixed, the complexity is $\Theta(\log\lambda)$ for $d=1$, $\Theta(\lambda^{1/3})$ for $d=2$, and $\Theta_d(\lambda^{3(d-1)/(2(d+2))})$ for $d\ge3$.
The subdivision algorithm is therefore optimal up to constant factors depending only on $d$.

\paragraph{AI usage.}
We worked with generative AI tools to explore possible proof strategies,
organize and review the proofs, and write the Lean code for the formalization.
We take full responsibility for the correctness of all results presented in this paper.

\setlength{\parskip}{0pt plus 1pt}

\renewcommand{\bibsection}{%
  \section*{\refname}%
  \addcontentsline{toc}{section}{\refname}%
}
\setlength{\bibsep}{\medskipamount}
\renewcommand{\bibpreamble}{\interlinepenalty=5000}
\bibliographystyle{plainnat}
\bibliography{references}

\appendix
\addtocontents{toc}{\protect\setcounter{tocdepth}{0}}
\section{Taylor models, subdivision and the upper bound}
\label{app:subdivision}
\addtocontents{toc}{\protect\setcounter{tocdepth}{1}}
\hypersetup{bookmarksdepth=0}
\addcontentsline{toc}{section}{\appendixname}
\hypersetup{bookmarksdepth=2}
\addtocontents{toc}{\protect\setcounter{tocdepth}{0}}

We justify the facts about the query model and the estimates used to decide when to stop and when to cut. We then prove that the algorithm of Section~\ref{sec:subdivision} attains the upper bound in \Cref{result:deterministic-complexity}.

\subsection{The query model, Taylor estimates and stationarity on a subbox}
\label{app:box-model-estimates}

We first prove the facts from Section~\ref{sec:problem-setup} used to interpret the output condition, compare executions, select minimizers and rescale the problem.

\begin{proof}[Proof of \Cref{result:residual-and-optimality}]
The product formula for the normal cone gives
\[
    N_{\mathcal{Q}_d}(\boldsymbol{x})=\prod_{i=1}^dN_{[0,1]}(x_i),\qquad
    N_{[0,1]}(s)=\begin{cases}
        (-\infty,0], & s=0,   \\
        \{0\},       & 0<s<1, \\
        [0,\infty),  & s=1,
    \end{cases}
\]
and hence the stationarity residual is $\chi_f(\boldsymbol{x})=\|G_f(\boldsymbol{x})\|$. Thus the output condition is $\|G_f(\boldsymbol{x})\|\le\epsilon$.

To show that the residual vanishes at every minimizer, we first establish a general first-order necessary condition.
For every nonempty compact convex $\mathcal K\subseteq\mathbb{R}^d$, every real function $g_{\mathrm{aux}}$ differentiable on a neighborhood of $\mathcal K$, and every $\boldsymbol{x}\in\operatorname*{arg\,min}_{\boldsymbol{w}\in \mathcal K}g_{\mathrm{aux}}(\boldsymbol{w})$, we have
\begin{equation}
    -\nabla g_{\mathrm{aux}}(\boldsymbol{x})\in N_{\mathcal K}(\boldsymbol{x}).
    \label{eq:first-order-optimality}
\end{equation}
Indeed, for $\boldsymbol{y}\in \mathcal K$, the right derivative of $t\mapsto g_{\mathrm{aux}}(\boldsymbol{x}+t(\boldsymbol{y}-\boldsymbol{x}))$ at $t=0$ is $\langle\nabla g_{\mathrm{aux}}(\boldsymbol{x}),\boldsymbol{y}-\boldsymbol{x}\rangle\ge0$. This gives \eqref{eq:first-order-optimality} by the definition of the normal cone.

By compactness, $f$ attains a minimum on $\mathcal{Q}_d$. Applying \eqref{eq:first-order-optimality} with $\mathcal K=\mathcal{Q}_d$ and $g_{\mathrm{aux}}=f$ gives $\chi_f(\boldsymbol{x}_*)=0$ at every minimizer $\boldsymbol{x}_*$. By the identity above, $G_f(\boldsymbol{x}_*)=0$.
\end{proof}

\begin{proof}[Proof of \Cref{result:deterministic-histories}]
Both executions start at $s_{\mathsf{A}}^0$. In the same state, the transition map gives the same action. For a query it specifies the same point and the same map $\tau_s$, so equal answers give the same next state. Iterating this argument along the common history proves $s_f^k=s_g^k$ and the assertion about the next action. The same argument compares a simulation with direct access. At a terminal history the output is therefore common to all consistent inputs, and correctness requires it to be valid on each of them.
\end{proof}

\begin{proof}[Proof of \Cref{result:lexicographic-minimizer}]
Continuity and compactness make $\mathcal K_0$ nonempty and compact. Each coordinate minimum is attained on the nonempty compact set $\mathcal K_{i-1}$, so $\mathcal K_i$ is also nonempty and compact. All $m_{\mathrm{aux}}$ coordinates are fixed in $\mathcal K_{m_{\mathrm{aux}}}$, which therefore contains exactly one point. By the order of the coordinate minima, this point is lexicographically smallest.
\end{proof}

\begin{proof}[Proof of \Cref{result:complexity-normalization}]
Since $N_{\mathcal{Q}_d}(\boldsymbol{x})$ is a cone, scaling the negative gradient by $\alpha>0$ scales its distance to that cone by $\alpha$. The equivalence of the function classes follows from \eqref{eq:hessian-lipschitz-condition}. Scaling each oracle answer in either direction
\[
    (f,\nabla f,\nabla^2f)(\boldsymbol{x})\longleftrightarrow
    \frac1\epsilon(f,\nabla f,\nabla^2f)(\boldsymbol{x})
\]
simulates the corresponding execution with one query per answer and the same output, by \Cref{result:deterministic-histories}. The residual scales with the tolerance, so both simulations preserve validity. This gives the stated equality of query complexities and the reduction to fixed $L$.
\end{proof}

We use the notation of Section~\ref{sec:box-estimates}. The next proof compares the function with its Taylor model on $\mathcal{Q}$ and identifies the best feasible descent rate on a box.

\begin{proof}[Proof of \Cref{result:taylor-and-residual-estimates}]
Put $\boldsymbol{s}\coloneqq \boldsymbol{y}-\boldsymbol{x}_{\mathrm{ref}}$. By \eqref{eq:hessian-lipschitz-condition},
\[
 \begin{gathered}
 \|\nabla f(\boldsymbol{y})-\nabla T_{\boldsymbol{x}_{\mathrm{ref}}}(\boldsymbol{y})\|
 \le\int_0^1\|(\nabla^2 f(\boldsymbol{x}_{\mathrm{ref}}+t\boldsymbol{s})-\nabla^2 f(\boldsymbol{x}_{\mathrm{ref}}))\boldsymbol{s}\|\,\mathrm{d}t
 \le L\|\boldsymbol{s}\|^2\int_0^1t\,\mathrm{d}t,\\
 |f(\boldsymbol{y})-T_{\boldsymbol{x}_{\mathrm{ref}}}(\boldsymbol{y})|
 \le\int_0^1\|\nabla f(\boldsymbol{x}_{\mathrm{ref}}+t\boldsymbol{s})-\nabla T_{\boldsymbol{x}_{\mathrm{ref}}}(\boldsymbol{x}_{\mathrm{ref}}+t\boldsymbol{s})\|\,\|\boldsymbol{s}\|\,\mathrm{d}t
 \le\frac{L\|\boldsymbol{s}\|^3}{2}\int_0^1t^2\,\mathrm{d}t .
 \end{gathered}
\]
This proves \eqref{eq:taylor-remainder}. Distance to a fixed set is $1$-Lipschitz, giving \eqref{eq:residual-stability}.

Let $\mathcal{R}=\prod_{i=1}^d[a_i,b_i]$. At $\boldsymbol{x}\in \mathcal{R}$ define the residual vector $\boldsymbol{u}$ by
\[
 u_i\coloneqq
 \begin{cases}
  \min\{0,\nabla_i g(\boldsymbol{x})\},&x_i=a_i,\\
  \nabla_i g(\boldsymbol{x}),&a_i<x_i<b_i,\\
  \max\{0,\nabla_i g(\boldsymbol{x})\},&x_i=b_i .
 \end{cases}
\]
Applying \eqref{eq:residual-components} with the endpoints of $\mathcal{R}$ gives $\chi_{g,\mathcal{R}}(\boldsymbol{x})=\|\boldsymbol{u}\|$. Every feasible $\boldsymbol{w}$ in the maximum satisfies $w_i\ge0$ at $a_i$ and $w_i\le0$ at $b_i$. Hence
$-\langle\nabla g(\boldsymbol{x}),\boldsymbol{w}\rangle\le-\langle \boldsymbol{u},\boldsymbol{w}\rangle\le\|\boldsymbol{u}\|$.
Equality holds for $\boldsymbol{w}=-\boldsymbol{u}/\|\boldsymbol{u}\|$ if $\boldsymbol{u}\ne0$ and for $\boldsymbol{w}=0$ otherwise.
\end{proof}

For the penalized model we first exclude the points where the subbox residual is smaller. We then estimate the residual using a one-sided derivative of the penalty.

\begin{proof}[Proof of \Cref{result:penalized-model}]
Apply \eqref{eq:residual-components} with the endpoints of $\mathcal{R}$ as in the proof of \Cref{result:taylor-and-residual-estimates}. Passing from $\mathcal{Q}$ to $\mathcal{R}$ can change a component of the residual vector only by setting a nonzero component to zero on an artificial facet.
Write $g(\boldsymbol{y})\coloneqq T_{\boldsymbol{x}_{\mathrm{ref}}}(\boldsymbol{y})+\sigma L\|\boldsymbol{y}-\boldsymbol{x}_{\mathrm{ref}}\|^3/6$. The model $g(\boldsymbol{y})+a\|\boldsymbol{y}-\boldsymbol{x}_{\mathrm{ref}}\|$ is continuous on the compact box $\mathcal{R}$. At any minimizer $\boldsymbol{x}_{\mathrm{mod}}$, comparison with $\boldsymbol{x}_{\mathrm{ref}}$ gives $g(\boldsymbol{x}_{\mathrm{mod}})+a\|\boldsymbol{x}_{\mathrm{mod}}-\boldsymbol{x}_{\mathrm{ref}}\|\le f(\boldsymbol{x}_{\mathrm{ref}})$. By \eqref{eq:taylor-remainder},
\[
 f(\boldsymbol{x}_{\mathrm{mod}})+a\|\boldsymbol{x}_{\mathrm{mod}}-\boldsymbol{x}_{\mathrm{ref}}\|+\frac{(\sigma-1)L}{6}\|\boldsymbol{x}_{\mathrm{mod}}-\boldsymbol{x}_{\mathrm{ref}}\|^3
 \le g(\boldsymbol{x}_{\mathrm{mod}})+a\|\boldsymbol{x}_{\mathrm{mod}}-\boldsymbol{x}_{\mathrm{ref}}\|\le f(\boldsymbol{x}_{\mathrm{ref}}).
\]
For $\sigma\ge1$ this excludes $\boldsymbol{x}_{\mathrm{mod}}\in\varGamma(\mathcal{R})$ by \eqref{eq:subbox-invariant}. For $\sigma=0$ we assume $\varGamma(\mathcal{R})=\varnothing$. Thus $\chi_f(\boldsymbol{x}_{\mathrm{mod}})=\chi_{f,\mathcal{R}}(\boldsymbol{x}_{\mathrm{mod}})$ in either case.

Fix a feasible direction $\boldsymbol{w}$ for $\mathcal{R}$ at $\boldsymbol{x}_{\mathrm{mod}}$ with $\|\boldsymbol{w}\|\le1$. The right derivative of $t\mapsto\|\boldsymbol{x}_{\mathrm{mod}}+t\boldsymbol{w}-\boldsymbol{x}_{\mathrm{ref}}\|$ at zero equals $\|\boldsymbol{w}\|$ if $\boldsymbol{x}_{\mathrm{mod}}=\boldsymbol{x}_{\mathrm{ref}}$ and $\langle \boldsymbol{x}_{\mathrm{mod}}-\boldsymbol{x}_{\mathrm{ref}},\boldsymbol{w}\rangle/\|\boldsymbol{x}_{\mathrm{mod}}-\boldsymbol{x}_{\mathrm{ref}}\|$ otherwise. Both are at most one. Minimality gives
\[
 0\le\lim_{t\downarrow0}
 \frac{g(\boldsymbol{x}_{\mathrm{mod}}+t\boldsymbol{w})-g(\boldsymbol{x}_{\mathrm{mod}})+a(\|\boldsymbol{x}_{\mathrm{mod}}+t\boldsymbol{w}-\boldsymbol{x}_{\mathrm{ref}}\|-\|\boldsymbol{x}_{\mathrm{mod}}-\boldsymbol{x}_{\mathrm{ref}}\|)}{t}
 \le\langle\nabla g(\boldsymbol{x}_{\mathrm{mod}}),\boldsymbol{w}\rangle+a .
\]
By \Cref{result:taylor-and-residual-estimates}, $\chi_{g,\mathcal{R}}(\boldsymbol{x}_{\mathrm{mod}})\le a$. Applying \eqref{eq:residual-stability} and \eqref{eq:taylor-remainder} yields
\[
 \begin{aligned}[b]
 \chi_f(\boldsymbol{x}_{\mathrm{mod}})&\le\chi_{g,\mathcal{R}}(\boldsymbol{x}_{\mathrm{mod}})+\|\nabla f(\boldsymbol{x}_{\mathrm{mod}})-\nabla T_{\boldsymbol{x}_{\mathrm{ref}}}(\boldsymbol{x}_{\mathrm{mod}})\|
    +\frac{\sigma L}{2}\|\boldsymbol{x}_{\mathrm{mod}}-\boldsymbol{x}_{\mathrm{ref}}\|^2\\
 &\le a+\frac{(\sigma+1)L}{2}\|\boldsymbol{x}_{\mathrm{mod}}-\boldsymbol{x}_{\mathrm{ref}}\|^2 .
 \end{aligned}\qedhere
\]
\end{proof}

During descent the model center changes. The following implication permits the next step to use the same penalty coefficient.

\begin{lemma}\label{result:invariant-transfer}
Fix $f\in\mathcal F_{d,L}$, a nondegenerate subbox $\mathcal{R}\subseteq \mathcal{Q}$, a queried point $\boldsymbol{x}_{\mathrm{ref}}\in \mathcal{R}$ and $a\ge0$. Suppose \eqref{eq:subbox-invariant} holds. For every $\boldsymbol{x}\in \mathcal{R}$ with $f(\boldsymbol{x})+a\|\boldsymbol{x}-\boldsymbol{x}_{\mathrm{ref}}\|\le f(\boldsymbol{x}_{\mathrm{ref}})$ we have
\[
 f(\boldsymbol{y})+a\|\boldsymbol{y}-\boldsymbol{x}\|>f(\boldsymbol{x})\qquad\text{for every }\boldsymbol{y}\in\varGamma(\mathcal{R}).
\]
\end{lemma}

\begin{proof}[Proof of \Cref{result:invariant-transfer}]
For $\boldsymbol{y}\in\varGamma(\mathcal{R})$, the triangle inequality and \eqref{eq:subbox-invariant} give
\[
 f(\boldsymbol{y})+a\|\boldsymbol{y}-\boldsymbol{x}\|\ge f(\boldsymbol{y})+a\|\boldsymbol{y}-\boldsymbol{x}_{\mathrm{ref}}\|-a\|\boldsymbol{x}-\boldsymbol{x}_{\mathrm{ref}}\|>f(\boldsymbol{x}_{\mathrm{ref}})-a\|\boldsymbol{x}-\boldsymbol{x}_{\mathrm{ref}}\|\ge f(\boldsymbol{x}).\qedhere
\]
\end{proof}

\subsection{Minimizing Taylor models on a finite family of sets}
\label{app:cutting-section-sampling}

We compare model minima on a finite family of sets. The same sample point may serve several sets. Fix $f\in\mathcal F_{d,L}$ and use the Taylor models of Section~\ref{sec:box-estimates}.

\begin{lemma}\label{result:taylor-model-approximate-minimization}
Let $N\in\mathbb{Z}_{\ge1}$ and let $(\mathcal{C}_i)_{i=1}^N$ be an ordered list of nonempty compact subsets of $\mathcal{Q}$. Put $\mathcal{C}_{\mathrm{all}}\coloneqq\bigcup_{i=1}^N \mathcal{C}_i$ and let $P:\mathcal{C}_{\mathrm{all}}\to\mathbb{R}$ be continuous. Each $\mathcal{C}_i$ is explicitly specified, and the data allowed by the auxiliary minimization rule of Section~\ref{sec:function-class-and-oracle} explicitly determine $P$. Given $r_{\mathrm{samp}}\ge0$ and sample points $\boldsymbol{z}_i\in \mathcal{Q}$ satisfying $\max_{\boldsymbol{y}\in \mathcal{C}_i}\|\boldsymbol{y}-\boldsymbol{z}_i\|\le r_{\mathrm{samp}}$ for $1\le i\le N$, set
\[
 M_*\coloneqq\min\bigl\{T_{\boldsymbol{z}_i}(\boldsymbol{y})+P(\boldsymbol{y}):i\in\{1,\ldots,N\}\text{ and }\boldsymbol{y}\in\mathcal{C}_i\bigr\}.
\]
Take the first set $\mathcal{C}_i$ in the list for which the model $T_{\boldsymbol{z}_i}+P$ has minimum $M_*$. Let $\boldsymbol{v}_*$ be its lexicographically smallest minimizer on $\mathcal{C}_i$ in coordinate order. Then
\[
 M_*-\frac{Lr_{\mathrm{samp}}^3}{6}\le\min_{\boldsymbol{y}\in \mathcal{C}_{\mathrm{all}}}(f+P)(\boldsymbol{y})\le (f+P)(\boldsymbol{v}_*)\le M_*+\frac{Lr_{\mathrm{samp}}^3}{6}.
\]
Obtaining the triples at the sample points and at $\boldsymbol{v}_*$ takes at most $\#\{\boldsymbol{z}_i:1\le i\le N\}+1$ queries.
\end{lemma}
\begin{proof}[Proof of \Cref{result:taylor-model-approximate-minimization}]
Continuity and compactness give the model minima and nonempty compact minimizer sets. The list order fixes the first attaining set, and \Cref{result:lexicographic-minimizer} fixes $\boldsymbol{v}_*$ on it.
For $1\le i\le N$ and $\boldsymbol{y}\in \mathcal{C}_i$, \eqref{eq:taylor-remainder} gives
\[
 (f+P)(\boldsymbol{y})\ge(T_{\boldsymbol{z}_i}+P)(\boldsymbol{y})-Lr_{\mathrm{samp}}^3/6\ge M_*-Lr_{\mathrm{samp}}^3/6 .
\]
For the selected $i$, the reverse estimate gives $(f+P)(\boldsymbol{v}_*)\le M_*+Lr_{\mathrm{samp}}^3/6$. Query each distinct sample point once and use Section~\ref{sec:function-class-and-oracle} to minimize the models. Only $\boldsymbol{v}_*$ may require one further query.
\end{proof}

\subsection{Correctness and query count}
\label{app:subdivision-query-count}

We prove \Cref{result:subdivision-guarantee} for the algorithm of
Section~\ref{sec:subdivision}. At the start of each round we require \eqref{eq:subbox-invariant} on the set $\varGamma(\mathcal{R})$ where the residual decreases upon restriction to $\mathcal{R}$. We also require $\varGamma(\mathcal{R})=\varnothing$ if $a=0$. These two invariants justify the stopping rule. To bound the cost we count descent steps in each round that reaches sampling.

\begin{proof}[Proof of \Cref{result:subdivision-guarantee} and of the upper bound in \Cref{result:deterministic-complexity}]
We use \Cref{result:lexicographic-minimizer} to select auxiliary minimizers.
For each $i\in\{1,\ldots,d\}$, the maximum distance from $[\boldsymbol{x}_{\mathrm{ref}}]_i$ to a point of $[A_i,B_i]$ is $\max\{[\boldsymbol{x}_{\mathrm{ref}}]_i-A_i,B_i-[\boldsymbol{x}_{\mathrm{ref}}]_i\}$.
Thus the stopping test uses only the current box, the reference point and known parameters.
Both invariants hold initially. Under these conditions the stopping criterion is valid by \Cref{result:penalized-model}. Each cut multiplies $r$ by $\theta$ and adds $\Delta a$ to $a$. Since $\Delta a\le\epsilon r/8$ and $\theta\le2/3$, we have $a\le\epsilon(1-\theta)^{-1}/8\le3\epsilon/8$. In a round reaching the sampling step, failure of the stopping criterion in the initial round and in the current round gives, respectively,
\[
 \epsilon<\frac{Ld}{8},\qquad
 \epsilon<a+Ld r^2\le\frac{3\epsilon}{8}+Ld r^2 .
\]
Hence $d\lambda>8$, $d\lambda r^2>1/2$ and $t^4=(d\lambda)(d\lambda r^2)>4$.
Write $n$ for $n_{\mathrm{cut}}$ in a round that reaches sampling.
For $d\ge2$ the grid choice is well defined since $N_1=1\le32W_{d-1}(t)$ and $N_s\to\infty$ as $s\to\infty$.

\paragraph{Descent.}
Put $\mathcal{C}_{\mathrm{all}}\coloneqq\bigcup_{j=1}^{N_{\mathrm{cell}}}\mathcal{C}_j$.
For each cell $\mathcal{C}_j$, the sample point $\boldsymbol{z}_j$ is the cube center $\boldsymbol{c}$ for $n=1$ and the cell center for $n\ge2$. Thus
\[
 \max_{\boldsymbol{y}\in\mathcal{C}_j}\|\boldsymbol{y}-\boldsymbol{z}_j\|^2\le
 \begin{cases}
  ((d-1)/4+\xi^2)r^2,&n=1,\\
  (d-1)r^2/(4n^2),&n\ge2
 \end{cases}
 \ \le\frac{(d-1)r^2}{n^2}.
\]
Apply \Cref{result:taylor-model-approximate-minimization} to the ordered cells
with $P(\boldsymbol{y})=a\|\boldsymbol{y}-\boldsymbol{x}_{\mathrm{ref}}\|$
on their union and $r_{\mathrm{samp}}=(d-1)^{1/2}rn^{-1}$.
Since $Lr_{\mathrm{samp}}^3/6=E/2$, the choice of $\boldsymbol{x}$ gives
\[
 \varPhi(\boldsymbol{x})\le f(\boldsymbol{x}_{\mathrm{ref}}),\qquad M_*-E/2\le\min_{\boldsymbol{y}\in \mathcal{C}_{\mathrm{all}}}\varPhi(\boldsymbol{y})\le\varPhi(\boldsymbol{v}_*)\le M_*+E/2.
\]
By \Cref{result:invariant-transfer}, the invariant transfers to $\boldsymbol{x}$.
Put $D\coloneqq\frac{\epsilon^{3/2}}{18\sqrt3 L^{1/2}}$.
In a descent step that does not return, \Cref{result:penalized-model} gives
$\epsilon<\chi_f(\boldsymbol{x}_{\mathrm{mod}})\le3\epsilon/8+3L\|\boldsymbol{x}_{\mathrm{mod}}-\boldsymbol{x}\|^2/2$.
It follows that $\|\boldsymbol{x}_{\mathrm{mod}}-\boldsymbol{x}\|^2>\epsilon L^{-1}/3$ and
\[
 \varPhi(\boldsymbol{x})-\varPhi(\boldsymbol{x}_{\mathrm{mod}})\ge f(\boldsymbol{x})-f(\boldsymbol{x}_{\mathrm{mod}})-a\|\boldsymbol{x}_{\mathrm{mod}}-\boldsymbol{x}\|
 \ge\frac L6\|\boldsymbol{x}_{\mathrm{mod}}-\boldsymbol{x}\|^3>D .
\]
Thus $\varPhi(\boldsymbol{x}_{\mathrm{mod}})\le f(\boldsymbol{x}_{\mathrm{ref}})$, so \Cref{result:invariant-transfer} transfers the invariant to $\boldsymbol{x}_{\mathrm{mod}}$. The initial excess $\varPhi(\boldsymbol{x})-(M_*-E/2+\delta)$ is at most $E-\delta$. Each descent step either returns or decreases this excess by more than $D$. If the loop executes a $k$th step, the first $k-1$ steps have each decreased the excess by more than $D$, and it is still positive just before step $k$. Thus $(k-1)D<E-\delta$, giving at most $\lceil\max\{E-\delta,0\}/D\rceil$ descent steps.

\paragraph{Preservation under a cut.}
The new cube $\mathcal{R}'\coloneqq\prod_i \mathcal{I}_i$ contains $\boldsymbol{x}$. For $\boldsymbol{y}\in\varGamma(\mathcal{R}')\cap\varGamma(\mathcal{R})$ the invariant centered at $\boldsymbol{x}$ suffices since $\Delta a\ge0$. For $\boldsymbol{y}\in\varGamma(\mathcal{R}')\setminus\varGamma(\mathcal{R})$ a new endpoint sets a nonzero component of the residual vector to zero, so $\boldsymbol{y}\in \mathcal{C}_{\mathrm{all}}$ and $\|\boldsymbol{y}-\boldsymbol{x}\|\ge\xi r$. On exiting the loop, $\varPhi(\boldsymbol{x})\le M_*-E/2+\delta\le\varPhi(\boldsymbol{y})+\delta$. Hence
\[
 f(\boldsymbol{y})+(a+\Delta a)\|\boldsymbol{y}-\boldsymbol{x}\|-f(\boldsymbol{x})
 \ge\varPhi(\boldsymbol{y})-\varPhi(\boldsymbol{x})+\Delta a\|\boldsymbol{y}-\boldsymbol{x}\|
 \ge \Delta a\|\boldsymbol{y}-\boldsymbol{x}\|-\delta\ge \Delta a\|\boldsymbol{y}-\boldsymbol{x}\|/2 .
\]
For $d\ge2$ the extra penalty is at least $(\Delta a)\xi r=2\delta$, so the last bound is positive. If $d=1$, then $\mathcal{C}_{\mathrm{all}}=\{\boldsymbol{c}\}$, $a=\Delta a=E=0$ and $\boldsymbol{x}=\boldsymbol{x}_{\mathrm{ref}}=\boldsymbol{c}$. At $\boldsymbol{c}$ the retained component is $\max\{0,f'(\boldsymbol{c})\}=f'(\boldsymbol{c})$ when $f'(\boldsymbol{c})\ge0$, and $\min\{0,f'(\boldsymbol{c})\}=f'(\boldsymbol{c})$ otherwise. Thus $\varGamma(\mathcal{R}')=\varnothing$. This proves the induction. The stopping criterion is eventually met because $r\to0$ and $a\le3\epsilon/8$, unless the algorithm returns earlier.

\paragraph{Query count.}
If $d\lambda\le8$, the initial test with $\boldsymbol{x}_{\mathrm{ref}}=\boldsymbol{c}$ and $a=\sigma=0$ succeeds since the squared radius is $d/4$. This costs at most one query. Assume henceforth that $d\lambda>8$.

Suppose $d\ge2$ and consider a round that reaches sampling.
Then $2d(n+1)^{d-1}>32W_{d-1}(t)$ by maximality of $n$.
It follows that $n>(16W_{d-1}(t)d^{-1})^{1/(d-1)}/2$. Direct substitution gives
\[
 \frac{E-\delta}{D}
 =6\sqrt3\left(\frac{d-1}{d}\right)^{3/2}r^{3/2}
 \left(\left(\frac tn\right)^3-\frac{(d-1)^{1/2}}{32d}t\right).
\]
For $d=2$ we have $n>4t^{2/3}$, so $(t/n)^3<t/64$ and $E\le\delta$.
The descent loop is skipped. For $d\ge3$, $W_{d-1}(t)=t^{3(d-1)/(d+2)}$, so
\[
 \left(\frac{t}{n}\right)^3
 \le 8\left(\frac{d}{16}\right)^{3/(d-1)}t^3 W_{d-1}(t)^{-3/(d-1)}
 =8\left(\frac{d}{16}\right)^{3/(d-1)}W_{d-1}(t).
\]
The queries at $\boldsymbol{x}_{\mathrm{ref}}$, at the sample points, at $\boldsymbol{v}_*$ and in the descent steps total at most
\[
 1+N_n+1+\lceil\max\{E-\delta,0\}/D\rceil=O_d(W_{d-1}(t))
\]
in this round. Here $W_{d-1}(t)=t^\alpha$ for $t\ge1$, where
$\alpha\coloneqq\min\{2(d-1)/3,3(d-1)/(d+2)\}>0$.
For $d=2$ the cost is $O(t^{2/3})$.
For $d\ge3$ the bounds on $N_n$ and $N_{n+1}$ give $n=\Theta_d(t^{3/(d+2)})$.

Let $J_{\mathrm{samp}}$ count the rounds that reach sampling, including any return during descent. Their side lengths are $\theta^j$ for $0\le j<J_{\mathrm{samp}}$. At most one further query is needed in a round that stops before sampling. For a constant $C'_d>0$ the total is at most
\[
 \begin{aligned}
  1+C'_d\sum_{j=0}^{J_{\mathrm{samp}}-1}W_{d-1}\bigl((d\lambda\theta^j)^{1/2}\bigr)
  &\le 1+C'_d(d\lambda)^{\alpha/2}\sum_{j=0}^\infty\theta^{j\alpha/2}\\
  &=1+\frac{C'_d(d\lambda)^{\alpha/2}}{1-\theta^{\alpha/2}} .
 \end{aligned}
\]
Only the finite sum uses $W_{d-1}$, and every argument there exceeds one.
The exponent $\alpha/2$ equals $1/3$ for $d=2$ and $3(d-1)/(2(d+2))$ for $d\ge3$, as in the definition \eqref{eq:dimension-dependent-rate} of $r_d(\lambda)$.

For $d=1$ the cube center $\boldsymbol{c}$ is the only sample point and $\boldsymbol{v}_*=\boldsymbol{x}_{\mathrm{ref}}=\boldsymbol{c}$ whenever the sampling step is reached. Each round costs at most one query, $r$ halves and the stopping criterion is $\lambda r^2\le8$. This gives $O(\log\lambda)$ queries for large $\lambda$.
\end{proof}

\section{The interval family and consistent planar answers}
\label{app:planar-construction}

\subsection{The interval family and the one-dimensional lower bound}
\label{app:interval-family}

We verify the two properties of the family in Section~\ref{sec:interval-count} and then count the terminal histories needed to distinguish its members.

\begin{proof}[Proof of \Cref{result:interval-distinguishability}]
Use the switch $S_3$ of Section~\ref{sec:interval-count}. It is increasing on $[0,1]$. The first three derivatives vanish at both endpoints, so $S_3\in C^3(\mathbb{R})$.
For $\lambda\ge15360$ set $b_{\mathrm{int}}\coloneqq(240\lambda^{-1})^{1/3}$ and $N\coloneqq\lfloor1/(2b_{\mathrm{int}})\rfloor$. For $1\le i\le N$ let $a_i\coloneqq1/4+(i-1)b_{\mathrm{int}}$, $\mathcal{I}_i\coloneqq(a_i,a_i+b_{\mathrm{int}})$ and
\[
 f_i(x)\coloneqq\epsilon\left[-2x+(4x-2)S_3\left(\frac{x-a_i}{b_{\mathrm{int}}}\right)\right].
\]
The $\mathcal{I}_i$ are pairwise disjoint subsets of $[1/4,3/4]$.

For $0\le t\le1$ and $z=1-2t$,
\[
 S_3''(t)=\frac{105}{4}z(1-z^2)^2,\qquad
 S_3'''(t)=-\frac{105}{2}(1-z^2)(1-5z^2).
\]
Thus $|S_3''|\le15$ and $|S_3'''|\le60$, since $|z|(1-z^2)\le1/2$ and $-4/5\le1-6z^2+5z^4\le1$.

For $x\in \mathcal{I}_i$ we have $|4x-2|\le1$ and $b_{\mathrm{int}}\le1/4$, so
\[
 |f_i'''(x)|\le\epsilon\left(\frac{180}{b_{\mathrm{int}}^2}+\frac{60}{b_{\mathrm{int}}^3}\right)
 \le\frac{240\epsilon}{b_{\mathrm{int}}^3}=L.
\]
Outside $\mathcal{I}_i$, including both endpoints,
\[
 \operatorname{Oracle}_{f_i}(x)=
 \begin{cases}
 (-2\epsilon x,-2\epsilon,0),&x\le a_i,\\
 (2\epsilon(x-1),2\epsilon,0),&x\ge a_i+b_{\mathrm{int}} .
 \end{cases}
\]
Hence $f_i\in\mathcal F_{1,L}$ and $\chi_{f_i}(x)=2\epsilon$ on $[0,1]\setminus \mathcal{I}_i$ by \eqref{eq:residual-components}.
Each valid output identifies $i$. At most one interval contains any given query point, so at every $x\in[0,1]$,
$\#\{\operatorname{Oracle}_{f_i}(x):1\le i\le N\}\le3$.
\end{proof}

\begin{proof}[Proof of the one-dimensional lower bound in \Cref{result:deterministic-complexity}]
Use the family in \Cref{result:interval-distinguishability}. By \Cref{result:deterministic-histories}, identical histories give the same next action.
Suppose the algorithm stops within $k\in\mathbb{Z}_{\ge0}$ queries on every member of the family. The terminal histories are leaves of a tree of depth at most $k$. Each nonterminal node has at most three children, so there are at most $3^k$ leaves. A valid output identifies a single member. Thus
\[
 3^k\ge N\ge\frac1{4b_{\mathrm{int}}},\qquad
 k\ge\frac{\log\lambda-\log(15360)}{3\log3}.\qedhere
\]
\end{proof}

\subsection{Testing the proposed output}
\label{app:testing-output}

To prove \Cref{result:testing-output}, we simulate the algorithm on the unit cube and use the final test to check its proposed output.

\begin{proof}[Proof of \Cref{result:testing-output}]
For a completion $V$ set $f(\boldsymbol{x})\coloneqq 2\epsilon(\mu l)^{-1}V(\boldsymbol{z}+l\boldsymbol{x})$. With $\boldsymbol{y}=\boldsymbol{z}+l\boldsymbol{x}$, one test at $\boldsymbol{y}$ supplies the oracle answer at $\boldsymbol{x}$
\[
 \operatorname{Oracle}_f(\boldsymbol{x})=
 \left(\frac{2\epsilon}{\mu l}V(\boldsymbol{y}),\frac{2\epsilon}{\mu}\nabla V(\boldsymbol{y}),
       \frac{2\epsilon l}{\mu}\nabla^2 V(\boldsymbol{y})\right).
\]
Since $N_{\mathcal{Q}}(\boldsymbol{x})=N_{\mathcal{Q}_{\mathrm{test}}}(\boldsymbol{y})$, we have
\[
 \operatorname{Lip}_{\mathcal{Q}}(\nabla^2f)
 \le\frac{2\epsilon Ml^2}{\mu}\le L,\qquad
 \chi_f(\boldsymbol{x})=\frac{2\epsilon}{\mu}\chi_{V,\mathcal{Q}_{\mathrm{test}}}(\boldsymbol{y}).
\]

Suppose an algorithm always returns a valid output within $\lceil q_{\mathrm{test}}\rceil-2$ oracle queries. Simulate each query by one test. If the algorithm requests an extra query, choose a completion of the history just before that request. By \Cref{result:deterministic-histories}, the algorithm makes the same extra query on the corresponding scaled input, contradicting the budget.

Thus the simulation stops with some output $\boldsymbol{x}_{\mathrm{out}}$. Test $\boldsymbol{z}+l\boldsymbol{x}_{\mathrm{out}}$ as well. The extended history has length $k\le\lceil q_{\mathrm{test}}\rceil-1<q_{\mathrm{test}}$, so it too has a completion. Its scaled input reproduces the execution up to termination and satisfies $\chi_f(\boldsymbol{x}_{\mathrm{out}})\ge2\epsilon$, a contradiction.
\end{proof}

\subsection{Keeping the terminal grid vertex undetermined}
\label{app:planar-path}

We prove the planar answering rule needed for \Cref{result:planar-test-budget}.
In two dimensions one candidate center suffices. In Appendix~\ref{app:reading-planar-tests}
we choose it after the tests so that no test point lies in the square where the gradient
may be small. For the three-dimensional construction we allow a range of square sizes
and bound the probability of excluding a proposed center.

Write $n$ for $n_{\mathrm{pl}}$ in this planar construction. We use the tests and histories of Section~\ref{sec:planar-tests} with test points allowed anywhere in $\mathbb R^2$.

\pagebreak[2]
\begin{proposition}\label{result:planar-tests}
Let $n$ be a sufficiently large integer, $b_{\mathrm{pl}}\coloneqq n^{1/2}$, $D_0\coloneqq nb_{\mathrm{pl}}$ and $b_{\mathrm{pl}}\le h\le D_0n^{-1/2}$. Put $\alpha\coloneqq10^{-6}$ and $\mathcal J_{\mathrm{end}}\coloneqq\{n-\lfloor n/4\rfloor,\ldots,n-1\}$. Define
\[
 \boldsymbol{\zeta}_{ij}\coloneqq\bigl(\alpha b_{\mathrm{pl}}(i-j),D_0+b_{\mathrm{pl}}(i+j)\bigr),\qquad (i,j)\in \{0,\ldots,n-1\}^2.
\]
There is an adaptive answering rule for tests in $\mathbb{R}^2$ with the following property. Fix $q\in\mathbb{Z}_{\ge0}$ with $q\le n/32$ and any resulting history of $q$ tests at $\boldsymbol{y}^{[1]},\ldots,\boldsymbol{y}^{[q]}\in\mathbb{R}^2$. There are sets $\mathcal{J}_{1,\mathrm{hit}},\mathcal{J}_{2,\mathrm{hit}}\subseteq \mathcal J_{\mathrm{end}}$ with $\# \mathcal{J}_{1,\mathrm{hit}},\# \mathcal{J}_{2,\mathrm{hit}}\le q$ such that every planar center
\[
 \boldsymbol{\zeta}\in\{\boldsymbol{\zeta}_{ij}:i\in \mathcal J_{\mathrm{end}}\setminus \mathcal{J}_{1,\mathrm{hit}}\text{ and }j\in \mathcal J_{\mathrm{end}}\setminus \mathcal{J}_{2,\mathrm{hit}}\}
       \setminus\bigcup_{k=1}^q\bigl(\boldsymbol{y}^{[k]}+[-10^4h,10^4h]^2\bigr)
\]
admits a completion $g\in C^3(\mathbb{R}^2)$ of the planar test history. With $\mathcal{Q}_{\mathrm{test}}\coloneqq[-10D_0,10D_0]^2$, it satisfies
\[
 \|\mathrm D^3g(\boldsymbol{y})\|\le C\quad(\boldsymbol{y}\in\mathcal{Q}_{\mathrm{test}}),\qquad
 \|\nabla g(\boldsymbol{y})\|\ge1/8\quad\text{if }\|\boldsymbol{y}-\boldsymbol{\zeta}\|_\infty>h/2 .
\]
For $\boldsymbol{y}\in\partial\mathcal{Q}_{\mathrm{test}}$, $-\nabla g(\boldsymbol{y})$ is a feasible direction for $\mathcal{Q}_{\mathrm{test}}$. The constant $C$ is absolute.
\end{proposition}

Call a center \emph{surviving} if its indices avoid $\mathcal{J}_{1,\mathrm{hit}},\mathcal{J}_{2,\mathrm{hit}}$, respectively, and it lies outside all the closed squares in \Cref{result:planar-tests}. We first keep the choice of the terminal vertex open for all index pairs that pass the row and column exclusions.

\paragraph{Grid queries and path prefixes.}
Consider paths from zero in $\{0,\ldots,n-1\}^2$ with steps $\boldsymbol{e}_1,\boldsymbol{e}_2$. Off the path a grid query returns the empty answer. At a nonterminal vertex it returns the prefix through the successor with a nonterminal flag. At the terminal vertex it returns the whole path with a terminal flag. We give a rule for at most $n/32$ grid queries.

For $s=1,2$ let $\pi_s(\boldsymbol{x})\coloneqq x_s$. Starting with $\boldsymbol{v}=0$, $\iota=1$ and no grid queries, maintain a path prefix with last vertex $\boldsymbol{v}$, an index $\iota\in\{1,2\}$ and the set of queried grid vertices $\mathcal D$ with
\[
 v_\iota\notin\pi_\iota(\mathcal D),\qquad
 [0,v_s)\cap\mathbb{Z}\subseteq\pi_s(\mathcal D)\quad(s=1,2).
\]
Add the queried vertex $\boldsymbol{x}$ to $\mathcal D$. If $x_\iota=v_\iota$, put $\iota'\coloneqq3-\iota$, append steps $\boldsymbol{e}_{\iota'}$ while $v_{\iota'}\in\pi_{\iota'}(\mathcal D)$, updating $\boldsymbol{v}$ at each step, and set $\iota\gets \iota'$. Otherwise keep the path prefix and $\iota$. Answer the grid query using the resulting path prefix.

Each step leaves a distinct level in $\pi_{\iota'}(\mathcal D)$, so the inclusions persist and $v_s\le\#\mathcal D\le n/32$. The loop checks the condition $v_{\iota'}\in\pi_{\iota'}(\mathcal D)$ at most $\#\mathcal D+1$ times. The extension may be empty but advances if $\boldsymbol{x}=\boldsymbol{v}$ initially. The last vertex of the current prefix remains unqueried. During an extension, the unchanged coordinate $v_\iota$ (with $\iota$ taken before the update) differs from the $\iota$th coordinate of every earlier grid query. Thus earlier answers and successors are preserved.

For $\mathcal{J}_{s,\mathrm{hit}}\coloneqq \mathcal J_{\mathrm{end}}\cap\pi_s(\mathcal D)$ and any candidate terminal grid vertex $\boldsymbol{z}\in(\mathcal J_{\mathrm{end}}\setminus \mathcal{J}_{1,\mathrm{hit}})\times(\mathcal J_{\mathrm{end}}\setminus \mathcal{J}_{2,\mathrm{hit}})$, complete the path prefix first along $\boldsymbol{e}_{3-\iota}$ and then along $\boldsymbol{e}_\iota$ to $\boldsymbol{z}$. Both legs are forward since $n/32<\min \mathcal J_{\mathrm{end}}$ and avoid all queried vertices by their fixed coordinates $v_\iota,z_{3-\iota}$. Retain only the original path prefix for the next grid query.

\subsection{Constructing the function along the grid path}
\label{app:planar-function}

For \Cref{result:planar-tests} we construct a $C^3$ function along each grid path and bound its derivatives.
By Section~\ref{sec:planar-tests}, $S=0$ on $(-\infty,1/4]$, $S=1$ on $[3/4,\infty)$ and $S(1-t)=1-S(t)$. \mbox{The cutoff $\varphi$ is one on $(-\infty,1/2]$} and zero on $[1,\infty)$.
The switch $S$ of Section~\ref{sec:planar-tests} satisfies \mbox{$0\le S'\le35/8$}.
For $a>0$ define, using the switch functions of Section~\ref{sec:planar-tests},
\[
 P_a(t)\coloneqq\int_{-\infty}^t S_{-a,a}(v)\,\mathrm{d}v,\qquad
 R_a(t)\coloneqq a/4+P_{a/8}(|t|-a/4).
\]
Symmetry gives $P_a(t)=0$ for $t\le-a/2$ and $P_a(t)=t$ for $t\ge a/2$, with $|P_a(t)-\max\{t,0\}|\le a$. Thus $R_a$ is even, convex and $1$-Lipschitz, with
\[
 R_a(t)=a/4\quad (|t|\le a/8),\qquad R_a(t)=|t|\quad (|t|\ge3a/8).
\]
For $1\le j\le3$, $|R_a^{(j)}|\le C a^{1-j}$ and $\|\mathrm D^j(R_a\circ\|\cdot\|)(\boldsymbol{Y})\|\le C a^{1-j}$. Indeed the map is constant near zero, and for $\boldsymbol{Y}\ne0$ the first three derivative norms of $\|\cdot\|$ are at most $1,\|\boldsymbol{Y}\|^{-1},3\|\boldsymbol{Y}\|^{-2}$.

Fix a completed path of $r$ steps with terminal vertex in $\mathcal J_{\mathrm{end}}^2$. Use the parameters of \Cref{result:planar-tests} and put $w_{\mathrm{base}}\coloneqq\alpha b_{\mathrm{pl}}/4$. Write $(x_j,D_0+jb_{\mathrm{pl}})$ for the image under the grid map of the vertex after $j$ steps, $0\le j\le r$. Set $(\zeta_x,\zeta_y)\coloneqq(x_r,D_0+rb_{\mathrm{pl}})$ and $\boldsymbol{\zeta}\coloneqq(\zeta_x,\zeta_y)$. For $0\le j<r$ set
\[
 X_0(D_0+(j+t)b_{\mathrm{pl}})\coloneqq x_j+(x_{j+1}-x_j)S(t),\qquad 0\le t\le1,
\]
and extend constantly at both ends. For a point $(x,y)$ in the plane put
\[
 \begin{gathered}
 u\coloneqq y-\zeta_y,\quad W\coloneqq S_{-128h,-64h}(u),\\
 (X_1,w)\coloneqq(1-W)(X_0,w_{\mathrm{base}})+W(\zeta_x,2h),\quad z\coloneqq(x-X_1(y))/w(y),\\
 G\coloneqq R_{w_{\mathrm{base}}}(y)+R_{w_{\mathrm{base}}}(x)/8,\qquad \psi(z)\coloneqq R_{1/2}(z)-1/8,\\
 L_1\coloneqq-10D_0-\zeta_y+R_h(u)+w\psi(z),\\
 F\coloneqq S_{-D_0/2,-D_0/4}(y)\,C_1(z)C_{2h}(\max\{u,0\}),\\
 g\coloneqq(1-F)G+FL_1,\qquad C_{\mathrm{end}}\coloneqq C_h(x-\zeta_x)C_h(u).
 \end{gathered}
\]

\pagebreak[2]
\begin{lemma}\label{result:planar-estimates}
We have $g\in C^3(\mathbb{R}^2)$ and $g(x,y)=G(x,y)$ for $\|(x,y)\|_\infty\ge4D_0$. Moreover,
\[
 \begin{gathered}
 \|\mathrm D^j g(x,y)\|\le\frac{C D_0}{b_{\mathrm{pl}}^j}
   \qquad \text{if }\|(x,y)\|_\infty\le60D_0,\quad 0\le j\le3,\\
 \|\mathrm D^j g(x,y)\|\le\frac{C}{h^{j-1}}
   \qquad \text{if }\|(x,y)-\boldsymbol{\zeta}\|_\infty\le h/2,\quad 1\le j\le3,\\
 g(x,y)=-10D_0-\zeta_y+h/4
   \qquad \text{if }\|(x,y)-\boldsymbol{\zeta}\|_\infty\le h/8 .
 \end{gathered}
\]
For every $A\ge0$,
\begin{equation}\label{eq:planar-depth}
 \|\nabla(g-A C_{\mathrm{end}})\|\ge1/8\qquad\text{if }\|(x,y)-\boldsymbol{\zeta}\|_\infty>h/2 .
\end{equation}
\end{lemma}
\begin{proof}[Proof of \Cref{result:planar-estimates}]
We have $5D_0/2\le \zeta_y<3D_0$, $h/D_0\le n^{-1/2}$ and $|X_0'|\le5\alpha$. Where $W$ changes, $|\zeta_x-X_0|\le640\alpha h$. Hence
\[
 |X_1|\le\alpha D_0,\qquad |X_1'|+|w'|\le50\alpha+35/256<1/4.
\]
For $j=2,3$ we similarly obtain $|X_1^{(j)}|+|w^{(j)}|=O(b_{\mathrm{pl}}^{1-j})$. Write $\operatorname{supp}F$ for the closure of $\{(x,y):F(x,y)\ne0\}$ in the plane. On this support we have $|z|\le1$, $-D_0/2\le y\le \zeta_y+2h$ and $G-L_1\ge8D_0$ for large $n$. In particular, $|y|\le3D_0+2h<4D_0$ and $|x|\le\alpha D_0+2h<4D_0$, so $g=G$ outside the open square of half-side $4D_0$.

On $\operatorname{supp}F$, differentiating $wz=x-X_1$ gives, for $1\le j\le3$,
\[
 \|\mathrm D^j z\|=O(b_{\mathrm{pl}}^{1-j}/w),\qquad
 \|\mathrm D^j(w\psi(z))\|=O(b_{\mathrm{pl}}^{1-j}),\qquad
 \|\mathrm D^jF\|=O(b_{\mathrm{pl}}^{-j}).
\]
The factor $C_{2h}(\max\{u,0\})$ is constant near $u=0$. Thus $g$ is $C^3$ on the plane, and the product rule gives the bounds on the square $\|(x,y)\|_\infty\le60D_0$. On $\|(x,y)-\boldsymbol{\zeta}\|_\infty\le h$ we have $X_1=\zeta_x$, $w=2h$ and $F=1$. Since $2hR_{1/2}(t/(2h))=R_h(t)$,
\[
 g=-10D_0-\zeta_y+R_h(u)+R_h(x-\zeta_x)-h/4 .
\]
This gives the derivative bounds on the square of half-side $h/2$ about $\boldsymbol{\zeta}$ and the constant value on the square of half-side $h/8$. Since $R_h$ is nondecreasing and $C_h$ nonincreasing with distance from zero, $\langle\nabla g,\nabla C_{\mathrm{end}}\rangle\le0$, also at the boundary by continuity. For $h/2<\|(x,y)-\boldsymbol{\zeta}\|_\infty\le h$ one of the two $R_h$ derivatives has magnitude one, so $\|\nabla(g-A C_{\mathrm{end}})\|\ge\|\nabla g\|\ge1$ for $A\ge0$.

Outside the square of half-side $h$, $C_{\mathrm{end}}$ vanishes locally. Fix a point $(x,y)$ in this region and a vector $\boldsymbol{T}\in\mathbb R^2$. We write $\mathrm Dg(x,y)[\boldsymbol{T}]$ for the differential of $g$ at $(x,y)$ applied to $\boldsymbol{T}$ and suppress this common base point below. For \eqref{eq:planar-depth}, $G\ge L_1$ on $\operatorname{supp}F$ gives
\[
 \mathrm Dg(x,y)[\boldsymbol{T}]\ge(1-F)\mathrm DG[\boldsymbol{T}]+F\mathrm DL_1[\boldsymbol{T}]\qquad\text{if }\mathrm DF[\boldsymbol{T}]\le0 .
\]
Let $\operatorname{sign}$ take the values $-1,0,1$ on negative, zero and positive arguments, respectively. If $|z|\ge1/2$, take $\boldsymbol{T}\coloneqq2\operatorname{sign}(z)\boldsymbol{e}_1+\mathbf{1}_{\{y>D_0\}}\boldsymbol{e}_2$. For $y\le D_0$ we have $X_1=0$ and $|x|\ge w_{\mathrm{base}}/2$, so $\mathrm DG[\boldsymbol{T}]=1/4$. For $y>D_0$ it is at least $3/4$. On $1/2\le|z|\le1$, $w\mathrm D|z|[\boldsymbol{T}]\ge2-|X_1'|-|w'|>0$, and both longitudinal factors are nonincreasing along $\boldsymbol{T}$. Thus $\mathrm DF[\boldsymbol{T}]\le0$. Since $w\psi(z)=|x-X_1|-w/8$, $\mathrm DL_1[\boldsymbol{T}]\ge2-1-|X_1'|-|w'|/8\ge3/4$. Dividing by $2$ for $y\le D_0$ and by $\sqrt5$ otherwise gives the bound.

If $|z|<1/2$, then $|u|>h$, since otherwise $X_1=\zeta_x$ and $w=2h$. Take $\boldsymbol{T}\coloneqq\operatorname{sign}(u)\boldsymbol{e}_2$. As $0\le\psi\le1/2$ and $|\psi'|\le1$, $|w'(\psi-z\psi')-X_1'\psi'|\le1/4$, giving $\mathrm DL_1[\boldsymbol{T}]\ge3/4$. For $F<1$, either $y<-D_0/4$ or $u>h$, so $\mathrm DG[\boldsymbol{T}]=1$ and $\mathrm DF[\boldsymbol{T}]\le0$. At $F=1$ we have $\mathrm DF[\boldsymbol{T}]=0$. On $\partial[-10D_0,10D_0]^2$, $g=G$ locally, so $-\nabla g$ is a feasible direction for $\mathcal{Q}_{\mathrm{test}}$.
\end{proof}

\subsection{Answering planar tests before choosing the planar center}
\label{app:reading-planar-tests}

\begin{proof}[Proof of \Cref{result:planar-tests}]
Use the grid rule of Appendix~\ref{app:planar-path} to recover at most one step of the interpolation in Appendix~\ref{app:planar-function} for each planar test $(x,y)$.

For $y\ge3D_0$ answer with the triple of $G$. For $y<D_0$ take $X_0=0$. For $D_0\le y<3D_0$ put $\tau\coloneqq(y-D_0)/b_{\mathrm{pl}}$ and $j\coloneqq\lfloor\tau\rfloor$. Make one grid query by rounding each coordinate of
\[
 \left(\frac{\tau+x/(\alpha b_{\mathrm{pl}})}2,\frac{\tau-x/(\alpha b_{\mathrm{pl}})}2\right),
\]
to the nearest integer in $\{0,\ldots,n-1\}$, breaking ties down in the first coordinate and up in the second. If the returned prefix omits the edge from level $j$ to level $j+1$ (including an empty answer), return the triple of $G$. Otherwise compute $X_0$ from that edge. In both cases where $X_0$ is specified, below $D_0$ or by interpolation, set $z_0\coloneqq(x-X_0)/w_{\mathrm{base}}$ and return the triple of
\[
 G+S_{-D_0/2,-D_0/4}(y)C_1(z_0)(-10D_0-y+w_{\mathrm{base}}\psi(z_0)-G).
\]

After $q$ planar tests, $\#\mathcal D\le q$. Fix a surviving planar center $\boldsymbol{\zeta}$ and take the grid path from Appendix~\ref{app:planar-path} ending at the corresponding vertex. This path agrees with all grid answers. Below $\zeta_y-128h$ the formula with $X_0$ from that path is exact. There, if $y\ge D_0$ and $|z_0|\le1$, write $\tau=j+t$. Relative to the start of the step, the two displacements on the unchanged and moving axes are $(t-S(t))/2$ and $(t+S(t))/2$, each with error at most $w_{\mathrm{base}}/(2\alpha b_{\mathrm{pl}})=1/8$. Since $|t-S(t)|\le1/2$ by monotonicity and symmetry, they lie in $[-3/8,3/8]$ and $[-1/8,9/8]$. Rounding therefore selects one of the two vertices of step $j$. If it selects the initial vertex, the returned prefix includes its successor. If it selects the other vertex, the prefix already contains the step. Thus either answer determines the required edge. The interpolation is constant near each join, and the correction vanishes locally for $|z_0|>1$.

For $-128h\le y-\zeta_y\le2h$, the square exclusion for $\boldsymbol{\zeta}$ gives $|x-\zeta_x|>10^4h$, while $X_1$ and any recovered $X_0$ lie within $640\alpha h$ of $\zeta_x$. Both formulas equal $G$ locally. Higher up the cutoff vanishes and the step is absent. Thus the triples of $g$ agree with all planar test answers. Apply \Cref{result:planar-estimates} with $D_0=b_{\mathrm{pl}}^3$.
\end{proof}

\paragraph{Counting centers for the planar lower bound.}
To apply the general construction we must check that at least one center remains available.

\begin{proof}[Proof of \Cref{result:planar-test-budget}]
For the two-dimensional lower bound, take $h=b_{\mathrm{pl}}$ and restrict the answering rule to test points in $\mathcal{Q}_{\mathrm{test}}=[-10D_0,10D_0]^2$. Inverting the map $(i,j)\mapsto \boldsymbol{\zeta}_{ij}$ shows that a square of half-side $10^4b_{\mathrm{pl}}$ contains at most an absolute number $C_{\mathrm{grid}}$ of planar centers. Choose a sufficiently small absolute constant $c\in(0,1/32]$. By \Cref{result:planar-tests}, after any resulting history of $q\le cn$ tests the number of remaining centers is at least
\[
 (\#\mathcal J_{\mathrm{end}})^2-2q\,\#\mathcal J_{\mathrm{end}}-C_{\mathrm{grid}}q\ge\frac{(\#\mathcal J_{\mathrm{end}})^2}{2},
 \qquad \#\mathcal J_{\mathrm{end}}\ge n/5 .
\]
Choose one such planar center. Each test point lies outside the closed square of half-side $h/2$ about this center by the square exclusion in \Cref{result:planar-tests}. By \Cref{result:taylor-and-residual-estimates} and feasibility of $-\nabla g$ at the boundary, $\chi_{g,\mathcal{Q}_{\mathrm{test}}}(\boldsymbol{y}^{[k]})=\|\nabla g(\boldsymbol{y}^{[k]})\|\ge1/8$ for $1\le k\le q$. Integration along segments gives $\operatorname{Lip}_{\mathcal{Q}_{\mathrm{test}}}(\nabla^2g)\le C$.
\end{proof}

\begin{proof}[Proof of the two-dimensional lower bound in \Cref{result:deterministic-complexity}]
Use \Cref{result:planar-test-budget} with its constants $c,C$. The side length is $20n^{3/2}$. The guarantee for histories of length at most $cn$ applies in particular to every prefix of length strictly less than $cn$.
For sufficiently large $\lambda$, take the largest $n\in\mathbb{Z}_{\ge1}$ with $2C(20n^{3/2})^2/(1/8)\le\lambda$. Then $n=\Theta(\lambda^{1/3})$, and \Cref{result:testing-output} with $l=20n^{3/2}$ and test threshold $cn>1$ yields
$T_2^{\mathrm{det}}(\epsilon,L)\ge\lceil cn\rceil-1=\Omega(\lambda^{1/3})$.
\end{proof}

\paragraph{Exclusion probabilities for a nonuniform choice.}
For the application in Appendix~\ref{app:three-activation}, fix $q\le n/32$ planar tests and then a trial law. Write $\mathbb P$ for probability under this law. Discard mass $\delta_0$. Each remaining trial specifies a grid index $(i,j)$, its planar center $\boldsymbol{\zeta}_{ij}$ and, when needed, a second image. Suppose the remaining mass under the original law is at most $p_{\mathrm{line}}$ per grid row or grid column and $p_{\mathrm{sq}}$ per excluded square in the corresponding image. Each planar test excludes at most one grid row, one grid column and one square of half-side $10^4h$. With $q'$ further squares the union bound gives
\begin{equation}\label{eq:planar-loss}
 \mathbb{P}[\text{discarded trial}]\le\delta_0+2q p_{\mathrm{line}}+(q+q')p_{\mathrm{sq}} .
\end{equation}

\section{Local estimates and counting tests}
\label{app:local-estimates}

For \Cref{result:outer-box} and the two constructions of Section~\ref{sec:local-constructions} we bound derivatives at joins, protect earlier answers and construct branches. We then count tests and estimate the measure of available exits.

\subsection{Gradient bounds across cutoff transitions}
\label{app:interpolation}

We control cancellation of longitudinal slopes by differentiating the coefficient of the decreasing function in the transverse variables. Use $\varphi$ from Section~\ref{sec:planar-tests} and $C_r,\operatorname{Interp}_F$ from Section~\ref{sec:local-problem}. Here we allow any fixed partition into one or two orthogonal coordinate blocks in the product defining $C_r$. Thus the interpolation $\operatorname{Interp}_{C_r(\boldsymbol{Y})}(G,H)$ with weight $C_r(\boldsymbol{Y})$ equals $H$ when $\max_i\|[\boldsymbol{Y}]^{(i)}\|\le r/2$ and $G$ when $\max_i\|[\boldsymbol{Y}]^{(i)}\|\ge r$.

The first three derivatives of $C_1$ are bounded, and
\begin{equation}\label{eq:cutoff-gradient}
 \|\nabla C_1\|\ge2C_1(1-C_1).
\end{equation}
Indeed $-\varphi'$ increases on $[1/2,3/4]$. Thus $1-\varphi(t)\le-\varphi'(t)/4$ there and $\varphi(t)\le-\varphi'(t)/4$ on $[3/4,1]$ by symmetry. Hence $-\varphi'\ge4\varphi(1-\varphi)$. At the point $\boldsymbol{Y}$ in question let $\varphi_{\min}(\boldsymbol{Y})$ be the minimum of the block factors and choose a block attaining it. Then $C_1(\boldsymbol{Y})\ge \varphi_{\min}(\boldsymbol{Y})^2$. Differentiation in the radial direction of this block gives
$\|\nabla C_1(\boldsymbol{Y})\|\ge4C_1(\boldsymbol{Y})(1-\varphi_{\min}(\boldsymbol{Y}))\ge2C_1(\boldsymbol{Y})(1-C_1(\boldsymbol{Y}))$ whenever $0<C_1(\boldsymbol{Y})<1$.

At a common point of differentiability $\boldsymbol{x}$ of $G,H,F$, fix a direction $\boldsymbol{T}$. If $G(\boldsymbol{x})\ge H(\boldsymbol{x})$, $0\le F(\boldsymbol{x})\le1$ and $\mathrm DF(\boldsymbol{x})[\boldsymbol{T}]\le0$, the term $-(G(\boldsymbol{x})-H(\boldsymbol{x}))\mathrm DF(\boldsymbol{x})[\boldsymbol{T}]$ in the product rule is nonnegative. Hence
\[
 \mathrm D\operatorname{Interp}_F(G,H)(\boldsymbol{x})[\boldsymbol{T}]\ge\min\{\mathrm DG(\boldsymbol{x})[\boldsymbol{T}],\mathrm DH(\boldsymbol{x})[\boldsymbol{T}]\}.
\]

\pagebreak[2]
\begin{lemma}\label{result:opposite-slopes}
In local coordinates $(t,\boldsymbol{y})$ with one or two orthogonal transverse coordinate blocks, let $G,P,H,r$ be differentiable functions of $t$ with $G\ge P>H$ and $r>0$. Take $C\equiv1$ or $C=C_B(\boldsymbol{y})$ for a constant $B>0$. Set
\[
 \begin{gathered}
 E\coloneqq C_{r(t)}(\boldsymbol{y}),\qquad F\coloneqq CE,\\
 V\coloneqq\operatorname{Interp}_C(G,\operatorname{Interp}_E(P,H))=G-(G-P)C-(P-H)F .
 \end{gathered}
\]
Thus $F$ is the coefficient of $H$. Suppose that for some $K\ge1$,
\[
 G',P',-H'\ge K^{-1},\qquad |r'|\le K,\qquad
 \max\{G',P'\}-H'\le K\frac{P-H}{r}.
\]
Then $\|\nabla_{t,\boldsymbol{y}}V\|\ge(16K^2)^{-1}$. Suppose that $\varPhi$ is a differentiable change from physical to local coordinates with a differentiable local inverse. If $K_{\mathrm{inv}}>0$ and $\|\mathrm D\varPhi^{-1}(t,\boldsymbol{y})\|_{\mathrm{op}}\le K_{\mathrm{inv}}$, the gradient norm in physical coordinates is at least $(16K^2 K_{\mathrm{inv}})^{-1}$.
\end{lemma}
\begin{proof}[Proof of \Cref{result:opposite-slopes}]
The radial derivatives in each block have the same sign, so
\[
 \|\nabla_{\boldsymbol{y}} V\|\ge(P-H)\|\nabla_{\boldsymbol{y}} F\|
 \ge(P-H)\max\{E\|\nabla_{\boldsymbol{y}} C\|,C\|\nabla_{\boldsymbol{y}} E\|\}.
\]
By monotonicity a cutoff of minimum radius (take $E$ if $C\equiv1$) has value $\min\{C,E\}$. Its radius is at most $r$, so \eqref{eq:cutoff-gradient} gives
$\|\nabla_{\boldsymbol{y}} F\|\ge2F(1-\min\{C,E\})/r\ge F(1-F)/r$
since $F\ge\min\{C,E\}^2$.

Holding the cutoffs $C,E$ fixed gives the longitudinal slope $a_0\coloneqq(1-C)G'+(C-F)P'+FH'$. Each block has norm at most $r$ on the support of $E=C_1(\boldsymbol{y}/r)$, so
\[
 \left|a_0-\frac{\partial V}{\partial t}\right|
 =(P-H)C\left|\frac{\partial E}{\partial t}\right|
 \le\sqrt2 K(P-H)C\|\nabla_{\boldsymbol{y}} E\|\le\sqrt2 K\|\nabla_{\boldsymbol{y}} V\|.
\]
Since $a_0-H'\le(1-F)(\max\{G',P'\}-H')$, changing $H'$ to $-H'$ in $a_0$ gives
\[
 \begin{aligned}
 K^{-1}&\le a_0-2FH'=(1-2F)a_0+2F(a_0-H')\\
 &\le |a_0|+2KF(1-F)(P-H)/r\\
 &\le\left|\frac{\partial V}{\partial t}\right|+(2+\sqrt2)K\|\nabla_{\boldsymbol{y}} V\|
 \le16K\|\nabla_{t,\boldsymbol{y}} V\|.
 \end{aligned}
\]
In physical coordinates the function is $V\circ\varPhi$. Apply the chain rule to $V=(V\circ\varPhi)\circ\varPhi^{-1}$ for the second bound.
\end{proof}

For a single transition take $C\equiv1$ and $P=G$. In a translating frame $(t,\boldsymbol{y}-Z(t))$ the inverse differential is bounded when $Z'$ is bounded. For $C=C_B(\boldsymbol{y})$ the choice $r=2B$ gives $\operatorname{Interp}_C(G,H)$, while $r\le B/2$ places the inner correction where $C=1$.

\paragraph{Derivatives and joins.}
By the product rule, multiplying a difference with derivative bounds $O(s^{3-j})$, $0\le j\le3$, by a cutoff with bounds $O(s^{-j})$ preserves the former bounds. Use $s=B$ for $C$ and $s=r$ for $F$ since in our joins $r\le2B$ and $r^{(j)}=O(r^{1-j})$ for $1\le j\le3$. Under a coordinate change with derivatives $O(s^{1-j})$, $1\le j\le3$, each term of order $j$ with $k$ derivatives on the correction and $k$ factors from the map is $O(s^{3-k}s^{k-j})=O(s^{3-j})$, also for mixed derivatives.

We insert children by isometries where the surrounding function equals their background, retaining the exact bounds. Adjacent formulas agree near common end sections.

\subsection{Protecting earlier test answers}
\label{app:changes-of-direction}

To preserve earlier test answers in the two constructions of Section~\ref{sec:local-constructions}, we construct cutoffs that make the correction vanish near the earlier test points.

In this subsection, $m$ denotes the dimension of the space on which the distance function is defined. For an empty list put $P_{\mathrm{old}}=0$.
Given finitely many nonempty closed sets $\mathcal{E}_i\subseteq\mathbb{R}^m$ with radii $r_i>0$, fix either the Euclidean or the maximum norm for all point-to-set distances. Denote the latter distance by $\operatorname{dist}_\infty$ when the distinction matters. In both cases let $\eta$ be the kernel obtained by normalizing $\varphi(5\|\boldsymbol{z}\|)$ to have integral one, with $\|\boldsymbol{z}\|$ Euclidean. For a nonempty list and $\sigma>0$ set
\[
 \begin{gathered}
 d_{\mathrm{old}}(\boldsymbol{\xi})\coloneqq\max_i\{r_i-\operatorname{dist}(\boldsymbol{\xi},\mathcal{E}_i)\},\\
 d_\sigma(\boldsymbol{\xi})\coloneqq\int_{\mathbb{R}^m}d_{\mathrm{old}}(\boldsymbol{\xi}+\sigma \boldsymbol{z})\eta(\boldsymbol{z})\,\mathrm{d}\boldsymbol{z},\qquad
 P_{\mathrm{old}}(\boldsymbol{\xi},\sigma)\coloneqq S(d_\sigma(\boldsymbol{\xi})/\sigma-1).
 \end{gathered}
\]
Smoothing the function $d_{\mathrm{old}}$ preserves the required monotonicity as a passage widens or moves past these points. For a nonempty list, $P_{\mathrm{old}}$ inherits directional monotonicity of $d_{\mathrm{old}}$. We justify differentiation under the integral below. By the $1$-Lipschitz property and the kernel support,
\[
 |d_\sigma-d_{\mathrm{old}}|\le\sigma/4,\qquad
 \left|\frac{\partial d_\sigma}{\partial\sigma}\right|\le1/4 .
\]
In particular $P_{\mathrm{old}}=1$ locally where $d_{\mathrm{old}}>2\sigma$, and
taking the support relative to $\mathbb R^m\times(0,\infty)$, we have $\operatorname{supp}P_{\mathrm{old}}\subseteq\{(\boldsymbol{\xi},\sigma):d_{\mathrm{old}}(\boldsymbol{\xi})\ge\sigma\}$.
Where the switch can vary, $5/4\le d_\sigma/\sigma\le7/4$, so
\[
 \frac{\partial}{\partial\sigma}\left(\frac{d_\sigma}{\sigma}\right)
 \le\frac1{4\sigma}-\frac5{4\sigma}=-\frac1{\sigma}.
\]
Hence $P_{\mathrm{old}}$ is nonincreasing in $\sigma$ at fixed $\boldsymbol{\xi}$.

To justify differentiation, put $K_{\boldsymbol{\xi},\sigma}(\boldsymbol{u})\coloneqq\sigma^{-m}\eta((\boldsymbol{u}-\boldsymbol{\xi})/\sigma)$. Taking derivatives in $(\boldsymbol{\xi},\sigma)$ of order $1\le j\le3$ gives
\[
 \int_{\mathbb{R}^m}\mathrm D^j K_{\boldsymbol{\xi},\sigma}(\boldsymbol{u})\,\mathrm{d}\boldsymbol{u}=0,\qquad
 \int_{\mathbb{R}^m}\|\mathrm D^j K_{\boldsymbol{\xi},\sigma}(\boldsymbol{u})\|\,\mathrm{d}\boldsymbol{u}=O_m(\sigma^{-j}).
\]
The supports are locally contained in a common compact set for $\sigma>0$. Subtract $d_{\mathrm{old}}(\boldsymbol{\xi})$ inside the differentiated integral. The remaining difference is at most $\sigma/4$ on the support. Thus $\|\mathrm D^j d_\sigma\|=O_m(\sigma^{1-j})$ jointly in $(\boldsymbol{\xi},\sigma)$ and $\|\mathrm D^jP_{\mathrm{old}}\|=O_m(\sigma^{-j})$.

For a nondecreasing width $B(x)\ge h>0$ and center $X(x)$ put $\boldsymbol{\xi}\coloneqq(\boldsymbol{y}-X)/B$, $\sigma\coloneqq h/B$. For the old test points $(x_i,\boldsymbol{y}_i)$ use $\mathcal{E}_i=\{(\boldsymbol{y}_i-X(x_i))/B(x_i)\}$ and $r_i=16h/B(x_i)$. At $(x_i,\boldsymbol{y}_i)$ we have $d_{\mathrm{old}}(\boldsymbol{\xi})\ge r_i=16\sigma$. If $X$ and $B$ are continuous at $x_i$, then $d_{\mathrm{old}}(\boldsymbol{\xi})>2\sigma$ near $(x_i,\boldsymbol{y}_i)$, so $1-P_{\mathrm{old}}(\boldsymbol{\xi},\sigma)$ vanishes there. With $\boldsymbol{\xi}$ and the pairs $(\mathcal{E}_i,r_i)$ fixed, this factor is nonincreasing as $B$ increases. If $(\boldsymbol{\xi},\sigma)\in\operatorname{supp}P_{\mathrm{old}}$, then $r_i-\operatorname{dist}(\boldsymbol{\xi},\mathcal{E}_i)\ge h/B$ for some $i$, so
\begin{equation}\label{eq:protected-point}
 B(x_i)\le16B(x),\qquad \left\|\frac{B(x_i)}{B(x)}(\boldsymbol{y}-X(x))-(\boldsymbol{y}_i-X(x_i))\right\|\le16h .
\end{equation}
Use the chosen norm in this estimate. In particular, if $\|\boldsymbol{y}-X(x)-B(x)\boldsymbol{v}\|\le c_{\mathrm{err}}h$ for some $c_{\mathrm{err}}\ge0$, then the same old test point satisfies
\[
 \|\boldsymbol{y}_i-X(x_i)-B(x_i)\boldsymbol{v}\|\le16h+\frac{B(x_i)}{B(x)}c_{\mathrm{err}}h
 \le16(1+c_{\mathrm{err}})h .
\]
Fix $K_1\ge1$ and suppose $\|X^{(j)}\|+|B^{(j)}|\le K_1h^{1-j}$ for $1\le j\le3$. Where $\|\boldsymbol{\xi}\|\le K_1$, differentiating $B\boldsymbol{\xi}=\boldsymbol{y}-X$ and $B\sigma=h$ successively and using $B\ge h$ bounds the derivatives of order $j$ of both arguments by $O_{K_1}(h^{1-j}/B)$. In the chain rule for the composite cutoff, a term with $k$ differentiated arguments has size
\[
 O_{m,K_1}\bigl((B/h)^k h^{k-j}B^{-k}\bigr)=O_{m,K_1}(h^{-j}),\qquad 1\le k\le j\le3.
\]

For old test points $(\boldsymbol{y}_i,t_i)\in\mathbb R^q\times\mathbb R$ use the construction in dimension $q+1$. Take positive scales $h,R$ with $h/R\to0$. Use the distance in the maximum norm to each ray
\[
 \mathcal{E}_i\coloneqq\{\boldsymbol{y}_i\}\times[\min\{t_i,R/2\},\infty),\qquad
 r_i\coloneqq5h,\qquad \sigma\coloneqq h.
\]
Since
$\operatorname{dist}((\boldsymbol{y},t),\mathcal{E}_i)=\max\{\|\boldsymbol{y}-\boldsymbol{y}_i\|_\infty,\min\{t_i,R/2\}-t\}$,
$1-P_{\mathrm{old}}$ is nonincreasing in $t$ and vanishes near the old test points. The factor $1-P_{\mathrm{old}}$ equals one outside the $4h$ neighborhoods of the rays and, for sufficiently small $h/R$, depends only on $\boldsymbol{y}$ for $t\ge3R/4$.

\subsection{Branching to a finite set of centers}
\label{app:branching}

For the three-dimensional construction in Section~\ref{sec:local-constructions} we split a passage while preserving the gradient and third derivative bounds. The child cutoffs first appear where the parent cutoff is constant in the branching coordinate.

For orthogonal coordinate blocks $\boldsymbol{p},\boldsymbol{z}$ and radii $r,h>0$ write $C_{r,h}(\boldsymbol{p},\boldsymbol{z})\coloneqq\varphi(\|\boldsymbol{p}\|/r)\varphi(\|\boldsymbol{z}\|/h)$. Let $\pi$ map a finite set of child centers onto a set of parent centers in the space of the $\boldsymbol{p}$ block. Suppose $L\ge A\ge30h$, $h\ge1$ and, for all child centers $\boldsymbol{u},\boldsymbol{v}$,
\[
 \begin{gathered}
 \|\boldsymbol{u}-\pi \boldsymbol{u}\|\le A,\qquad \langle \boldsymbol{u}-\boldsymbol{v},\pi \boldsymbol{u}-\pi \boldsymbol{v}\rangle\ge0,\\
 \|\boldsymbol{u}-\boldsymbol{v}\|\ge5A/6\quad(\boldsymbol{u}\ne \boldsymbol{v}),\qquad
 \|\pi \boldsymbol{u}-\pi \boldsymbol{v}\|\ge A\quad(\pi \boldsymbol{u}\ne\pi \boldsymbol{v}).
 \end{gathered}
\]
Retain any nonempty set $\mathcal{U}'$ of child centers and the parent set $\pi(\mathcal{U}')$. For $0\le t\le L$ set
\[
 \begin{gathered}
 \sigma_{\mathrm{br}}\coloneqq S_{0,L}(t),\quad c_{\boldsymbol{u}}\coloneqq (1-\sigma_{\mathrm{br}})\pi \boldsymbol{u}+\sigma_{\mathrm{br}}\boldsymbol{u},\quad
 \beta\coloneqq S_{1/3,7/20}(A\sigma_{\mathrm{br}}/h),\\
 r\coloneqq h(2/15+(13/15)S_{1/4,1/2}(\sigma_{\mathrm{br}})),\\
 C\coloneqq (1-\beta)\sum_{\boldsymbol{a}\in\pi(\mathcal{U}')} C_{h,h}(\boldsymbol{p}-\boldsymbol{a},\boldsymbol{z})
       +\beta\sum_{\boldsymbol{u}\in \mathcal{U}'} C_{r,h}(\boldsymbol{p}-c_{\boldsymbol{u}},\boldsymbol{z}).
 \end{gathered}
\]
For each retained child center $\boldsymbol{u}$, the trajectory $c_{\boldsymbol{u}}$ starts at the parent center $\pi \boldsymbol{u}$. Use the interpolation $\operatorname{Interp}_C(G,P)$ with $G\coloneqq t+G_0$, $P\coloneqq t+P_0$. For a correction along one retained trajectory $c_{\boldsymbol{u}}$, let $H\coloneqq H_0-t$ and take a radius $g>0$ and offsets $\zeta_{\boldsymbol{p}}(t),\zeta_{\boldsymbol{z}}(t)$ in the $\boldsymbol{p}$ and $\boldsymbol{z}$ blocks, respectively. One may add
\begin{equation}\label{eq:branch-correction}
 C_{g,g}(\boldsymbol{p}-c_{\boldsymbol{u}}-\zeta_{\boldsymbol{p}},\boldsymbol{z}-\zeta_{\boldsymbol{z}})(H-P).
\end{equation}
\begin{lemma}\label{result:branching}
Suppose $K\ge1$ and $0\le G-P\le Kh^3$. When using \eqref{eq:branch-correction} assume in addition that
\[
 1\le g\le h/1000,\quad g\le P-H\le Kg^3,\quad
 \|\zeta_i\|\le h/16,\quad \|\zeta_i^{(j)}\|=O_K(h^{1-j})
 \quad(i=\boldsymbol{p},\boldsymbol{z},\ 1\le j\le3).
\]
Then $0\le C\le1$. When the correction \eqref{eq:branch-correction} is used, $C=1$ near its support. At $t=0,L$ the cutoffs are the parent and child cutoffs of width $h$, respectively. On $\operatorname{supp}C$ we have $\|\boldsymbol{z}\|\le h$ and $\min_{\boldsymbol{u}}\|\boldsymbol{p}-c_{\boldsymbol{u}}\|\le2h$. Let $V$ be $\operatorname{Interp}_C(G,P)$ with or without the correction \eqref{eq:branch-correction}. Then $\|\nabla V\|\ge\mu$ and $\|\mathrm D^3V\|\le M$ for some $\mu,M>0$ depending only on the fixed bounds.
\end{lemma}
\begin{proof}[Proof of \Cref{result:branching}]
When $\beta>0$ and $\boldsymbol{u}\ne \boldsymbol{v}$, the nonnegative cross term gives $\|c_{\boldsymbol{u}}-c_{\boldsymbol{v}}\|\ge \sigma_{\mathrm{br}}\|\boldsymbol{u}-\boldsymbol{v}\|\ge5A\sigma_{\mathrm{br}}/6$. For $\sigma_{\mathrm{br}}\le1/4$ this is at least $5h/18>2r$ since $A\sigma_{\mathrm{br}}\ge h/3$. Otherwise it exceeds $5A/24>2h$. Thus each contributing sum has disjoint supports.

For $\beta<1$, $\|c_{\boldsymbol{u}}-\pi \boldsymbol{u}\|\le A\sigma_{\mathrm{br}}\le7h/20$ and $r=2h/15$. Since $7/20+2/15<1/2$, the support of each child cutoff lies where the parent's $\boldsymbol{p}$-factor equals one. Thus for $0<\beta<1$ the child sum is bounded by the parent sum. We obtain $0\le C\le1$ and the support bound since each parent has a retained child. The endpoints follow from $\sigma_{\mathrm{br}}=0,1$.

Outside the support of the correction \eqref{eq:branch-correction}, or everywhere if it is omitted, increase $t$ at unit speed, fixing $\boldsymbol{z}$ and holding $(\boldsymbol{p}-c_{\boldsymbol{u}})/r$ fixed if $\beta C_{r,h}(\boldsymbol{p}-c_{\boldsymbol{u}},\boldsymbol{z})>0$, and $\boldsymbol{p}$ otherwise. The tangent $\boldsymbol{T}$ at $(t,\boldsymbol{p},\boldsymbol{z})$ is bounded since the speed in $\boldsymbol{p}$ is at most $\|c_{\boldsymbol{u}}'\|+|r'|$ in the moving case. Each contributing parent or child cutoff has zero directional derivative along $\boldsymbol{T}$. \mbox{Indeed, when $\boldsymbol{p}$ moves and $\beta<1$, the parent's} $\boldsymbol{p}$-factor equals one nearby. Thus $\beta'\ge0$ and the comparison give $\mathrm DC(t,\boldsymbol{p},\boldsymbol{z})[\boldsymbol{T}]\le0$ and $\mathrm DV(t,\boldsymbol{p},\boldsymbol{z})[\boldsymbol{T}]\ge1$.

On the support of \eqref{eq:branch-correction} each block is within $h/16+g<h/15\le r/2$ of the chosen trajectory. Hence the child cutoff is one nearby, as is the parent cutoff whenever $\beta<1$. Thus $C=1$ locally. Apply \Cref{result:opposite-slopes} for $P,H$ in $(t,\boldsymbol{p}-c_{\boldsymbol{u}}-\zeta_{\boldsymbol{p}},\boldsymbol{z}-\zeta_{\boldsymbol{z}})$ with radius $g$, bounded speed, slopes $1,-1$ and $P-H\ge g$. The product rule gives the third derivative bound using $c_{\boldsymbol{u}}^{(j)}=O(AL^{-j})$, $r^{(j)}=O(hL^{-j})$, $\beta^{(j)}=O(h^{-j})$ and the offset bounds. The transverse roles may be interchanged.
\end{proof}

For finitely many centers in $B(0,R)$ adjoin zero and suppose mutual distances exceed $1024h$. If a nonzero center is present, use the scales $A_j\coloneqq1024h(6/5)^j$, starting at $j=1$ and stopping at the first $A_j\ge R$. At each scale $A=A_j$ retain a subset of the preceding set containing zero, with pairwise distances strictly greater than $A$, to which no further center can be added. Only zero remains at the last scale. At separation $A$ assign each child center to its nearest parent center, breaking ties by coordinate lexicographic order. Maximality gives $\|\boldsymbol{u}-\pi \boldsymbol{u}\|\le A$. Adding the squared nearest-parent inequalities for $\boldsymbol{u},\boldsymbol{v}$ and expanding gives $\langle \boldsymbol{u}-\boldsymbol{v},\pi \boldsymbol{u}-\pi \boldsymbol{v}\rangle\ge0$.

Run the levels in reverse with $L=A$, taking less than $6(6/5)R<8R$ in total. A sole zero uses a constant path. Fix the trajectories before pruning branches with no retained descendants. For a rectangular grid, branch in one coordinate, then in the other within each separated grid column, taking less than $8(R_1+R_2)$ for coordinate radii $R_1,R_2$.

\subsection{Advancing between positions and counting tests}
\label{app:advancing}

To advance in \Cref{result:outer-box} and the two constructions of Section~\ref{sec:local-constructions}, count each test before answering it. Consider $M_{\mathrm{pos}}\in\mathbb{Z}_{\ge1}$ ordered positions with total test bound $N\ge0$. For $1\le i\le M_{\mathrm{pos}}$ let $N_i\in\mathbb{Z}_{\ge0}$ count tests, including old ones, at position $i$. Assume $\sum_i N_i\le N$ and, for the increments due to one test, $\Delta N_i\in\{0,1\}$ with $\sum_i\Delta N_i\le1$.

For a threshold $q>0$ and a bound $b_{\mathrm{ban}}\ge0$ on forbidden positions, let $\mathcal F\coloneqq\{i:N_i\ge q\}$ be the full positions and $\mathcal B$ the forbidden positions. A position is permitted if it lies outside $\mathcal B$. With primes denoting sets after counting a test, require
\[
 \#\mathcal B\le b_{\mathrm{ban}},\qquad \mathcal B\subseteq\mathcal B'\subseteq\mathcal B\cup\mathcal F'.
\]
A position is nonfull if $N_i<q$ and eligible if permitted and nonfull. The active position is the one currently using its adaptive rule. Later choices must preserve provisional answers on undetermined portions. A test fills the active position if its count rises from below $q$ to at least $q$.

Enter the first eligible position. When the active position fills, scan forward
from it as follows, stopping at the first eligible position found.
Count the triggering test first, fix the completion at the old position for the preceding prefix and make the connections before answering the test.
\begin{itemize}
\item For $\kappa=1$, skip full or forbidden positions.
\item For $\kappa=2$, signs alternate and consecutive connected positions must have opposite signs. Start at the next position, of opposite sign if it exists. Skip a forbidden position together with its immediate successor if present. Traverse a permitted full position without activating it and continue at the next position.
\end{itemize}
\begin{lemma}\label{result:advance}
Suppose one can enter the first eligible position and answer at each active position while its count stays below $q$. Assume that after each allowed prefix one can complete to the end and, when a test fills the active position, implement the entire scan above and enter the position it selects if one exists. These choices must preserve all earlier answers. Assume one can answer on fixed portions by their fixed formulas and on undetermined portions provisionally. If
\begin{equation}\label{eq:advance}
 N/q+\kappa b_{\mathrm{ban}}<M_{\mathrm{pos}}
\end{equation}
holds throughout, one can answer all tests using the active rule only at positions with $N_i<q$, including the current test in the count.
\end{lemma}
\begin{proof}[Proof of \Cref{result:advance}]
For $\kappa=2$, skipping a pair leaves the required sign unchanged, while traversing a permitted full position changes the required sign. Hence each connection respects the sign rule.

Both $\mathcal F$ and $\mathcal B$ only grow. Every position passed since initialization is full, forbidden, or the unique successor skipped with a forbidden position. A final unpaired forbidden position counts only once. Since $q\,\#\mathcal F\le\sum_i N_i$, at most
\[
 \#\mathcal F+\kappa\#\mathcal B\le N/q+\kappa b_{\mathrm{ban}}<M_{\mathrm{pos}}
\]
positions can have been passed. Thus the initial search and every scan find a position to enter. This argument also covers $0<q\le1$.
\end{proof}

\paragraph{Transferring a test budget between scales.}
A rule meets a strict budget if it can answer every allowed sequence of tests and provide the required completions while the count stays strictly below that budget. For $p>1$ set
\begin{equation}\label{eq:recursive-scales}
 z_*\coloneqq \frac{200}{279},\qquad \nu\coloneqq 10^{-10},\qquad w\coloneqq p^{z_*},\qquad
 \rho\coloneqq p^{-\nu},\qquad w^{93/200}=p^{1/3}.
\end{equation}
Assume the requirements hold for the empty history at all sufficiently large scales. Suppose that a rule meeting the strict budget $\beta w$ at $w$ yields one meeting the strict budget $(1-100\rho)\beta p$ at $p$, for all large $p$ uniformly over $0<\beta\le\beta_{\max}\le1$. For $c>0$ and $\beta_{\mathrm{rec}}(p)\coloneqq c(1+p^{-\nu})$ we have
\[
 (1-100\rho)\beta_{\mathrm{rec}}(w)=c(1-100\rho)(1+\rho^{z_*})\ge c(1+\rho)=\beta_{\mathrm{rec}}(p)
\]
eventually since $\rho^{z_*-1}\to\infty$. Choose $p_{\mathrm{start}}>1$ so these estimates hold for $p\ge p_{\mathrm{start}}$ and the empty history meets the requirements for $p\ge p_{\mathrm{start}}^{z_*}$. Take $0<2c\le\min\{\beta_{\max},p_{\mathrm{start}}^{-1}\}$. Then $\beta_{\mathrm{rec}}(p)p\le1$ on $[p_{\mathrm{start}}^{z_*},p_{\mathrm{start}})$, allowing only the empty history. For $p\ge p_{\mathrm{start}}^{z_*}$ induct on the least number of iterations of $p\mapsto p^{z_*}$ needed to reach this interval. This number is finite since $0<z_*<1$. The preceding implication with $\beta=\beta_{\mathrm{rec}}(w)$ gives the strict budget $\beta_{\mathrm{rec}}(p)p$ at the next level. A last step retaining half the budget still gives $cp/2$.

\subsection{Estimating losses and measuring available exits}
\label{app:choice-counts}

For \Cref{result:outer-box} and the two constructions of Section~\ref{sec:local-constructions} fix the history and all choices already made. An exit is attainable if it admits a continuation satisfying all requirements for this history. Draw finitely many trial variables in sequence. Given the preceding choices, assume the conditional density of variable $i$ relative to its fixed reference law $\pi_i$ is at most $b_i$. Continue failed trials with the reference laws. For failure events $\mathcal{E}^{\mathrm{fail}}_j$ depending only on the variables indexed by $\mathcal{I}_j^{\mathrm{dep}}$,
\begin{equation}\label{eq:choice-loss}
 \mathbb{P}[\text{some failure}]\le
 \sum_j\left(\prod_{i\in \mathcal{I}_j^{\mathrm{dep}}} b_i\right)
 \left(\bigotimes_{i\in \mathcal{I}_j^{\mathrm{dep}}}\pi_i\right)(\mathcal{E}^{\mathrm{fail}}_j).
\end{equation}
Integrate backwards for each event, integrating unused conditional densities to one and bounding only the remaining ones. Each variable index occurs only once in the product for that event.

Let the trial exit $y$ be one of these variables, possibly after a measurable bijection with measurable inverse. Write $\mu$ for its reference law transported by the same map and $\pi$ for the product of the other reference laws, on the remaining coordinates $u$. The conditional densities give a joint density $p(y,u)$ relative to $\mu\times\pi$. Suppose the marginal density of $y$ is at most $C$ and the success event $\mathcal S_{\mathrm{succ}}$ is measurable for the completed joint law with probability at least $1-\Delta$. Use a nonnegative product-measurable version of $p$ and, if needed, a product-measurable subset of $\mathcal S_{\mathrm{succ}}$ of the same probability, still denoted by $\mathcal S_{\mathrm{succ}}$. Set
\[
 g(y)\coloneqq\int\mathbf{1}_{\mathcal S_{\mathrm{succ}}}(y,u)p(y,u)\,\mathrm{d}\pi(u),\qquad
 \mathcal{A}_{\mathrm{att}}\coloneqq\{y:g(y)>0\}.
\]
Then $g$ is measurable and bounded above by the marginal density almost everywhere. For each $y\in \mathcal{A}_{\mathrm{att}}$ the positive integral gives a witness $u$ with $(y,u)\in \mathcal S_{\mathrm{succ}}$. Thus $\mathcal{A}_{\mathrm{att}}$ consists of attainable exits and
$1-\Delta\le\int_{\mathcal{A}_{\mathrm{att}}}g\,\mathrm{d}\mu\le C\mu(\mathcal{A}_{\mathrm{att}})$.
The selections below use finitely many distance checks, measurable admissible sets and such integrals. We take sections separately for each fixed prefix. For a conditional loss $L_{\mathrm{loss}}\ge0$ we use $\mathbb{P}[L_{\mathrm{loss}}>\eta]\le\mathbb{E}[L_{\mathrm{loss}}]/\eta$ for $\eta>0$.

We use the following estimates under the product of the reference laws, before applying \eqref{eq:choice-loss}.
\begin{enumerate}
\item In $\boldsymbol{a}+(1-\gamma)\boldsymbol{I}+\gamma \boldsymbol{J}$ with independent $\boldsymbol{I},\boldsymbol{J}$ and $0\le\gamma\le1$, condition on the endpoint with the smaller coefficient. For $\gamma\ge1/2$, conditioning on $\boldsymbol{I}$ gives
$\mathbb{P}[\|\boldsymbol{a}+(1-\gamma)\boldsymbol{I}+\gamma \boldsymbol{J}-\boldsymbol{y}\|\le r]\le\sup_{\boldsymbol{z}}\mathbb{P}[\|\boldsymbol{J}-\boldsymbol{z}\|\le2r]$.
\item Place covering points on a curve of length at most $L$ at arc length increments $\sigma>0$. At most $2+L/\sigma$ covering points suffice. A point within $r$ of the curve is within $r+\sigma$ of one of them. For relative speed at most $V$ over time $T$ take $\lceil VT/\sigma\rceil+1$ equally spaced times, just one if $VT=0$. At a prescribed time one covering point suffices.
\item Suppose translated old test points have individual joint densities at most $D_i$ in longitudinal and transverse coordinates. A hit means an old test point lies in a given time interval of length $T$ and within transverse distance $a>0$ of an independent reference curve of length at most $L$. Let $v_{d-1}$ be the volume of the unit ball for the chosen transverse norm. Then
\begin{equation}\label{eq:curve-loss}
 \mathbb{P}[\text{some hit}]\le T(2+L/a)v_{d-1}(2a)^{d-1}\sum_i D_i .
\end{equation}
Condition on the reference curve, use the preceding cover with $r=\sigma=a$, then average. For transverse densities alone omit $T$. The old test points may be correlated.
\end{enumerate}

\section{Joining the locations of an ordered box}
\label{app:ordered-boxes}

We assemble the local answers of Section~\ref{sec:local-problem} in a box equipped with a traversal order on its locations for \Cref{result:outer-box} and, at a smaller scale, for the three-dimensional construction in Section~\ref{sec:local-constructions}. For the outer box we then verify the test budget and the residual bound, including the boundary.

\subsection{Ordering locations and joining rows}
\label{app:box-geometry}

We order the locations for \Cref{result:outer-box} and join their passages along rows and connecting columns, each parallel to a coordinate axis. Fix $d\ge3$ and $n\in8\mathbb{Z}_{\ge1}$. Take a time half-length $u>0$ and a cutoff width $a\ge1$ with $a=o(u)$ as $n\to\infty$. Put
\[
 \begin{gathered}
 A\coloneqq 250(d-1)^2,\quad T\coloneqq 8(d-1)u,\quad l\coloneqq (n+1)Au,\quad b_i\coloneqq (i+1)Au\quad(0\le i<n),\\
 \Delta_j\coloneqq 10An\,u(100n)^{j-2}\quad(2\le j\le d),\qquad
 E_i(x)\coloneqq S(2(x-iAu)/(Au)-1/2)\quad(0\le i\le n),\\
 W\coloneqq \sum_{i=0}^n E_i,\qquad D_1\coloneqq \sum_{i=0}^{n-1}(-1)^i(E_i-E_{i+1}).
 \end{gathered}
\]
Let $G_*,H_*$ be the intercepts. For the outer ordered box take $\omega_c=0$. For the inner ordered box take $d=3$, $\omega_c\ge u$ and $D_c\coloneqq10^8n\,u$.
On $[0,l]^d$ define
\begin{equation}\label{eq:ordering-function}
 \begin{gathered}
 g_1\coloneqq x_1,\qquad g_j\coloneqq x_j+\Delta_j W(x_j)+D_1(x_j)g_{j-1}\quad(2\le j\le d),\\
 g\coloneqq g_d,\qquad \bar {\boldsymbol{x}}_{\boldsymbol{v}}\coloneqq(b_{i_1},\ldots,b_{i_d}),\qquad g_{\boldsymbol{v}}\coloneqq g(\bar {\boldsymbol{x}}_{\boldsymbol{v}})\quad
 (\boldsymbol{v}=(i_1,\ldots,i_d)\in\{0,\ldots,n-1\}^d),\\
 \varPsi(t)\coloneqq t+\omega_c\sum_{\boldsymbol{v}} S_{0,u/10}(t-g_{\boldsymbol{v}}),\qquad
 \widehat G\coloneqq G_*+\varPsi(g),\qquad \widehat H\coloneqq H_*-\varPsi(g).
 \end{gathered}
\end{equation}
We call $\bar {\boldsymbol{x}}_{\boldsymbol{v}}$ the nominal center of $\boldsymbol{v}$. For the inner ordered box, extend the background $\widehat G$ to $[-2D_c,2D_c]^2\times[0,l]$ by the same formula. On the part of this extended domain outside the cube, the correction to $\widehat G$ will be zero.

Define
\[
 \sigma_j(\boldsymbol{v})\coloneqq \prod_{k>j}(-1)^{i_k},\qquad
 o_j(\boldsymbol{v})\coloneqq
 \begin{cases}
 i_j,&\sigma_j(\boldsymbol{v})=1,\\
 n-1-i_j,&\sigma_j(\boldsymbol{v})=-1.
 \end{cases}
\]
Visit the locations $\boldsymbol{v}$ in lexicographic order of the traversal indices $(o_d,\ldots,o_1)$. Fixing the physical indices $i_{j+1},\ldots,i_d$ gives a $j$-dimensional block of locations. Its layers are visited in increasing order of $o_j$. A one-dimensional block is a row. Near $\bar {\boldsymbol{x}}_{\boldsymbol{v}}$ use signed physical coordinates
\[
 u_j\coloneqq\sigma_j(\boldsymbol{v})(x_j-b_{i_j}),\qquad
 \boldsymbol{Y}\coloneqq(u_2,\ldots,u_d),\qquad t\coloneqq g-g_{\boldsymbol{v}} .
\]
In this appendix we index the components of $\boldsymbol{Y}$ by their physical axis numbers $2,\ldots,d$.

\paragraph{Order and end values.}
Each switch function $E_i$ changes only in $iAu+(3/8,5/8)Au$. Hence $|D_1|\le1$, $|D_1'|\le2W'$ and
\[
 (W(x),D_1(x))=
 \begin{cases}
 (0,0),&0\le x\le Au/4,\\
 (i+1,(-1)^i),&|x-b_i|\le Au/4,\quad 0\le i<n,\\
 (n+1,0),&l-Au/4\le x\le l .
 \end{cases}
\]
Since $2l\le\Delta_2$ and $\Delta_{j+1}=100n\Delta_j$ for $2\le j<d$, induction on the cube gives for $2\le j\le d$
\[
 2\sup|g_{j-1}|\le\Delta_j,\qquad
 \sup|g_j|\le l+(n+1)\Delta_j+\Delta_j/2\le2(n+1)\Delta_j .
\]
Thus $\frac{\partial g_j}{\partial x_j}\ge1+(\Delta_j-2|g_{j-1}|)W'(x_j)\ge1$.
On the horizontal extension this holds for $j=3$ since $|g_2|\le4D_c+(n+1)\Delta_2\le\Delta_3/2$ for large $n$.

For $\boldsymbol{v}=(i_k)_{k=1}^d$ and $\boldsymbol{v}'=(i'_k)_{k=1}^d$ distinct, let $j$ be the highest index where they differ, with $o_j(\boldsymbol{v})<o_j(\boldsymbol{v}')$. Then $\sigma_j(\boldsymbol{v})(b_{i'_j}-b_{i_j})\ge Au$. For $j\ge2$ the signed increment of $\Delta_j W$ is at least $\Delta_j\ge2\sup|g_{j-1}|$. Thus $g_{\boldsymbol{v}'}-g_{\boldsymbol{v}}\ge Au>2T$, also for $j=1$. Integration in $x_d$ gives at least $Au$ between the extreme values of $g_{\boldsymbol{v}}$ and the values of $g$ on the respective bottom and top faces. Hence for $|t|\le u$,
\[
 \varPsi(g)=g_{\boldsymbol{v}}+\omega_c\,\#\{\boldsymbol{v}':g_{\boldsymbol{v}'}<g_{\boldsymbol{v}}\}+t+\omega_c S_{0,u/10}(t).
\]
Near the bottom and top $\varPsi(g)$ equals $x_d$ and $x_d+(n+1)\Delta_d+n^d\omega_c$, respectively. The extra intercept in the inner box is
\begin{equation}\label{eq:inner-intercept}
 \Delta_c\coloneqq n^3\omega_c+10^6(n^3+n^2)u .
\end{equation}

\paragraph{Local data for the joins.}
At each location in a permitted row use $|t|\le u$ with $t=\sum_{i=1}^d u_i$. For the restrictions of $\widehat G,\widehat H$ to this strip we require the three conclusions of the local requirements in Section~\ref{sec:local-problem}. The longitudinal functions here are given by \eqref{eq:ordering-function}. In particular the inner box allows the additional term $\omega_c S_{0,u/10}(t)$ in $\varPsi$.

Given fewer than $q_0$ old tests answered by $\widehat G$, with $q_0>0$, retain entrance parameters with a law and fix an answering rule for each retained entrance. For every allowed prefix with total count strictly below $q_0$, including the empty new prefix, retain exits with a law. The measurable centers lie in $[-u,u]^{d-1}$ and their laws have densities at most $C_{\mathrm{loc}}u^{1-d}$ for a common constant $C_{\mathrm{loc}}$. For each retained exit require a $C^3$ completion on a neighborhood of the strip with the stated support and end formulas at width $a$, satisfying the additional protections of Appendix~\ref{app:box-count}. The gradient lower bound and third derivative upper bound must be uniform in the signed physical coordinates. Only ordinary passages use the separate estimates below.

\paragraph{Rows and connecting columns.}
Choose a first and a last location in traversal order in each visited row and pass through every intervening location. On $|t|\le u$ use either a local completion with these data or an ordinary passage. For the latter, take a passage center $\boldsymbol{Z}\in[-u,u]^{d-1}$, set $\boldsymbol{Y}_{\mathrm{tube}}\coloneqq \boldsymbol{Y}-\boldsymbol{Z}$ and use
\begin{equation}\label{eq:ordinary-passage}
 \operatorname{Interp}_{C_a(\boldsymbol{Y}_{\mathrm{tube}})}(\widehat G,\widehat H).
\end{equation}
Use two scalar transverse coordinate blocks for $d=3$ and one block otherwise. In the row bands $|x_k-b_{i_k}|\le Au/4$ for $k\ge2$, \eqref{eq:ordering-function} gives $t=\sum_{k=1}^d u_k$ throughout the first coordinate interval. In the row gap $g_{\boldsymbol{v}}+u\le g\le g_{\boldsymbol{v}'}-u$ between consecutive locations, use the exit center $\boldsymbol{Z}_+$ at $\boldsymbol{v}$ and the entrance center $\boldsymbol{Z}_-$ at $\boldsymbol{v}'$ with
\[
 \boldsymbol{Y}_{\mathrm{tube}}\coloneqq(1-\gamma)(\boldsymbol{Y}-\boldsymbol{Z}_+)+\gamma(\boldsymbol{Y}-\boldsymbol{Z}_-),\qquad
 \gamma\coloneqq S_{g_{\boldsymbol{v}}+u,g_{\boldsymbol{v}'}-u}(g).
\]

At either end of a row let $\boldsymbol{Z}^{\mathrm{end}}$ be the passage center at that row end and let $j\ge2$ be the axis of the connecting column. Specify the column offset $\boldsymbol{z}=(z_k)_{k\ne j}\in[-u,u]^{d-1}$ in physical coordinate order. The turn occupies $-T\le t\le-u$ at entry and $u\le t\le T$ at exit. In the row bands on these intervals put $\gamma\coloneqq S((|t|-u)/(T-u))$ and use
\begin{equation}\label{eq:turn}
 (\boldsymbol{Y}_{\mathrm{tube}})_k\coloneqq(1-\gamma)(u_k-Z^{\mathrm{end}}_k)
   +\gamma\begin{cases}
    -u_1+\sigma_1z_1,&k=j,\\
    u_k-\sigma_k z_k,&k\ne j
   \end{cases}
   \qquad (2\le k\le d).
\end{equation}
The switch function is constant near both ends of the turn. It gives the row displacement at $\gamma=0$ and at $\gamma=1$ the column displacements $x_k-b_{i_k}-z_k$ for $k\ne j$ up to signs and permutation, preserving either cutoff.

At fixed $t$, \eqref{eq:turn} recovers $u_k$ for $k\ge2$, $k\ne j$, by translation. Then
\[
 u_1+u_j=t-\sum_{\substack{k\ge2\\k\ne j}}u_k,\qquad
 u_j-\gamma(u_1+u_j)=(\boldsymbol{Y}_{\mathrm{tube}})_j+(1-\gamma)Z^{\mathrm{end}}_j-\gamma\sigma_1z_1 .
\]
These recover $u_j$ and then $u_1$. Thus at fixed $t,\boldsymbol{Z}^{\mathrm{end}},\boldsymbol{z}$ the free variables are the components of $\boldsymbol{Y}$. The affine map $\boldsymbol{Y}\mapsto \boldsymbol{Y}_{\mathrm{tube}}$ has determinant one. On the support of the cutoff in the turn, $|u_k|\le u+a$ for $k\ge2$, $k\ne j$, and the second right side has the same bound. Since $\gamma,1-\gamma\in[0,1]$, $\max\{|u_1|,|u_j|\}\le T+(d-1)(u+a)\le10(d-1)u<Au/4$. Turns and ordinary row pieces stay in their bands.

For a connecting column along axis $j$ between turns differing only in $i_j$, use \eqref{eq:ordinary-passage} with the column displacements. Extend the first and last connecting columns along axis $d$ to the bottom and top. Call them the entrance and exit columns, respectively. For each transverse displacement in the support of the column cutoff, the affine end formulas locate the joins. Higher coordinates stay in their bands, so $\sigma_j\frac{\partial g}{\partial x_j}=\frac{\partial g_j}{\partial x_j}\ge1$ places the column between the joins. Use each formula on its scalar interval and the background elsewhere. The correction stays in the open cube except at the entrance and exit columns. Adjacent formulas agree near the joins and extend across the end faces.

\paragraph{Derivative estimates.}
For each coordinate at most one of the switch functions $E_i$ defining $W$ and $D_1$ in \eqref{eq:ordering-function} varies. Its derivatives of order $k$ are bounded by $O_d(u^{-k})$. At level $2\le j\le d$ both $\Delta_j$ and $g_{j-1}$ are $O_d(n^{j-1}u)$, also on the extended domain. The product rule by induction and then the chain rule give, for $1\le i\le3$,
\begin{equation}\label{eq:ordering-derivatives}
 \|\mathrm D^i g\|\le C_d n^{d-1}u^{1-i},\qquad
 \|\mathrm D^i \varPsi(g)\|\le C_d
 \begin{cases}
 n^{d-1}u^{1-i},&\omega_c=0,\\
 n^{2i}\omega_c/u^i,&d=3,\ \omega_c\ge u .
 \end{cases}
\end{equation}
In the inner box at most one switch function in the sum defining $\varPsi$ varies. A term from this function with $k$ factors from derivatives of $g$ is $O(n^{2k}\omega_c/u^i)$, $1\le k\le i$. The bounds needed for ordinary passages will be verified for the outer box in Appendix~\ref{app:outer-boundary} and for the inner box in Appendix~\ref{app:inner-box}. We require
\begin{equation}\label{eq:ordered-gap}
 0<\widehat G-\widehat H\le C_d a^3,\qquad
 \|\mathrm D^i \varPsi(g)\|\le C_d a^{3-i},\qquad
 a\|\nabla \varPsi(g)\|=o(\widehat G-\widehat H).
\end{equation}
For the ordinary passages take coordinates $(g,\boldsymbol{Y}_{\mathrm{tube}})$. In row gaps and turns, $\gamma^{(i)}=O_d(u^{-i})$ and the interpolated affine terms are $O_d(u)$ on the cutoff support. In these row gaps and turns the map to $(g,\boldsymbol{Y}_{\mathrm{tube}})$ and its inverse thus have derivatives $O_d(u^{1-i})$ for $1\le i\le3$. In ordinary locations and connecting columns the transverse map is a translation in the corresponding coordinates. Hence $\|\mathrm D^i C_a(\boldsymbol{Y}_{\mathrm{tube}})\|=O_d(a^{-i})$ and \eqref{eq:ordered-gap} bounds the third derivative of \eqref{eq:ordinary-passage} by $O_d(1)$.

For the inverse differential on a connecting column, $|x_k-b_{i_k}|\le u+a<Au/4$ on the support of the column cutoff for $k\ne j$. The switch functions for these coordinates are constant, so by \eqref{eq:ordering-function} the nonaxial partials of $g$ have modulus at most one. The axial partial has modulus at least one, giving $|\mathrm dx_j|\le|\mathrm dg|+\sum_{k\ne j}|\mathrm dx_k|$. Thus the inverse differential is $O_d(1)$ on all ordinary cutoff supports. In these coordinates the slopes are $\pm\varPsi'(g)$, with $\varPsi'\ge1$. Since $\frac{\partial g}{\partial x_d}\ge1$, the background has gradient norm at least one and \eqref{eq:ordered-gap} gives $2a\varPsi'(g)\le2a\|\nabla\varPsi(g)\|=o(\widehat G-\widehat H)$. Apply \Cref{result:opposite-slopes} with one cutoff of radius $a$.

\subsection{Combining local answers under a test budget}
\label{app:box-count}

We combine local budgets at two scales. The outer box of \Cref{result:outer-box} has
no protected columns. In the smaller box for $d=3$ in Section~\ref{sec:local-constructions},
we must avoid protected vertical columns while retaining enough entrances and exits.

Use the local data of Appendix~\ref{app:box-geometry}. For $0<\rho<1/100$ with $\rho n\ge8$ take
\begin{equation}\label{eq:block-budgets}
 \begin{gathered}
 r\coloneqq 2\lceil\rho n/2\rceil,\quad \Pi\coloneqq (u/a)^{d-1},\\
 B_j\coloneqq \rho^{6j}n^{j-1}\Pi,\quad q_j\coloneqq (1-12\rho)^j n^j q_0\quad(1\le j\le d),\\
 n q_0/\Pi\le\rho^{6d}.
 \end{gathered}
\end{equation}
Then $q_j/B_j\le\rho^{6(d-j)}\le1$. Subject to the protections below, we seek ordinary passages for $N<B_j$ and adaptive answers for $N<q_j$, where $N$ counts tests in the $j$-dimensional block.
A block at its adaptive limit may still admit ordinary passage.
Count all old and new tests with $|x_k-b_{i_k}|\le Au/4$ for every $k>j$. A location counts only its row's $|t|\le u$. Sibling regions are disjoint.

In the three-dimensional inner ordered box the relative closed support of the correction must avoid the protected vertical columns over the protected squares with centers $\boldsymbol{c}_k$ and half-sides $H_k\ge a$, where $H_k=o(u)$ uniformly in $k$ as $n\to\infty$. Put $\Lambda\coloneqq\sum_kH_k$ and assume $\Lambda\le\rho^{120}n\,u$. For physical row $i_2$ put
\[
 \Lambda_{i_2}\coloneqq\sum_{k:\,|c_{k,2}-b_{i_2}|\le100u} H_k .
\]
Forbid rows with $\Lambda_{i_2}>\rho^{100}u$ in each two-dimensional block. As $Au>200u$ each square counts at most once, so at most $\Lambda\rho^{-100}u^{-1}\le\rho^{20}n$ rows are forbidden. In the other rows the local completions must avoid the corresponding protected regions in their local coordinates. For the outer box use the empty list and $\Lambda=0$.

A block runs from its first turn to its last. The entrance and exit data for the block each specify the traversal indices and the offset $\boldsymbol{z}\in[-u,u]^{d-1}$ off the connecting axis, which is higher than $j$ or is axis $d$ for the whole box. For $(o_1,\ldots,o_j,\boldsymbol{z})$ take $\pi_j^-,\pi_j^+$ to be the uniform product laws on
\[
 \{0,\ldots,r-1\}^j\times[-u,u]^{d-1},\qquad
 \{n-r,\ldots,n-1\}^j\times[-u,u]^{d-1},
\]
respectively. Connect layers in increasing order of $o_j$, with opposite parities of $o_j$ and identical physical indices $i_k$ for $k<j$. Changing the parity of $i_j$ sends $o_k$ to $n-1-o_k$ for $k<j$, matching the two reference laws on the connecting column.

\pagebreak[2]
\begin{lemma}\label{result:ordered-completion}
Under the preceding assumptions and \eqref{eq:ordered-gap}, take $\rho$ sufficiently small depending only on the fixed geometry, dimension and density bounds. Given $N^{\mathrm{old}}<q_d$ old tests answered by the background, one can fix the entrance data and answer $N^{\mathrm{new}}$ new tests adaptively while $N^{\mathrm{old}}+N^{\mathrm{new}}<q_d$. After each prefix of new tests there are completions of the test history compatible with this entrance and satisfying the stated end formulas and protections. The closed support of the cutoff on the exit column can be chosen disjoint from all test points.

At either end convert the traversal indices to physical indices. The horizontal coordinates of a column parallel to axis $d$ are $(b_{i_k}+z_k)_{k=1}^{d-1}$. In a given layer let $\mathcal{A}_-$ consist of the retained entrance coordinates before new tests, and $\mathcal{A}_+$ of the available exit coordinates for a fixed retained entrance and prefix. For the entrance and separately for the exits after each prefix there is a layer $i_d$ with
\[
 \operatorname{vol}_{d-1}(\mathcal{A}_\pm)\ge\frac{17}{20}r^{d-1}(2u)^{d-1} .
\]
The reference set consists of $r^{d-1}$ disjoint cubes of side $2u$. The two layers may differ. The gradient lower bound and third derivative upper bound are respectively the minimum and maximum of the bounds for the local completions, ordinary passages and background.
\end{lemma}

\begin{proof}[Proof of \Cref{result:ordered-completion}]
We induct on $j$ to obtain ordinary passages for $N<B_j$ and adaptive answers for $N<q_j$. Set $\delta_j\coloneqq j/(20d)$. For each incoming axis retain a set $\mathcal{A}_j^-$ of entrance data with $\pi_j^-(\mathcal{A}_j^-)\ge1-\delta_j$. For every retained entrance and each outgoing axis require a set $\mathcal{A}_j^+$ of exit data with $\pi_j^+(\mathcal{A}_j^+)\ge1-\delta_j$, after every prefix in the adaptive case.

\paragraph{Histories and fixed connections.}
Keep each fixed formula on its assigned interval of $g$. By $Au>2T$ and the monotonicity along each connecting axis in Appendix~\ref{app:box-geometry}, successive intervals are ordered and adjoining formulas agree near their joins. Use the background on undetermined portions. An active child supplies answers only on its own interval. A fixed parent column supplies the actual answer even where it crosses a child's counting region.

Count each test, including a repetition, in at most one child at each split. At activation the child may record earlier points covered by a parent column as virtual old tests with background triples. This leaves the parent's actual history unchanged. Subsequently such a point only increases the conservative child count. The number of tests submitted to the child never exceeds that count. Over its entire length the closed support of the cutoff for a new column must avoid every point then on the parent list. Later tests on that fixed column receive its actual triples.

As in Appendix~\ref{app:advancing}, count a triggering test before advancing. Fix the departing child's exit for the preceding prefix and include the current point in the parent list when selecting connections. After making all triggered choices, answer once using the formula now responsible for the point.

\paragraph{Counting positions.}

Let $N_i$ count tests in position $o_j=i$, a location for $j=1$ and a layer for $j\ge2$. A position is full when $N_i\ge q_{j-1}$. In a permitted row ($j=1$) put $\mathcal B\coloneqq\varnothing$. For $j\ge2$ let $\mathcal B$ consist of positions with $N_i\ge B_{j-1}$ and, for $j=2$, the rows forbidden above, converting $i_2$ to $o_2$. For $N<B_j$ this gives
\[
 \#\mathcal B\le\rho^{20}n+B_j/B_{j-1}\le2\rho^6n<r/2\qquad(j\ge2).
\]
Counts only increase. For $j\ge2$, $q_{j-1}\le B_{j-1}$ by \eqref{eq:block-budgets}, so new forbidden positions are full. A permitted layer with $q_{j-1}\le N_i<B_{j-1}$ still admits ordinary passage by induction.

Use the first and last $r$ positions for endpoints. Reserve $[r,2r)$ and $[n-2r,n-r)$ for parity adjustments when $j\ge2$. For adaptive answers check the counting condition of \Cref{result:advance} for the middle positions $2r\le i<n-2r$ with $q=q_{j-1}$ and $(b_{\mathrm{ban}},\kappa)=(0,1)$ for $j=1$, $(2\rho^6n,2)$ otherwise. Here $4r\le4\rho n+8\le5\rho n$ and
\[
 N/q_{j-1}+\kappa b_{\mathrm{ban}}<(1-12\rho+4\rho^6)n<n-4r\qquad(N<q_j).
\]
It remains to verify entry, continuation and completion, first for rows and then for layers.

\paragraph{Failure probability for an ordinary row.}
Let $C_{\mathrm{row}}$ denote a positive constant depending only on $d$ and $C_{\mathrm{loc}}$, enlarged as needed. Draw the ordinary passage centers and column offsets at the turns independently and uniformly in $[-u,u]^{d-1}$. At an active location use the available law of the entrance or exit center. In an ordinary passage at a location, in a row gap or in a turn, let the cross-section center $Y_0(g)$ solve $\boldsymbol{Y}_{\mathrm{tube}}=0$. By Appendix~\ref{app:box-geometry} the cutoff support at fixed $g$ lies within $O_d(a)$ of $Y_0(g)$ and $\|Y_0'(g)\|=O_d(1)$.

At fixed $g$ the center $Y_0(g)$ depends affinely on one or two offsets. In row gaps and \eqref{eq:turn} they enter the transverse formula by signed permutations weighted by $1-\gamma,\gamma$. Under the product of the reference laws, condition on the offset with the smaller coefficient if there are two. Since the transverse determinant is one, the affine map from the remaining offset to $Y_0(g)$ has absolute determinant at least $2^{1-d}$. Thus by \eqref{eq:choice-loss}, including local density bounds,
\[
 \mathbb{P}[\|Y_0(g)-\boldsymbol{y}\|_\infty\le s]\le C_{\mathrm{row}}(s/u)^{d-1}\qquad(\boldsymbol{y}\in\mathbb{R}^{d-1},\ s>0).
\]
With $s=O_d(a)$, the failure probability per test point on these pieces is at most $C_{\mathrm{row}}/\Pi$, using a union bound over both pieces at a join. An active location handles its own tests.

In a three-dimensional row write $g=g_{\mathrm{row}}+\sigma_1x_1+Y_2+Y_3$ with $g_{\mathrm{row}}$ constant. For a protected square with center $\boldsymbol{c}=(c_1,c_2)$ and half-side $H$, put $d_{\boldsymbol{c}}\coloneqq\sigma_2(c_2-b_{i_2})$. Then
\begin{equation}\label{eq:row-protected-square}
 \|(x_1,x_2)-\boldsymbol{c}\|_\infty\le H
 \quad\Longrightarrow\quad
 \begin{cases}
  |Y_2-d_{\boldsymbol{c}}|\le H,\\
  |Y_3-(g-g_{\mathrm{row}}-\sigma_1c_1-d_{\boldsymbol{c}})|\le2H .
 \end{cases}
\end{equation}
The second error is $-\sigma_1(x_1-c_1)-(Y_2-d_{\boldsymbol{c}})$. Since $\|\boldsymbol{Y}\|_\infty<30u$ on the cutoff supports of ordinary row pieces, a hit on protected square $k$ requires $|c_{k,2}-b_{i_2}|\le100u$ and $|g-g_{\mathrm{row}}-\sigma_1c_{k,1}|\le H_k+60u$. This interval meets a bounded number of pieces. The center of the enclosing square in the $\boldsymbol{Y}$ coordinates moves at unit speed and a hit brings $Y_0(g)$ within $O(H_k)$ of it since $a\le H_k$. By Appendix~\ref{app:choice-counts} use $O(u/H_k)$ mesh times, each with hit probability $O(H_k^2u^{-2})$ by the same center bound. Thus
\begin{equation}\label{eq:row-loss}
 \mathbb{P}[\text{row failure}]
 \le C_{\mathrm{row}}\left(\frac{N}{\Pi}+\sum_{k:\,|c_{k,2}-b_{i_2}|\le100u}
               \frac{u}{H_k}\frac{H_k^2}{u^2}\right)
 =C_{\mathrm{row}}\left(\frac N\Pi+\frac{\Lambda_{i_2}}{u}\right).
\end{equation}

\paragraph{Failure probability for a connecting column.}
For a connecting column along axis $j$, at most one of the $r^{j-1}$ equally likely tuples of lower indices can give a hit at a given test point since $Au>2(u+a)$. Conditional on that tuple the hit probability is at most $(a/u)^{d-1}=\Pi^{-1}$. Given all lower indices except the first, the first coordinate of the connecting column has density at most $(2ru)^{-1}$. Require its distance from $c_{k,1}$ to exceed $3H_k$ for each protected square. Thus for $N<B_j$,
\begin{equation}\label{eq:column-loss}
 \mathbb{P}[\text{column failure}]\le
 \frac{N}{r^{j-1}\Pi}+\frac{3\Lambda}{ru}\le \rho^{5j+1}+3\rho^{119}<1/10 .
\end{equation}
This covers the entire straight axis, including crossings of other rows and, for $j=d$, the entrance and exit columns.

\paragraph{Rows.}
For $N<B_1$ in a permitted row, \eqref{eq:row-loss} is at most $\varepsilon_1\coloneqq C_{\mathrm{row}}(\rho^6+\rho^{100})<\delta_1^2/4$. For each first index in traversal order, let $L_{\mathrm{loss}}(\boldsymbol{z})$ be the conditional failure probability at the first turn over the first passage center given entrance offset $\boldsymbol{z}$. By Appendix~\ref{app:choice-counts}, $\mathbb{P}[L_{\mathrm{loss}}(\boldsymbol{z})>\delta_1/3]\le3\varepsilon_1/\delta_1<\delta_1$. Retain $\boldsymbol{z}$ with $L_{\mathrm{loss}}(\boldsymbol{z})\le\delta_1/3$ before choosing a last index. The remaining pieces do not use $\boldsymbol{z}$, so the total loss is at most $\delta_1/3+\varepsilon_1<\delta_1$. For each last index in traversal order, sections of the success event give the required fraction of exit offsets under their uniform law.

For $N<q_1$ we check the remaining hypotheses for the middle locations. Connect the first location by a sequence of ordinary passages to the first middle location with $N_i<q_0$, trying its entrance as well. The first-turn bound still applies. When a test fills the active location, try an exit there for the preceding history, the intervening ordinary passages and a retained entrance at the next eligible location. By \eqref{eq:row-loss} the failure probability is at most $\varepsilon_1<1$. Fix a successful connection before answering that test. After each prefix, for each last index, try an exit at the active location, remaining ordinary passages and final turn afresh. The same bound gives the required fraction of exit offsets. On undetermined portions of the row give the background answers.
Together with the count above, this verifies the hypotheses of \Cref{result:advance} for the row.

\paragraph{Layers.}
For $j\ge2$ each reserve has $r/2$ layers of each parity. Fewer than $r/2$ layers are forbidden, so one permitted reserve layer suffices to adjust parity at either end. Given the current entrance and prefix, consider two permitted layers of opposite parity. Under the common reference law the combined failure probability for the exit, next entrance and connecting column is at most $2\delta_{j-1}+1/10<1$ by \eqref{eq:column-loss}. Choose one successful connection when advancing. The next layer works for every retained entrance. Thus the loss bound applies afresh at each connection.

For the adaptive rule use the left reserve as needed to reach the first eligible middle layer. On each advance apply the scan of \Cref{result:advance} with $\kappa=2$. Traverse each encountered permitted full layer by an ordinary passage. Fix the preceding part before answering the triggering test. The local hypothesis, \eqref{eq:row-loss} and \eqref{eq:column-loss} preserve the provisional answers.

For an ordinary passage, or for completion after a given adaptive prefix, consider each permitted terminal layer separately. Use the right reserve as needed and choose a connection into that layer before retaining its exit data. The finite union of these measurable sets gives the exits for this prefix. Discarding forbidden endpoint layers and using ordinary passages in the others costs at most $2\rho^6n/r+\delta_{j-1}\le\delta_j$ at each end. Only the entrance must be fixed before new tests.

\paragraph{Entrance and exit columns.}
Apply \eqref{eq:column-loss} with $j=d$ to the entrance column at initialization and to the exit column after each prefix. At each end the retained probability under its reference law is at least $1-\delta_d-1/10=17/20$. Average separately over $i_d$ and convert the traversal indices back to physical indices. Each selected layer has reference volume $r^{d-1}(2u)^{d-1}$, giving the stated $(d-1)$-dimensional volumes. All choices use finite alternatives and measurable sections of the success event as in Appendix~\ref{app:choice-counts}.
\end{proof}

\subsection{The outer boundary and the final budget}
\label{app:outer-boundary}

To apply \Cref{result:ordered-completion} we must compare the cost of answering tests along a row with the constraint on $n q_0/\Pi$ in \eqref{eq:block-budgets}. We also need to express the budget for the whole cube in terms of its side length.

\begin{lemma}\label{result:outer-scale-identities}
For $d\ge3$ and all sufficiently large $n\in8\mathbb{Z}_{\ge1}$, the scales in \eqref{eq:outer-scales} satisfy
\begin{equation}\label{eq:outer-identities}
 (U/h)^{d-1}=10^{5(d-1)}np,\qquad n^dp=J=(np)^{3(d-1)/(d+2)} .
\end{equation}
\end{lemma}

\begin{proof}[Proof of \Cref{result:outer-scale-identities}]
Indeed $(d-1)(\log_n p-\log_n h)=1+\log_n p$ and $d+\log_n p=3\log_n h=3(d-1)(1+\log_n p)/(d+2)$.
\end{proof}

\begin{proof}[Proof of \Cref{result:outer-box}]
We check the hypotheses of \Cref{result:ordered-completion} and then control the residual at the boundary. In \eqref{eq:ordering-function} take $u=U$, $a=h$, $\omega_c=G_*=0$ and $H_*=-20J$.

By \eqref{eq:ordering-function} the background and lower function are $g$ and $-20J-g$. On the strip at $\boldsymbol{v}$ they are $g_{\boldsymbol{v}}+t$ and $-20J-g_{\boldsymbol{v}}-t$, respectively.

By monotonicity in $x_d$ and the end values,
\[
 20J\le\widehat G-\widehat H=20J+2g
 \le20J+2(l+(n+1)\Delta_d)\le K_dJ
\]
for fixed $K_d>20$ since $n^dU=10^5J$. By \eqref{eq:outer-scales}, $n^{d-1}h^{-2}=n^{-3(d-1)/(2d-5)}\to0$ and $h/U\to0$, so \eqref{eq:ordering-derivatives} implies \eqref{eq:ordered-gap}. Thus the local data satisfy the affine and gap assumptions of Section~\ref{sec:local-problem} with $K=K_d$.

Assume the local requirements for this $K_d$. The change from $\boldsymbol{x}$ to the signed physical coordinates is an isometry. To express their bounds in these coordinates put
\[
 T_{\mathrm{strip}}(u_1,\ldots,u_d)\coloneqq\Bigl(\sum_{i=1}^d u_i,u_2,\ldots,u_d\Bigr).
\]
The first coordinate of $T_{\mathrm{strip}}^{-1}(t,\boldsymbol{Y})$ is $t-\sum_{i=2}^d Y_i$. By Cauchy--Schwarz both operator norms are at most $(2d-1)^{1/2}$. Thus for a strip completion $V_{\mathrm{loc}}$ the chain rule gives
\[
 \|\nabla(V_{\mathrm{loc}}\circ T_{\mathrm{strip}})\|\ge\frac{\mu}{(2d-1)^{1/2}},\qquad
 \|\mathrm D^3(V_{\mathrm{loc}}\circ T_{\mathrm{strip}})\|\le(2d-1)^{3/2}M.
\]
The same linear change transforms each test triple. This conversion is needed only at the outer scale.

Fix $\rho$ sufficiently small as in \Cref{result:ordered-completion}, then take $q_0=b'p$ with $0<b'\le\min\{b,10^{5(d-1)}\rho^{6d}\}$. By \eqref{eq:outer-identities},
\[
 \frac{nq_0}{\Pi}=\frac{b'}{10^{5(d-1)}}\le\rho^{6d},\qquad
 q_d=(1-12\rho)^d b'J .
\]

Apply \Cref{result:ordered-completion} with the empty protection list and no old tests. Let $\mu_0>0$ be the common gradient lower bound for the resulting completions $V_0$. Project $\boldsymbol{x}$ orthogonally to $Z(\boldsymbol{x})$ on the line parallel to $\boldsymbol{e}_d$ through the fixed entrance. Fix $0<2\eta\le\min\{1,\mu_0\}$, use $R_h$ from Appendix~\ref{app:planar-function} and set
\[
 V(\boldsymbol{x})\coloneqq V_0(\boldsymbol{x})+\eta R_h(\|\boldsymbol{x}-Z(\boldsymbol{x})\|).
\]
The entrance is fixed before the first test, so we add the triple of the same radial term $\eta R_h(\|\boldsymbol{x}-Z(\boldsymbol{x})\|)$ to each answer for $V_0$.

\paragraph{The bottom band.}
For $x_d\le AU/4$ only the background $x_d$ and the entrance column occur. By \Cref{result:taylor-and-residual-estimates} it suffices to give feasible descent at rate $\eta$. If $\|\boldsymbol{x}-Z(\boldsymbol{x})\|\le h/2$, then $V_0=\widehat H$ and $\mathrm DV(\boldsymbol{x})[\boldsymbol{e}_d]=-1$. Otherwise $V_0$ is nondecreasing along each ray from $Z(\boldsymbol{x})$ at fixed height and $R_h'=1$ at this radius. Since $Z(\boldsymbol{x})\in\mathcal{Q}_{\mathrm{test}}$, the unit direction $(Z(\boldsymbol{x})-\boldsymbol{x})/\|Z(\boldsymbol{x})-\boldsymbol{x}\|$ is feasible and gives the required descent.

\paragraph{The remaining test points.}
For test points with $x_d>AU/4$ use $\|\nabla V_0\|\ge\mu_0$ in the interior. On the boundary, $V_0$ agrees with the background near each such test point since the support of the exit column cutoff avoids all test points. Thus $-\boldsymbol{e}_d$ gives descent at rate at least one. By \eqref{eq:residual-stability} and the Lipschitz bound on $R_h$,
\[
 \chi_{V,\mathcal{Q}_{\mathrm{test}}}(\boldsymbol{x})\ge\chi_{V_0,\mathcal{Q}_{\mathrm{test}}}(\boldsymbol{x})-\eta\ge\min\{\mu_0,1\}-\eta\ge\eta .
\]
The third derivative of the added radial term is $O(\eta h^{-2})$. Integrate the third derivative bound on segments to bound the Hessian Lipschitz constant.
\end{proof}

\paragraph{Choosing the largest admissible size.}

\begin{proof}[Proof of \Cref{result:conditional-query-lower-bound}]
Take $c_{\mathrm{box},d},M_d,\mu_d$ from \Cref{result:outer-box}.
Under the hypotheses of \Cref{result:outer-box}, write $l(n)$ for $l$ in \eqref{eq:outer-scales}. For sufficiently large $\lambda$, choose the largest $n\in8\mathbb{Z}_{\ge1}$ with $2M_dl(n)^2\mu_d^{-1}\le\lambda$. Then
\[
 l(n)\le\left(\frac{\mu_d\lambda}{2M_d}\right)^{1/2}<l(n+8),
 \qquad\frac{l(n+8)}{l(n)}\longrightarrow1\quad(n\to\infty).
\]
Thus $l=\Theta_d(\lambda^{1/2})$. For sufficiently large $\lambda$ we have $c_{\mathrm{box},d}J>1$. By \Cref{result:testing-output} and \eqref{eq:outer-identities},
\[
 T_d^{\mathrm{det}}(\epsilon,L)\ge\lceil c_{\mathrm{box},d} J\rceil-1
 =\Omega_d\!\left(\lambda^{3(d-1)/(2(d+2))}\right).
\]
Indeed $J=(np)^{3(d-1)/(d+2)}$ and $l=\Theta_d(np)$ by \eqref{eq:outer-identities} and \eqref{eq:outer-scales}.
\end{proof}

\section{Straight segments with at least three transverse coordinates}
\label{app:straight-segments}

For the case $d\ge4$ of Section~\ref{sec:local-constructions}, we give the volume and support bounds for the construction using straight segments. We write $\boldsymbol{I}$ and $\boldsymbol{E}$ for the entrance and exit centers $\boldsymbol{Z}_-$ and $\boldsymbol{Z}_+$ of Section~\ref{sec:local-problem}, respectively.

\begin{lemma}\label{result:straight-local}
Fix $d\ge4$ and $K>20$. With the scales in \eqref{eq:outer-scales}, put $s\coloneqq2U$ and $\ell\coloneqq10^{-6}s$. The local requirements of Section~\ref{sec:local-problem} hold. Here the entrance parameter is the center $\boldsymbol{I}$ itself. For each list of old tests the retained entrance centers form a measurable set $\mathcal{A}_-\subseteq B(0,\ell/100)$. For each entrance center $\boldsymbol{I}\in \mathcal{A}_-$ and each allowed prefix of new tests the retained exit centers form a measurable set $\mathcal{A}_+\subseteq B(\boldsymbol{I},\ell/80)$, with
\[
 \operatorname{vol}_{d-1}(\mathcal{A}_-)\ge\tfrac12\operatorname{vol}_{d-1}(B(0,\ell/100)),\qquad
 \operatorname{vol}_{d-1}(\mathcal{A}_+)\ge\tfrac12\operatorname{vol}_{d-1}(B(\boldsymbol{I},\ell/80)).
\]
The completions satisfy $\operatorname{supp}(V-G)\subseteq\{(t,\boldsymbol{Y}):\|\boldsymbol{Y}-\boldsymbol{I}\|\le\ell\}$.
\end{lemma}

We prove \Cref{result:straight-local} by joining shorter child strips, preserving earlier test answers and choosing successive centers so that enough exits remain after each allowed prefix.

\subsection{Constructing the shorter strips and their connections}
\label{app:straight-construction}

\begin{proof}[Proof of \Cref{result:straight-local}]
We first specify the scales, the time gaps between successive child strips and the conditions on the centers imposed by the old test points.

Put $t_{\mathrm{new}}\coloneqq t_{\mathrm{old}}+U$ and absorb the translation into the affine intercepts. Below $t$ denotes $t_{\mathrm{new}}\in[0,s]$. By \eqref{eq:outer-scales},
\[
 \alpha_d\coloneqq\frac{(d-1)^2}{d^2-d+3}\in[3/5,1),\qquad
 h=\left(\frac{s}{2\cdot10^5}\right)^{\alpha_d},\qquad \ell=\frac p5 .
\]
Thus $s/4\le s^{6/5}\le20h^3\le G-H\le Kh^3$ for sufficiently large $s$.

Fix $d\ge4$ and $K>20$. All limits in this appendix are for $s\to\infty$ with $d,K$ fixed. The derivative bounds are uniform over the intercepts, test histories, centers and recursion depth. Use \eqref{eq:recursive-scales} with $z_*=200/279$, $\nu=10^{-10}$ and $s$ in place of $p$, and set
\[
 w\coloneqq s^{z_*},\qquad g\coloneqq s^{1/3}=w^{93/200},\qquad a\coloneqq s^{71/100},\qquad \ell'\coloneqq w^{4/5}.
\]
With this $\alpha_d$, use the following parameters for the initial and recursive strips.
\[
\begin{array}{c|cccc}
 & h & \ell & r_{\mathrm{ent}} & \delta\\ \hline
 \text{initial}&(s/(2\cdot10^5))^{\alpha_d}&10^{-6}s&\ell/100&10^{-3}\\
 \text{recursive}&s^{93/200}&s^{4/5}&s^{71/(100z_*)}/2&s^{-\nu}.
\end{array}
\]
Write $(t,\boldsymbol{y})\in[0,s]\times\mathbb{R}^{d-1}$ for time and transverse position. Use
\[
 G(t)\coloneqq G_0+t,\qquad H(t)\coloneqq H_0-t,\qquad
 s/4\le G(t)-H(t)\le Kh^3 .
\]
Let $\boldsymbol{O}\in\mathbb{R}^{d-1}$ be the center of the entrance ball at the current level. The entrance center $\boldsymbol{I}$ and exit center $\boldsymbol{E}$ must satisfy $\boldsymbol{I}\in B(\boldsymbol{O},r_{\mathrm{ent}})$ and $\boldsymbol{E}\in B(\boldsymbol{I},\ell/80)$.
For a constant $c>0$ we prove a strict test budget of $cs/2$ initially and $c(1+s^{-\nu})s$ recursively, including old tests. We strengthen the entrance fraction to $9/10$ to allow intersection with the admissible successors at the parent level. If the list of old tests answered by $G$ has length strictly below the applicable threshold, retain at least $9/10$ of the volume of the entrance ball, all of it for the empty list. For each retained $\boldsymbol{I}$, answer adaptively and retain at least half the volume of the exit ball after every allowed prefix of new tests, including the empty one. Each retained $\boldsymbol{E}$ must admit a completion of the test history compatible with $\boldsymbol{I},\boldsymbol{E}$ and satisfying
$\operatorname{supp}(V-G)\subseteq[0,s]\times B(\boldsymbol{I},\ell)$
and the end formulas and derivative bounds of Section~\ref{sec:local-problem}. Each child strip uses the recursive row of the parameter table at length $w$. Its entrance ball has radius $w^{71/(100z_*)}/2=a/2$, and the transverse support of the child correction lies in the ball of radius $\ell'$ about its entrance center.

\paragraph{Empty history.}
First suppose there are no old or new tests.
For the empty history use a single cutoff of radius $h$ centered at $\boldsymbol{I}+S_{0,s}(t)(\boldsymbol{E}-\boldsymbol{I})$ for all $\boldsymbol{I},\boldsymbol{E}$ in their prescribed balls. Bounded speed, $h=o(\ell)$ and $G-H\ge s/4$ give the same derivative and support bounds.

\paragraph{Induction step.}
We describe the construction assuming the recursive guarantee at the shorter length $w$. We verify the passage from this guarantee to the two budgets above in Appendix~\ref{app:straight-answers}.

\paragraph{Dividing the time interval.}
Let
\[
 \begin{gathered}
 D_1\coloneqq 100\max\{a,h\},\quad r_*\coloneqq \max\{h,\ell'\},\quad
 P\coloneqq H+2t+\delta s,\quad k\coloneqq \lfloor(1-16\delta)s/w\rfloor,\\
 t_0\coloneqq 2D_1,\quad t_1\coloneqq t_0+kw+(k+1)\delta w+D_1,\quad t_2\coloneqq t_1+\ell,\\
  R(t)\coloneqq h+(D_1-h)S_{D_1,2D_1}(t)+(\ell/10-D_1)S_{t_1,t_2}(t).
 \end{gathered}
\]
In the time interval $[t_0,t_1]$ put $k$ child strips of length $w$ at
\[
 [\tau_i,\tau_i+w],\qquad \tau_i\coloneqq t_0+(i-1)w+i\delta w
 \qquad(1\le i\le k).
\]
Each time gap has length $\delta w$ except the last, of length $\delta w+D_1$. Each group consists of a child strip and the time gap to its right. The initial time gap is separate. Assign each shared endpoint to the piece on the left. Since $z_*<1-\nu$ and $\alpha_d<1$, the powers above give
\[
 \begin{gathered}
 g=o(h),\qquad\ell'=o(a),\qquad a=o(\delta w),\qquad D_1=o(\ell),\\
 w=o(\delta s),\qquad h=o(\delta s),\qquad\ell\le\delta s/10 .
 \end{gathered}
\]
Hence $kw\ge(1-17\delta)s$ and $t_2+2D_1<s$ for large $s$. Both increases of the cutoff radius $R$ last at least as long as the maximum radius on the respective interval. Thus $R'\ge0$ and $|R^{(j)}|=O(R^{1-j})$ for $1\le j\le3$. Moreover
\[
 0<G-P=G_0-H_0-\delta s\le Kh^3,\qquad
 w/4\le\delta s\le P-H\le3g^3\le Kg^3 .
\]
Thus $P'=1$, $H'=-1$ and each child strip satisfies the required bound on $P-H$.

\paragraph{Pairs of centers allowed by the old test points.}
For a trial entrance center $\boldsymbol{I}$ put $\boldsymbol{Y}\coloneqq \boldsymbol{y}-\boldsymbol{I}$. At old test points $(s_\iota,\boldsymbol{y}_\iota)$ write $\boldsymbol{Y}_\iota\coloneqq \boldsymbol{y}_\iota-\boldsymbol{I}$, $R_\iota\coloneqq R(s_\iota)$. Apply Appendix~\ref{app:changes-of-direction} with center $\boldsymbol{I}$, nondecreasing width $R(t)$ and Euclidean distance to the normalized old points $\boldsymbol{Y}_\iota/R_\iota$, with smoothing scale $h/R(t)$. Put
\[
  A\coloneqq C_{R(t)}(\boldsymbol{Y})(1-P_{\mathrm{old}}(\boldsymbol{Y}/R(t),h/R(t))),\qquad
 \mathcal V\coloneqq B(0,a/2),\quad \mathcal Z\coloneqq B(0,D_1/8).
\]
For relative centers $\boldsymbol{v},\boldsymbol{v}'$ write $[\boldsymbol{v},\boldsymbol{v}']$ for the closed line segment joining them. For each old test point define
\[
 \varGamma_\iota(\boldsymbol{v},\boldsymbol{v}')\coloneqq
 \begin{cases}
  (R_\iota/D_1)[\boldsymbol{v},\boldsymbol{v}'],& R_\iota\le16D_1,\\
  \{(R_\iota/D_1)\boldsymbol{v}'\},&R_\iota>16D_1 .
 \end{cases}
\]
Call the ordered pair $(\boldsymbol{v},\boldsymbol{v}')$ admissible if
\begin{equation}\label{eq:admissible-segment}
 \operatorname{dist}(\boldsymbol{Y}_\iota,\varGamma_\iota(\boldsymbol{v},\boldsymbol{v}'))>100r_*\qquad\text{for every old test point }(s_\iota,\boldsymbol{y}_\iota).
\end{equation}
With $\boldsymbol{v}_0\coloneqq0$ we seek
\[
 \boldsymbol{v}_i\in\mathcal V\ (1\le i\le k),\qquad
 \boldsymbol{v}_{k+1}\in\mathcal Z,\qquad \boldsymbol{E}\coloneqq \boldsymbol{I}+\frac{\ell}{10D_1}\boldsymbol{v}_{k+1}
\]
so that each pair $(\boldsymbol{v}_i,\boldsymbol{v}_{i+1})$ is admissible. Appendix~\ref{app:straight-protection} proves the volume estimates for these choices. For now we give the formulas conditional on admissibility and the child completions. Appendix~\ref{app:straight-answers} specifies when each center is chosen.

\paragraph{Formula for a completion.}
On $[0,D_1]$ use the concentric formula of \Cref{result:opposite-slopes} with center $\boldsymbol{I}$, affine functions $G,P,H$ of $t$, outer cutoff radius $h$ and inner cutoff radius $2h+(g-2h)S_{0,D_1}(t)$.

On $[D_1,t_2]$ distinguish child strips activated for recursive answers from ordinary ones traversed at a constant center. In an activated strip let $V_{\mathrm{in}}$ be the child completion with entrance ball centered at $\boldsymbol{I}$ and entrance center $\boldsymbol{I}+\boldsymbol{v}_i$. Elsewhere set $V_{\mathrm{in}}\coloneqq\operatorname{Interp}_{C_g(\boldsymbol{Y}-Z)}(P,H)$ with relative center $Z(t)$ given by
\[
 Z=
 \begin{cases}
  0,&D_1\le t\le t_0,\\
  \boldsymbol{v}_i,&\tau_i\le t\le\tau_i+w\text{ in an ordinary child strip},\\
  R(t)\boldsymbol{v}_{k+1}/D_1,&t_1\le t\le t_2.
 \end{cases}
\]
In each time gap interpolate using the switch $S$ rescaled to that gap. Start at zero in the initial gap and otherwise at the preceding child's actual exit relative to $\boldsymbol{I}$ ($\boldsymbol{v}_i$ for an ordinary child). End at the next prescribed relative center, using $\boldsymbol{v}_{k+1}$ in the last gap. Now set
\begin{equation}\label{eq:straight-insertion}
 V\coloneqq \operatorname{Interp}_A(G,P)+V_{\mathrm{in}}-P \qquad(D_1\le t\le t_2).
\end{equation}

For $t_2\le t\le t_2+D_1$ take $Z=\boldsymbol{E}-\boldsymbol{I}$ and replace $A$ in \eqref{eq:straight-insertion} by
\[
 (1-S_{t_2,t_2+D_1}(t))A+S_{t_2,t_2+D_1}(t)C_h(\boldsymbol{y}-\boldsymbol{E}).
\]
Over the next $D_1$ units of time reverse the initial change of the inner cutoff radius about $\boldsymbol{E}$. Keep $\operatorname{Interp}_{C_h(\boldsymbol{y}-\boldsymbol{E})}(G,H)$ thereafter.

\subsection{Protection and uniform derivative estimates}
\label{app:straight-protection}

For \Cref{result:straight-local} we bound the probability that a trial pair fails the admissibility condition of Appendix~\ref{app:straight-construction}. We then verify protection and the uniform derivative bounds.

Fix a trial pair $(\boldsymbol{v},\boldsymbol{v}')$ of relative centers in $B(0,D_1/8)$. In \eqref{eq:admissible-segment} each $\varGamma_\iota(\boldsymbol{v},\boldsymbol{v}')$ has length at most $4D_1$. For $\boldsymbol{I}$ drawn uniformly from $B(\boldsymbol{O},r_{\mathrm{ent}})$ and at most $s$ old tests, \eqref{eq:curve-loss} without the time factor gives
\[
 \mathbb{P}[(\boldsymbol{v},\boldsymbol{v}')\text{ is inadmissible}]\le C_d\frac{sD_1r_*^{d-2}}{r_{\mathrm{ent}}^{d-1}}.
\]
We estimate the order of $s(h/\ell)^{d-1}$ at the same time. Its role in the exit probability will be derived in Appendix~\ref{app:straight-answers}. Initially $r_*=h$ since $\alpha_d\ge3/5>160/279$. With $r_{\mathrm{ent}}=\ell/100$ and $D_1=100\max\{a,h\}$ the exponent of $s$ in the pair estimate is the larger of
\[
 1+(d-1)(\alpha_d-1)=\frac{5-2d}{d^2-d+3}<0,\qquad
 \frac{71}{100}-(d-2)(1-\alpha_d)=-\frac{29}{100}+\frac{7-d}{d^2-d+3}\le-\frac9{100}.
\]
The exponent of $s$ in the exit term is the first. Recursively $D_1=100a$ and $r_*=\ell'$. The respective exponents in the recursive pair and exit estimates are
\[
 1+\frac{71}{100}+(d-2)\frac{160}{279}-\frac{71(d-1)}{100z_*},\qquad
 1+(d-1)\left(\frac{93}{200}-\frac45\right).
\]
Both decrease with $d$ since $160/279<71/(100z_*)$ and $93/200<4/5$. At $d=4$ they satisfy
\[
 1+\frac{71}{100}+\frac{320}{279}-\frac{213}{100z_*}<-\frac{11}{100},\qquad
 1+3\left(\frac{93}{200}-\frac45\right)=-\frac1{200}.
\]

Independently of $\boldsymbol{I}$, draw three mutually independent trial vectors. Take $\boldsymbol{V}_1,\boldsymbol{V}_2$ uniform on $\mathcal V=B(0,a/2)$ and $\boldsymbol{Z}_1$ uniform on $\mathcal Z=B(0,D_1/8)$. Consider the five pairs $(0,0)$, $(0,\boldsymbol{V}_1)$, $(0,\boldsymbol{Z}_1)$, $(\boldsymbol{V}_1,\boldsymbol{V}_2)$ and $(\boldsymbol{V}_1,\boldsymbol{Z}_1)$. By averaging over $\boldsymbol{I}$, retain at least $9/10$ of the entrance ball by volume so that each pair has conditional failure probability at most $10^{-6}$ given $\boldsymbol{I}$. Fix a retained entrance center $\boldsymbol{I}$. Then $(0,0)$ is admissible. Set
\[
 \mathcal J\coloneqq
 \{\boldsymbol{v}\in\mathcal V:\mathbb{P}[(\boldsymbol{v},\boldsymbol{W})\text{ is inadmissible}]\le1/100 \text{ for both }\boldsymbol{W}=\boldsymbol{V}_2\text{ and }\boldsymbol{W}=\boldsymbol{Z}_1\}.
\]
By Appendix~\ref{app:choice-counts}, $\mathbb{P}[\boldsymbol{V}_1\notin\mathcal J]\le2\cdot10^{-4}$. Thus for $\boldsymbol{v}\in\{0\}\cup\mathcal J$ the admissible successors of $\boldsymbol{v}$ in $\mathcal J$ occupy at least $9/10$ of the volume of $\mathcal V$. At the last step the admissible successors in $\mathcal Z$ occupy at least $9/10$ of its volume.

The weight $A$ is nonincreasing in $t$ at fixed $\boldsymbol{Y}/R(t)$ and vanishes near old test points. Its derivatives of orders $1\le j\le3$ are $O_d(h^{-j})$. For an admissible pair take $\boldsymbol{z}\in[\boldsymbol{v},\boldsymbol{v}']$, requiring $\boldsymbol{z}=\boldsymbol{v}'$ if $R(t)>D_1$. If $\|\boldsymbol{Y}-R(t)\boldsymbol{z}/D_1\|\le3r_*$, then $A=C_{R(t)}(\boldsymbol{Y})$. Indeed, membership of $(\boldsymbol{Y}/R(t),h/R(t))$ in $\operatorname{supp}P_{\mathrm{old}}$ would give some $R_\iota\le16R(t)$ by \eqref{eq:protected-point}. Since $R_\iota>16D_1$ forces $\boldsymbol{z}=\boldsymbol{v}'$, we have $R_\iota \boldsymbol{z}/D_1\in\varGamma_\iota(\boldsymbol{v},\boldsymbol{v}')$ in either case. The distance estimate following \eqref{eq:protected-point} with $c_{\mathrm{err}}=3r_*/h$ gives
\[
 \operatorname{dist}(\boldsymbol{Y}_\iota,\varGamma_\iota(\boldsymbol{v},\boldsymbol{v}'))\le\left\|\boldsymbol{Y}_\iota-\frac{R_\iota}{D_1}\boldsymbol{z}\right\|
 \le16h+48r_*<100r_*,
\]
contrary to \eqref{eq:admissible-segment}.

Taking $(0,0)$ gives $A=C_h(\boldsymbol{Y})$ initially and $A=1$ for $\|\boldsymbol{Y}\|\le2g<h/2$ during the first expansion $[D_1,t_0]$. On $[t_0,t_1]$ we have $R=D_1$. Each child correction is supported within transverse distance $\ell'$ of its entrance center, and the child exit center is within $\ell'/80$ of that center. Thus in each gap of length $\delta w$ and in the last gap of length $\delta w+D_1$, $Z(t)$ stays within $\ell'/80$ of the segment between the prescribed relative centers. The support of $V_{\mathrm{in}}-P$ on a child strip and in its right time gap stays within $3\ell'$ of that segment in the $\boldsymbol{Y}$ coordinates since $g=o(\ell')$. The same bound holds in the initial time gap with $\boldsymbol{v}_0=0$. Taking $\boldsymbol{z}$ nearest to $\boldsymbol{Y}$ on the segment gives $A=1$ there since $\|\boldsymbol{z}\|\le D_1/8$ and $\ell'=o(D_1)$. In the final expansion on $[t_1,t_2]$ take $\boldsymbol{z}=\boldsymbol{v}_{k+1}$. As $R\ge D_1\ge100h$, $A=1$ within $2h$ of $R\boldsymbol{v}_{k+1}/D_1$. Hence \eqref{eq:straight-insertion} equals $V_{\mathrm{in}}$ near each inner correction.

The value of $A$ at $t_2$ therefore dominates $C_h(\boldsymbol{y}-\boldsymbol{E})$. On $[t_2,t_2+D_1]$ at fixed $\boldsymbol{y}$ the replacement weight is nonincreasing in $t$. The formulas preserve the old test answers throughout the terminal portion. The concentric formulas agree near the joins, and $R\le\ell/10$ and $\|\boldsymbol{E}-\boldsymbol{I}\|\le\ell/80$ give the support bound.

At both ends apply \Cref{result:opposite-slopes} in the translated coordinates with outer cutoff radius $h$. The slopes are $1,1,-1$, the inner cutoff radius lies in $[g,2h]$ with bounded derivative, and $P-H\ge\delta s$ with $h=o(\delta s)$. The differences $G-P$ and $P-H$ are $O_K(h^3)$ and $O(g^3)$, respectively. On the support of the outer cutoff in \eqref{eq:straight-insertion}, view $G,P$ as functions of $(t,\boldsymbol{y})$ independent of $\boldsymbol{y}$ and use the bounded direction
\[
 \boldsymbol{T}\coloneqq\left(1,\frac{R'(t)}{R(t)}\boldsymbol{Y}\right),\qquad
 \mathrm{D}G(t,\boldsymbol{y})[\boldsymbol{T}]=\mathrm{D}P(t,\boldsymbol{y})[\boldsymbol{T}]=1,\qquad \mathrm{D}A(t,\boldsymbol{y})[\boldsymbol{T}]\le0 .
\]
During the replacement of $A$ on $[t_2,t_2+D_1]$ hold $\boldsymbol{y}$ fixed. The constant difference $G-P$ and the cutoff derivative estimates give bounded third derivatives.

For $1\le j\le3$ the respective bounds on $\|Z^{(j)}\|$ in ordinary time gaps, the last time gap and the final expansion are $O(a(\delta w)^{-j})$, $O(D_1^{1-j})$ and $O(R^{1-j})$. All are $O(g^{1-j})$ since $g\le h\le R\le D_1$ before the final expansion, $R\ge D_1$ thereafter and $g\le a=o(\delta w)$. Use \Cref{result:opposite-slopes} in $(t,\boldsymbol{Y}-Z(t))$ for a single cutoff of radius $g$ with slopes $1,-1$ and $g=o(P-H)$, $P-H\le3g^3$. Child insertions use translations. Thus the minimum of the direct gradient bounds and the maximum of the direct third derivative bounds work at every depth.

\subsection{Adaptive answers and the recursive test budget}
\label{app:straight-answers}

We complete \Cref{result:straight-local} using Appendix~\ref{app:straight-protection} to advance between groups and retain the required exit volume.

\paragraph{Provisional answers and the assignment of tests.}
Activate the first group before the first new answer and fix the initial time gap. On portions already fixed, answer with their actual formulas. On the undetermined part of $[t_0,t_1]$ and in the final expansion give the provisional triple of $\operatorname{Interp}_A(G,P)$. During the subsequent replacement of $A$ give the same formula with $A$ interpolated to zero, and use $G$ afterward.

For child budget $\beta w$, $0<\beta\le1$, count new tests at the parent level by group, including the time gap to the right of each child strip. A group is full when its count, including the current test, reaches $\beta w$. If the current test fills the active group, complete it from the preceding history, traverse subsequent full groups using ordinary passages and activate the first nonfull group before answering. On activation, transfer to the child only earlier parent-level new tests assigned to its strip. The child treats them as virtual old tests answered by $P$. At each such test point,
\[
 \operatorname{Oracle}_{V_{\mathrm{in}}}=\operatorname{Oracle}_P
 \quad\Longrightarrow\quad
 \operatorname{Oracle}_V=\operatorname{Oracle}_{\operatorname{Interp}_A(G,P)}
\]
by \eqref{eq:straight-insertion}. For a new test sent to an active child, add the known triple of $\operatorname{Interp}_A(G,P)-P$ to the returned triple at the same point. Each shared endpoint is charged only to the left piece. If that piece is an undetermined gap, include the endpoint in the avoidance check when fixing the connection. The formulas agree near the join.

On $[D_1,t_2]$, at the parent's original old points $A=0$ locally, whereas $A=1$ near the relative support of $V_{\mathrm{in}}-P$ by Appendix~\ref{app:straight-protection}. Thus the inner correction also vanishes locally at these points. At the two ends use admissibility of $(0,0)$ and $(\boldsymbol{v}_k,\boldsymbol{v}_{k+1})$, respectively. In particular, from $t_2$ onward $R_\iota=\ell/10>16D_1$ and $\varGamma_\iota(\boldsymbol{v}_k,\boldsymbol{v}_{k+1})=\{\boldsymbol{E}-\boldsymbol{I}\}$, so $\|\boldsymbol{y}_\iota-\boldsymbol{E}\|>100r_*\ge100h$. The added cutoff $C_h(\boldsymbol{y}-\boldsymbol{E})$ also vanishes locally. These tests retain the triple of $G$.

\paragraph{Continuation and completion.}
At the initial activation start with prescribed relative center $\boldsymbol{v}_0=0$ and choose the first successor by the rule below. For a subsequent advance or completion, fix the active child's entrance and the preceding history. Draw its exit uniformly from its retained set, with reference law uniform on the ball of radius $\ell'/80$ about that entrance. Independently of this draw, choose the successive prescribed centers in order. Given the preceding prescribed relative center, draw uniformly from its admissible successors in $\mathcal J$ for a child strip or in $\mathcal Z$ for the last relative center. These sets occupy at least $9/10$ of the respective reference balls $\mathcal V,\mathcal Z$ by Appendix~\ref{app:straight-protection}. For activation also require a retained child entrance relative to $\boldsymbol{I}$, leaving at least $9/10+9/10-1=4/5$ of $\mathcal V$. Relative to the uniform reference laws the conditional densities are at most two, and at most $10/9$ for the last relative center.

The initial time gap is fixed and the child preserves its assigned answers. The formula at each remaining test point involves at most two adjacent centers. To bound the loss at one interpolated point, use the product of the two reference laws and condition on an endpoint with the smaller coefficient. The other coefficient is at least $1/2$. By \eqref{eq:choice-loss},
\[
 \mathbb{P}[\text{some earlier answer changes}]
 \le C_d\left(w\left(\frac g{\ell'}\right)^{d-1}+
 s\left(\frac ga\right)^{d-1}+s\left(\frac h\ell\right)^{d-1}\right).
\]
At a remaining test point before $t_2$, a change requires distance at most $g$ between $\boldsymbol{Y}$ and the relative center $Z(t)$. The time gap to the right of the active child has fewer than $\beta w\le w$ earlier tests. The trial balls for the two relative centers at its ends have radii $\ell'/80$ and at least $a/2$, respectively. In ordinary child strips, the other time gaps and the final expansion, the trial balls have radii at least $a/2$, since $R(t)/8\ge D_1/8$ in that expansion. From $t_2$ onward a change requires distance at most $h$ from $\boldsymbol{y}$ to $\boldsymbol{E}$, whose trial ball has radius $\ell/80$. Omit unused portions for a partial advance.

The first two exponents are largest at $d=4$, giving $z_*+3(1/3-160/279)=-1/279$ and $1+3(1/3-71/100)=-13/100$. The exit term tends to zero by Appendix~\ref{app:straight-protection}. Thus the failure probability is below $1/4$, allowing an advance. The map $\boldsymbol{v}_{k+1}\mapsto \boldsymbol{I}+\ell \boldsymbol{v}_{k+1}/(10D_1)$ takes the uniform law on $\mathcal Z$ to the uniform law on $B(\boldsymbol{I},\ell/80)$. For a completion to the end after \mbox{any allowed prefix}, Appendix~\ref{app:choice-counts} gives a lower bound on the retained volume fraction of $B(\boldsymbol{I},\ell/80)$, namely \mbox{$(1-1/4)/(10/9)=27/40>1/2$}.

\paragraph{Recursive and initial budgets.}
By \Cref{result:advance} with $(M_{\mathrm{pos}},q,b_{\mathrm{ban}},\kappa)=(k,\beta w,0,1)$ the strict budget is $k\beta w\ge(1-17\delta)\beta s$. Recursively $1-17\delta\ge1-100s^{-\nu}$, so the recursion after \eqref{eq:recursive-scales} yields $c(1+s^{-\nu})s$. Initially $1-17\delta>1/2$ gives $cs/2$.

Take $\boldsymbol{O}=0$ at the initial scale and put $c'=c/2$.
The uniform laws on $\mathcal{A}_\pm$ have densities $O_d(U^{1-d})$, and $\|\boldsymbol{I}\|+\ell\le101\ell/100<U$. With $k_0$ old and $j$ new tests as in Section~\ref{sec:local-problem} and $b\coloneqq 2\cdot10^5c'$, the conditions $k_0+j<c's$ and $k_0+j<bp$ are equivalent since $s=2\cdot10^5p$.
This gives \Cref{result:straight-local}.
\end{proof}

\section{A local construction in dimension three}
\label{app:three-dimensional}

We prove the three-dimensional case of \Cref{result:local-requirements-all-dimensions} by the construction outlined in Section~\ref{sec:local-constructions}. We write $\boldsymbol{I}$ and $\boldsymbol{E}$ for the entrance and exit centers $\boldsymbol{Z}_-$ and $\boldsymbol{Z}_+$ of Section~\ref{sec:local-problem}, respectively.

\begin{lemma}\label{result:three-local}
Fix $d=3$ and $K>20$. The local requirements of Section~\ref{sec:local-problem} hold. Here an entrance parameter is a pair $(\tau,\boldsymbol{I})$ with entrance center $\boldsymbol{I}$. For each list of old tests, we can retain a measurable set $\mathcal{A}_-$ of such pairs satisfying
\[
 \mathcal{A}_-\subseteq \mathcal{D}_-\coloneqq[-U/4,-U/8]\times[-U/100,U/100]^2,\qquad
 \operatorname{vol}_3(\mathcal{A}_-)\ge\tfrac9{10}\operatorname{vol}_3(\mathcal{D}_-).
\]
For each $(\tau,\boldsymbol{I})\in \mathcal{A}_-$ and each allowed prefix of new tests, we can retain a measurable set $\mathcal{A}_+$ of exit centers $\boldsymbol{E}$ satisfying
\[
 \mathcal{A}_+\subseteq \boldsymbol{I}+[-U/8,U/8]^2,\qquad \operatorname{vol}_2(\mathcal{A}_+)\ge U^2/32 .
\]
\end{lemma}

To apply induction inside a smaller ordered box, we need the stronger statement of
\Cref{result:protected-three}. We prove it in Appendices~\ref{app:three-induction}--\ref{app:three-budget}
and then deduce \Cref{result:three-local} at the outer scale in Appendix~\ref{app:three-outer-application}.

\subsection{Induction with protected columns}
\label{app:three-induction}

The correction in the smaller ordered box must avoid vertical columns with fixed horizontal projections as in Appendix~\ref{app:box-count}. In strip coordinates we allow the center of each protected square of half-side $2H_{i_{\mathrm c}}$ to vary with the longitudinal coordinate.

Use signed physical coordinates $(X,Y_1,Y_2)$ and put $\boldsymbol{Y}\coloneqq(Y_1,Y_2)$, $s\coloneqq X+Y_1+Y_2$. Here $s$ is the longitudinal coordinate and $\boldsymbol{Y}$ the transverse coordinate. Derivative norms are Euclidean in the physical coordinates. For $p>1$ take $z_*=200/279$, $\nu=10^{-10}$, $w=p^{z_*}$ and $\rho=p^{-\nu}$ as in \eqref{eq:recursive-scales} and take
\begin{equation}\label{eq:three-scales}
 \begin{gathered}
 \delta_*\coloneqq 10^{-6},\quad 4/9\le x\le93/200,\quad h\coloneqq p^x,\qquad
 a\coloneqq p^{1/3}=w^{93/200},\\
 u\coloneqq w^{1-\delta_*},\qquad n\coloneqq 8\lceil p^{1/20}/8\rceil,\qquad \gamma\coloneqq 10^{-3},\qquad R(p)\coloneqq n\,u/\gamma .
 \end{gathered}
\end{equation}
Write $R=R(p)$. Here $n$ counts locations per axis of the smaller box.
We write $n_{\mathrm{out}}$ for the outer grid parameter of \eqref{eq:outer-scales}. Use
\[
 (U,b_*)=
 \begin{cases}
 (10^5p,0),&\text{at the initial scale},\\
 (p^{1-\delta_*},p),&\text{at recursive scales}.
 \end{cases}
\]
For intercepts $G_*,H_*$ and a bound $C_0\ge10^8$, on $|s|\le U$ let
\begin{equation}\label{eq:three-lines}
 \begin{gathered}
 A(s)\coloneqq S_{0,U/10}(s),\quad \psi(s)\coloneqq s+b_*A(s),\quad
 G\coloneqq G_*+\psi,\quad H\coloneqq H_*-\psi,\\
 10^{-6}h^{3(1-\delta_*)}\le G-H\le C_0 h^3,\qquad C_0\ge10^8 .
 \end{gathered}
\end{equation}
For center paths $Y_{i_{\mathrm c}}^{\mathrm{col}}$ and widths specified by $H_{i_{\mathrm c}}$, allow a finite family of closed protected columns
$\{(s,\boldsymbol{Y}):|s|\le U\text{ and }\|\boldsymbol{Y}-Y_{i_{\mathrm c}}^{\mathrm{col}}(s)\|_\infty\le2H_{i_{\mathrm c}}\}$,
where $\|Y_{i_{\mathrm c}}^{\mathrm{col}}(s)-Y_{i_{\mathrm c}}^{\mathrm{col}}(s')\|_\infty\le|s-s'|$ and
\begin{equation}\label{eq:three-columns}
 h\le H_{i_{\mathrm c}}\le R,\qquad R^2\le UH_{i_{\mathrm c}},\qquad \sum_{i_{\mathrm c}} H_{i_{\mathrm c}}\le\rho^{100}U .
\end{equation}

\pagebreak[2]
\begin{proposition}\label{result:protected-three}
Fix $C_0\ge10^8$. There are $p_0,c,\mu,M>0$ depending only on $C_0$ such that the following holds for every $p\ge p_0$ and all data satisfying \eqref{eq:three-scales}--\eqref{eq:three-columns}. Put
\[
 q_p\coloneqq c(1+p^{-\nu})p,\qquad \mathcal{D}_-\coloneqq[-U/4,-U/8]\times[-U/100,U/100]^2 .
\]
Given $N^{\mathrm{old}}<q_p$ old tests answered by $G$, one can retain a measurable set of entrance parameters $\mathcal{A}_-\subseteq \mathcal{D}_-$ with $\operatorname{vol}_3(\mathcal{A}_-)\ge(9/10)\operatorname{vol}_3(\mathcal{D}_-)$. For every $(\tau,\boldsymbol{I})\in \mathcal{A}_-$ with entrance center $\boldsymbol{I}$ one can answer new tests adaptively so that each prefix of $N^{\mathrm{new}}$ new tests with $N^{\mathrm{old}}+N^{\mathrm{new}}<q_p$ admits a measurable set of exit centers
\[
 \mathcal{A}_+\subseteq \boldsymbol{I}+[-U/8,U/8]^2,\qquad \operatorname{vol}_2(\mathcal{A}_+)\ge U^2/32 .
\]
For every exit center $\boldsymbol{E}\in \mathcal{A}_+$ there is a $C^3$ completion $V$ of the test history on a neighborhood of the strip. Use $\tau$ as the time shift in the construction. Near $s=\pm U$ require $V=\operatorname{Interp}_{C_h(\boldsymbol{Y}-\boldsymbol{Z}_\pm)}(G,H)$ with $(\boldsymbol{Z}_-,\boldsymbol{Z}_+)=(\boldsymbol{I},\boldsymbol{E})$. On the strip,
\[
 \begin{gathered}
 \|\nabla V\|\ge\mu,\qquad \|\mathrm D^3 V\|\le M,\\
 \operatorname{supp}(V-G)\subseteq
 \{(s,\boldsymbol{Y}):\|\boldsymbol{Y}\|_\infty\le U\text{ and }\|\boldsymbol{Y}-Y_{i_{\mathrm c}}^{\mathrm{col}}(s)\|_\infty>2H_{i_{\mathrm c}}\text{ for every }i_{\mathrm c}\}.
 \end{gathered}
\]
Here the support of $V-G$ is relative to the strip.
\end{proposition}

\begin{proof}[Proof of \Cref{result:protected-three}]
All limits are for $p\to\infty$ with $C_0$ and the numerical choices fixed, uniformly over both choices of $(U,b_*)$, all allowed widths $h$, protected columns and test histories. The positive constants in the gap estimates do not depend on $p$ and are uniform over the same data.

\paragraph{Empty history.}
Draw the trial entrance parameter $(\tau,\boldsymbol{I})$ and exit offset $\boldsymbol{z}_{\boldsymbol{E}}$ independently and uniformly from $\mathcal{D}_-$ and $[-U/8,U/8]^2$, respectively. Use
\[
 Z(s)\coloneqq \boldsymbol{I}+S_{-U/2,U/2}(s)\boldsymbol{z}_{\boldsymbol{E}},\qquad V\coloneqq\operatorname{Interp}_{C_h(\boldsymbol{Y}-Z(s))}(G,H).
\]
For fixed $\boldsymbol{z}_{\boldsymbol{E}}$ the relative speed of $Z$ and $Y_{i_{\mathrm c}}^{\mathrm{col}}$ is bounded. By Appendix~\ref{app:choice-counts}, the probability of hitting any protected column is
\[
 O\left(\sum_{i_{\mathrm c}}(1+U/H_{i_{\mathrm c}})\frac{H_{i_{\mathrm c}}^2}{U^2}\right)
 =O\left(\sum_{i_{\mathrm c}}\frac{H_{i_{\mathrm c}}}{U}\right)=O(\rho^{100}).
\]
Discarding entrance parameters with conditional failure probability above $1/2$ removes a fraction $O(\rho^{100})$ of $\mathcal{D}_-$. On the support of $V-G$ we have $\|\boldsymbol{Y}\|_\infty\le U/100+U/8+h<U$. In $(s,\boldsymbol{Y}-Z(s))$ the inverse differential is bounded since $Z'$ is bounded. The derivatives of $G,H$ with respect to $s$ are $\pm \psi'$, with $\psi'\ge1$. By \eqref{eq:three-lines}, $h(1+pU^{-1})=o(h^{3(1-\delta_*)})$, so \Cref{result:opposite-slopes} applies with one cutoff of radius $h$. The bounds
$|\psi^{(i)}|=O(\mathbf{1}_{\{i=1\}}+pU^{-i})=O(h^{3-i})$
for $1\le i\le3$ give the third derivative estimate.

\paragraph{Induction step.}
By \eqref{eq:recursive-scales}, $w=p^{200/279}<p$.
Assume \Cref{result:protected-three} at scale $w$ with the same $C_0,\mu,M$ and strict test budget $\beta w$. We prove the implication
\[
 \beta w\text{ at }w\quad\Longrightarrow\quad (1-100\rho)\beta p\text{ at }p
 \qquad (0<\beta\le\beta_{\max}\le1)
\]
uniformly in $\beta$.

The induction hypothesis supplies local answers inside a smaller ordered box.
Appendices~\ref{app:three-layout}--\ref{app:three-screen} place and screen candidate regions
for the box in each segment. In Appendices~\ref{app:graph-insertion}--\ref{app:three-activation},
a planar search lets us defer the choice of the box entrance until we decide which
candidate to use, without changing earlier answers. Appendices~\ref{app:three-return}--\ref{app:three-budget}
connect the box exits to the next segment or the end of the strip and verify the test budget.

\paragraph{Order of the parameter choices.}
Fix $c_{\mathrm{pl}}\ge160$. By the order-zero bound in \Cref{result:planar-estimates}, choose $K_0$ sufficiently large that $|c_{\mathrm{pl}}g|\le K_0D_0$ on $[-60D_0,60D_0]^2$ for every planar function in that lemma.
For a prescribed loss bound $\delta_{\mathrm{act}}>0$ in Appendix~\ref{app:three-activation}, fix $0<\beta_{\mathrm{pl}}\le10^{-10}$ for the reference square of Appendix~\ref{app:three-screen}. Choose $\eta,\eta_0>0$ and $0<\beta_{\max}\le1/32$ sufficiently small, then take $p$ sufficiently large. We use the estimate with $\delta_{\mathrm{act}}=1/64$ in Appendix~\ref{app:three-budget}.

We set the candidate scales, the segment lengths and increments, and the strict test budgets.
\begin{equation}\label{eq:three-parameters}
 \begin{gathered}
 k_{\mathrm{cand}}\coloneqq p^{567/1000},\quad N_{\mathrm{pl}}\coloneqq \lceil k_{\mathrm{cand}}\rceil,\quad D\coloneqq N_{\mathrm{pl}}^{3/2},\\
 m_*\coloneqq D/R,\quad B\coloneqq R^2/D,\quad D_c\coloneqq 10^5R,\quad K_{\mathrm{pl}}\coloneqq K_0D,\\[3pt]
 \Delta_c\coloneqq n^3w+10^6(n^3+n^2)u,\quad K_s\coloneqq \lfloor p/\Delta_c\rfloor,\quad
 \bar p\coloneqq K_s \Delta_c,\quad \ell\coloneqq U/(10^5 K_s),\\
 \Delta_0\coloneqq 2K_{\mathrm{pl}}+5h,\quad \Delta\coloneqq \Delta_c+\Delta_0,\\[3pt]
 q_{\mathrm{cand}}\coloneqq \beta k_{\mathrm{cand}},\quad q_{\mathrm{seg}}\coloneqq (1-12\rho)^3\beta n^3w,\quad \theta\coloneqq \gamma^2\rho^2/16 .
 \end{gathered}
\end{equation}
By \eqref{eq:inner-intercept}, $\Delta_c$ is the increment for the inner box with $\omega_c=w$.
In Appendix~\ref{app:inner-box}, $\theta$ enters the lower bounds on the areas of the
available entrance and exit sets.

Write $F\prec J$ if $F/J=O(p^{-140\delta_*})$ uniformly in $x$ and $U$. We will use the four estimates
\begin{equation}\label{eq:four-losses}
 \frac{pR^2h}{U^3},\qquad \frac{\Delta_c a^2}{R^2},\qquad
 \frac{\Delta_c R^3}{k_{\mathrm{cand}}\ell^3},\qquad\frac{k_{\mathrm{cand}}h^2}{R^2}\quad\prec 1 .
\end{equation}
Write $x_F$ for the exponent in $F=\Theta(p^{x_F})$. The floor and ceiling operations affect only constant factors. All terminating decimals in this appendix denote exact rational numbers. We have $x_h=x$, $x_U\in\{1,1-\delta_*\}$, $x_D=0.8505$ and $0.716845<x_u=z_*(1-\delta_*)<z_*<0.716846$. Thus
\[
 \begin{gathered}
 0.766845<x_R=x_u+1/20<0.766846,\\
 0.866844<x_\ell=x_{\Delta_c}+x_U-1\le x_{\Delta_c}=z_*+3/20<0.866846 .
 \end{gathered}
\]
In \eqref{eq:four-losses} the denominator exponents exceed the numerator exponents by more than $0.001305$, $133/750000$, $0.000148$ and $0.03669$, respectively. The smallest of these lower bounds is $0.567+3(0.866844)-0.866846-3(0.766846)=0.000148>140\delta_*$. Likewise,
\begin{equation}\label{eq:three-comparisons}
 \begin{gathered}
 1\prec m_*,\qquad m_*^3h\prec R,\qquad m_*a\prec h,\qquad D\prec\ell,\\
 h\prec k_{\mathrm{cand}},\qquad R\prec hk_{\mathrm{cand}},\qquad k_{\mathrm{cand}}^{1/2}\prec a,\qquad k_{\mathrm{cand}}\prec w,\\
 h\prec u,\qquad m_*h\prec R(w),\qquad R(w)^2\prec uh,\qquad n^2w^{1/3}\prec u,\\
 \Delta_c\prec U,\qquad p^{\delta_*}a\prec U,\qquad p\prec h^{3(1-\delta_*)},\\
 Uh\prec R^2,\qquad pR^2\prec\Delta_c\ell^2,\qquad h^3\prec\ell a^2 .
 \end{gathered}
\end{equation}
Indeed $x_{m_*}=x_D-x_R<0.083655$ and $0.5497<x_{R(w)}=z_*x_R<0.5498$, so the difference of exponents for $m_*h\prec R(w)$ exceeds $0.5497-0.083655-0.465=0.001045$. All other differences of exponents in \eqref{eq:three-comparisons} exceed $0.01$. All ratios still vanish after multiplication by $\rho^{-1000}$. Since $u/w=p^{-z_*\delta_*}=o(\rho^2)$, we have $n^3w\le\Delta_c\le(1+\rho^2)n^3w$ and $0\le p-\bar p<\Delta_c$ by rounding.

\subsection{Placing candidate regions in each segment}
\label{app:three-layout}

For the induction step in \Cref{result:protected-three}, we need several candidate regions for the smaller box in each segment. We arrange these regions so that each test point belongs to at most one of them.

For an entrance parameter $(\tau,\boldsymbol{I})$, measure time $t\coloneqq s-\tau$ from $s=\tau$.
Set $t_j\coloneqq(5000+60j)\ell$ for $0\le j\le K_s$ and $t_f\coloneqq t_{K_s}$.
Measure $v\coloneqq t-t_j\in[0,60\ell]$ from the start of segment $j$ for $0\le j<K_s$.
Every prescribed move from $a_0$ to $a_1$ over $[b_0,b_1]$ follows $(1-S_{b_0,b_1})a_0+S_{b_0,b_1}a_1$ and waits otherwise. For the two types $\varepsilon\in\{0,1\}$ let $\alpha_0\coloneqq9$, $\alpha_1\coloneqq2$ and
\[
 \begin{gathered}
 D_{\mathrm{sw},\varepsilon}\coloneqq \sum_{j=0}^{K_s-1}S_{\alpha_\varepsilon\ell,(\alpha_\varepsilon+2)\ell}(t-t_j),\\
 P_\varepsilon\coloneqq H(\tau)+10^{-4}U+t+\Delta D_{\mathrm{sw},\varepsilon},\qquad
 L_\varepsilon\coloneqq H(s)+\bar p A(s)-\Delta_c D_{\mathrm{sw},\varepsilon} .
 \end{gathered}
\]
Write $P\coloneqq P_0$, $L\coloneqq L_0$. On the indicated subintervals,
\[
 (P_1,L_1)=
 \begin{cases}
 (P,L),&0\le v\le2\ell\text{ or }11\ell\le v\le60\ell,\\
 (P+\Delta_0+\Delta_c,L-\Delta_c),&5\ell\le v\le8\ell .
 \end{cases}
\]
For $5\ell\le v\le8\ell$ the shift combines $\Delta_0$ with \eqref{eq:inner-intercept}. The pairs of functions agree for $11\ell\le v\le60\ell$, permitting the return exchange. For now let $\boldsymbol{i}$ be an index of type $\varepsilon$ with a prescribed center path $Z_{\boldsymbol{i}}$ in the $\boldsymbol{Y}$ coordinates. The grid below specifies these labels and paths, and Appendix~\ref{app:three-screen} determines which labels to retain. If the label is retained, add the first term below (the ordinary term) to $G$. For one selected retained label also add the second (the fine term) with $\boldsymbol{\omega}\in \mathcal{Q}^{\mathrm{off}}_h\coloneqq[-h/16,h/16]^2$.
\begin{equation}\label{eq:three-passages}
 C_h(\boldsymbol{Y}-Z_{\boldsymbol{i}})(P_\varepsilon-G),\qquad
 C_a(\boldsymbol{Y}-Z_{\boldsymbol{i}}-\boldsymbol{\omega})(L_\varepsilon-P_\varepsilon).
\end{equation}

For large $p$, $t_f<U/100$ and the segments lie in $s<0$. For $-h\le t\le t_f$,
\[
 P_\varepsilon-L_\varepsilon=10^{-4}U+2t+(2\Delta_c+\Delta_0)D_{\mathrm{sw},\varepsilon},\qquad
 0<G-P_\varepsilon\le C_0h^3 .
\]
Indeed $\Delta_c K_s\le p$, $\Delta_0=o(\Delta_c)$ and $p=o(h^{3(1-\delta_*)})$ give the second inequality by \eqref{eq:three-lines}. For some $c_{\mathrm{seg}},C_{\mathrm{seg}}>0$,
\[
 c_{\mathrm{seg}}U\le P_\varepsilon-L_\varepsilon\le C_{\mathrm{seg}}p,\qquad
 P_\varepsilon'=1+\Delta D_{\mathrm{sw},\varepsilon}'\ge1,\qquad
 -L_\varepsilon'=1+\Delta_c D_{\mathrm{sw},\varepsilon}'\ge1 .
\]
At fixed $\boldsymbol{Y}-Z_{\boldsymbol{i}}$ the sum of $G$ and the ordinary term has derivative at least one with respect to $s$. The fine cutoff $C_a$ is supported where the ordinary cutoff $C_h$ is one, since $a+h/16<h/2$. For bounded center speed apply \Cref{result:opposite-slopes} in $(s,\boldsymbol{Y}-Z_{\boldsymbol{i}}-\boldsymbol{\omega})$ with one cutoff of radius $a$, since $a(1+\Delta_c\ell^{-1})=o(U)$. Longitudinal derivatives of order $k'\in\{1,2,3\}$ are $O(1+\Delta_c\ell^{-k'})$. Hence $a^3=p$, $a=o(h)$, $h=o(\ell)$ and $\Delta_c\le p$ give bounded third derivatives for center motions with derivative bounds $O(h^{1-k'})$.

For $t\ge t_f$,
\[
 L=H_*-s-\bar p+(\bar p-b_*)A(s),\qquad
 |L'+1|\le\frac{35}{8}\frac{10|\bar p-b_*|}{U}\le\frac18,
\]
using $p/U=10^{-5}$ initially and $p-\bar p<\Delta_c=o(U)$ recursively. For $s\ge U/10$ we have $L=H$.

\paragraph{Grid of labels.}
Use grid coordinates $\boldsymbol{Y}_{\mathrm{grid}}\coloneqq \boldsymbol{Y}-\boldsymbol{I}-10\ell \boldsymbol{e}_2$ and put
\[
 \begin{gathered}
 d_0\coloneqq 10^4h,\qquad J_0\coloneqq \lfloor\ell/(10^4D_c)\rfloor,\qquad
 \lambda_0\coloneqq \left\lfloor(D_c/(8d_0J_0))^{1/2}\right\rfloor,\\
 \lambda_{\mathrm g}\coloneqq J_0\lambda_0,\quad b_{\mathrm{blk}}\coloneqq 2\lambda_{\mathrm g}\lambda_0,\quad
 M_0\coloneqq \lambda_{\mathrm g}^2,\qquad m_{\mathrm g}\coloneqq J_0b_{\mathrm{blk}}=2M_0,\quad T\coloneqq m_{\mathrm g}d_0 .
 \end{gathered}
\]
Here $m_{\mathrm g}$ counts grid indices in one coordinate. Since $2x_u-x-x_\ell>0.1018$, we have $h\ell=o(u^2)$. The definitions yield
\[
 \lambda_0\to\infty,\qquad \frac{b_{\mathrm{blk}}d_0}{D_c}\to\frac14,\qquad \frac{T}{\ell}\to\frac{1}{40000},\qquad
 \lambda_{\mathrm g} d_0=O((h\ell)^{1/2})=o(u).
\]
For $k'\in\mathbb{Z}_{\ge1}$ write $[k']_0\coloneqq\{0,\ldots,k'-1\}$. Use the following label sets for the two types
\[
 \mathcal G_\varepsilon\coloneqq
 \{\boldsymbol{i}\in[m_{\mathrm g}]_0^2:i_1\equiv i_2\equiv\varepsilon\pmod 2\}
 \qquad(\varepsilon=0,1),
\]
called even and odd, respectively. At rest the center with label $\boldsymbol{i}$ has grid coordinates $\boldsymbol{A}_{\boldsymbol{i}}\coloneqq d_0\boldsymbol{i}$, so $Z_{\boldsymbol{i}}=\boldsymbol{I}+10\ell \boldsymbol{e}_2+\boldsymbol{A}_{\boldsymbol{i}}$ in the $\boldsymbol{Y}$ coordinates. In grid coordinates the nominal fine centers form the set
\[
 \mathcal E_*\coloneqq\bigcup_{\boldsymbol{i}\in\mathcal G_0}(\boldsymbol{A}_{\boldsymbol{i}}+\mathcal{Q}^{\mathrm{off}}_h),\qquad
 \operatorname{vol}_2(\mathcal E_*)=\frac{m_{\mathrm g}^2h^2}{256}=\Theta(\ell^2) .
\]
For a block of labels indexed by $\boldsymbol{\iota}\in[J_0]_0^2$, write $\boldsymbol{i}=b_{\mathrm{blk}}\boldsymbol{\iota}+\boldsymbol{z}'$ with $\boldsymbol{z}'\in[b_{\mathrm{blk}}]_0^2$ and put
\[
 \boldsymbol{O}_{\boldsymbol{\iota}}\coloneqq 200D_c \boldsymbol{\iota}+80D_c(1,1),\qquad \boldsymbol{V}_{\boldsymbol{z}'}\coloneqq d_0(\boldsymbol{z}'-(b_{\mathrm{blk}}-1)(1,1)/2),
 \qquad \boldsymbol{A}^{\boldsymbol{\iota}}_{\boldsymbol{z}'}\coloneqq 30D_c \boldsymbol{e}_1+\boldsymbol{V}_{\boldsymbol{z}'} .
\]
For $2\ell\le v\le4\ell$ move the center with label $\boldsymbol{i}$ from $\boldsymbol{A}_{\boldsymbol{i}}$ to $\boldsymbol{O}_{\boldsymbol{\iota}}+\boldsymbol{A}^{\boldsymbol{\iota}}_{\boldsymbol{z}'}$ in grid coordinates, returning for $9\ell\le v\le11\ell$. Each block translates rigidly. Distinct blocks have at least one coordinate ordered the same way at both ends with separation at least $d_0$.

\paragraph{Original trajectories of the odd labels.}
Write an arbitrary global odd label as $\boldsymbol{i}=b_{\mathrm{blk}}\boldsymbol{\iota}+\boldsymbol{z}'=(2j_1+1,2j_2+1)$. Assign it the even grid row
\begin{equation}\label{eq:exchange-row}
 s_*\coloneqq 2((j_2+\lambda_{\mathrm g} j_1)\bmod M_0).
\end{equation}
After the blocks return, keep the centers with even labels at rest. Starting at $v=12\ell$, prescribe the following displacements for the centers with odd labels at intervals of length $T$ and interpolate between them.
\[
 \begin{gathered}
 \nu_1\coloneqq (\lambda_{\mathrm g} j_1)\bmod M_0,\qquad D_{\mathrm{col}}\coloneqq (2\nu_1-1)d_0+600h,\\
 (0,0),\quad(-2T,0),\quad(-2T,D_{\mathrm{col}}),\quad(2T,D_{\mathrm{col}}),\\
 (2T,D_{\mathrm{col}}-T),\quad(-2T,D_{\mathrm{col}}-T),\quad(-2T,0),\quad(0,0).
 \end{gathered}
\]
Each odd grid column translates rigidly and distinct odd centers stay at least $2d_0$ apart. During vertical motion the horizontal separation from even centers is at least $T$. During horizontal motion the vertical separation is at least $600h$. The duration is $7T<\ell$ and the maximum displacement in the maximum norm is $2T$.
For $v\ge12\ell$ only centers with odd labels move along these prescribed paths, apart from one chosen exchange. The exchange is specified in Appendix~\ref{app:three-return}. Transport offsets unchanged outside the specified transitions.

\paragraph{Candidate regions.}
In block $\boldsymbol{\iota}$ of segment $j$ use horizontal coordinates relative to the block origin,
$\boldsymbol{y}\coloneqq \boldsymbol{Y}_{\mathrm{grid}}-\boldsymbol{O}_{\boldsymbol{\iota}}$.
Index the candidates in this block by $i_0$ and define
\[
 \begin{gathered}
 \Delta_T\coloneqq 10^6(1+K_0)D_c,\qquad
 t_d\coloneqq (\lceil300K_{\mathrm{pl}}/\Delta_T\rceil+1/2)\Delta_T,\quad J_t\coloneqq \lfloor\ell/(10\Delta_T)\rfloor,\\
 r\coloneqq v-6\ell-i_0\Delta_T,\quad i_0\in[J_t]_0,\\
 C(r)\coloneqq 60D_c S_{D_c,2D_c}(r)(1-S_{t_d-2D_c,t_d-D_c}(r))(1-2r/t_d,1).
 \end{gathered}
\]
For candidate $i_0$, the local time $r$ is measured from $v=6\ell+i_0\Delta_T$.
In $(r,\boldsymbol{y})$ the candidate region is the union of
\begin{equation}\label{eq:candidate-region}
 \begin{gathered}
 -50D_c\le r\le2D_c,\qquad \|\boldsymbol{y}\|_\infty\le40D_c,\\
 t_d-2D_c\le r\le t_d+50D_c,\qquad \|\boldsymbol{y}\|_\infty\le40D_c,\\
 D_c\le r\le t_d-D_c,\qquad \|\boldsymbol{y}-C(r)\|_\infty\le10B .
 \end{gathered}
\end{equation}
For large $p$, $300K_{\mathrm{pl}}\le t_d\le400K_{\mathrm{pl}}=o(\ell)$, so all candidate regions lie in $5\ell<v<8\ell$. Different blocks are separated by their spacing. Within one block, start and end times differ by at least $\Delta_T/2$ because $t_d/\Delta_T$ is a half-integer. Near an end, another candidate region can only be in its middle part, where $|y_2-60D_c|\le10B$. If both are moving at local times $r,r'$, one switch product, say the second, equals one. Subtracting the two components with multiplier $1-2r/t_d$ gives
\[
 \|C(r)-C(r')\|_\infty\ge60D_c |r-r'|/t_d>20B
\]
since $|r-r'|\ge\Delta_T$ and $D_c^2=10^{10}BD$. Also $|[C(r)]_1|\le[C(r)]_2$, so the moving part misses the centers at rest in block coordinates near $(30D_c,0)$. Thus the candidate regions are disjoint and
\[
 \begin{gathered}
 \#\{\text{candidate regions per segment}\}=J_0^2J_t=\Theta((\ell/R)^3),\\
 \operatorname{vol}_3(\text{one candidate region})=O(R^3+B^2D)=O(R^3).
 \end{gathered}
\]

Choosing a candidate for entry into its segment activates it.
In \eqref{eq:three-parameters}, $q_{\mathrm{seg}}$ applies to the segment as a whole, while $q_{\mathrm{cand}}$ applies to a single candidate region before activation.
In an activated candidate the fine passage switches from type zero to type one. An exchange later in the segment returns it to type zero. Compare the possible returning centers with those allowing entry to the next segment on the same set $\mathcal E_*$ of centers with offsets. A segment crossed without activation can keep type zero throughout.

\paragraph{Paths at the entrance and exit.}
We prescribe all paths before screening. Use transverse coordinates $\boldsymbol{Y}-\boldsymbol{I}$. At the entrance the center is zero in these coordinates through $t=0$.
On $[0,10^3\ell]$ branch successively in the two coordinates to $10\ell \boldsymbol{e}_2+\boldsymbol{A}_{\boldsymbol{i}}$ as in Appendix~\ref{app:branching}. Fix the full tree before removing any paths. For the full coordinate sets $d_0[m_{\mathrm g}]_0$ and $10\ell+d_0[m_{\mathrm g}]_0$, the total duration is less than $8(T+11\ell)<10^3\ell$.
Wait at the end of each path for the rest of the interval.

On $[t_f,t_f+\ell]$ the coefficients of the ordinary terms for the odd labels decrease to zero with factor $1-S_{t_f,t_f+\ell}(t)$. Set
\[
 D_{\mathrm{out}}\coloneqq U/1000,\qquad B_{\mathrm{out}}\coloneqq \lfloor D_{\mathrm{out}}/T\rfloor,\qquad
 \boldsymbol{Z}^{\mathrm{leaf}}_{\boldsymbol{i},\boldsymbol{j}'}\coloneqq 10\ell \boldsymbol{e}_2+B_{\mathrm{out}} \boldsymbol{A}_{\boldsymbol{i}}+d_0\boldsymbol{j}',\quad \boldsymbol{j}'\in[B_{\mathrm{out}}]_0^2 .
\]
Use three successive time intervals of length $D_{\mathrm{out}}$ starting at $t_f+\ell$.
\begin{enumerate}
\item Move the center of each even label from $10\ell \boldsymbol{e}_2+\boldsymbol{A}_{\boldsymbol{i}}$ to $10\ell \boldsymbol{e}_2+B_{\mathrm{out}} \boldsymbol{A}_{\boldsymbol{i}}$.
\item Branch as in Appendix~\ref{app:branching} in the two coordinates to all its leaves $\boldsymbol{Z}^{\mathrm{leaf}}_{\boldsymbol{i},\boldsymbol{j}'}$ with coordinate increments in $d_0[B_{\mathrm{out}}]_0$. Each tree takes less than $16B_{\mathrm{out}} d_0<D_{\mathrm{out}}$. Different roots are separated on some axis by at least $2B_{\mathrm{out}} d_0$, and each tree advances by less than $B_{\mathrm{out}} d_0$ on that axis.
\item Keep the leaf positions fixed during the third interval.
\end{enumerate}

Put $t_a\coloneqq t_f+\ell+3D_{\mathrm{out}}$, $t_b'\coloneqq U/8-\tau$ and $T_r\coloneqq U/10$.
For each leaf and each exit offset prescribe the following path. Move from the leaf $\boldsymbol{Z}^{\mathrm{leaf}}_{\boldsymbol{i},\boldsymbol{j}'}$ to the exit offset $\boldsymbol{z}_{\boldsymbol{E}}\in[-U/8,U/8]^2$ during $[t_b'+4T_r,t_b'+6T_r]$.
The center waits at the leaf until this move and at the exit offset afterwards. Appendix~\ref{app:three-ends} gives the formulas on the retained paths.

\subsection{Screening all segments with one translation}
\label{app:three-screen}

For \Cref{result:protected-three} we screen the candidate regions of Appendix~\ref{app:three-layout} against old test points and protected columns using the same translation $(\tau,\boldsymbol{I})$ in every segment.

\paragraph{A single path.}
Draw $(\tau,\boldsymbol{I})$ uniformly from $\mathcal{D}_-$. For fixed $\tau$, let $Z(s)-\boldsymbol{I}$ be a prescribed path of duration $O(U)$ and bounded speed. Here $\boldsymbol{Y}^{[i_{\mathrm t}]}$ denotes the entire transverse coordinate of old test $i_{\mathrm t}$. The check with half-side $r_0\ge h$ requires, throughout its time interval,
\[
 \begin{gathered} \|\boldsymbol{Y}^{[i_{\mathrm t}]}-Z(s_{i_{\mathrm t}})\|_\infty>r_0\quad\text{at every old test point }(s_{i_{\mathrm t}},\boldsymbol{Y}^{[i_{\mathrm t}]}),\\
 \|Y_{i_{\mathrm c}}^{\mathrm{col}}(s)-Z(s)\|_\infty>2H_{i_{\mathrm c}}+r_0\quad\text{for every protected column }i_{\mathrm c} . \end{gathered}
\]
For $r_0=O(h)$ the exclusion probability due to one old test point is $O(h^2U^{-2})$ by Appendix~\ref{app:choice-counts}. For protected column $i_{\mathrm c}$ it is $O((1+UH_{i_{\mathrm c}}^{-1})H_{i_{\mathrm c}}^2U^{-2})=O(H_{i_{\mathrm c}}U^{-1})$, using time increments of order $H_{i_{\mathrm c}}$. Thus
\begin{equation}\label{eq:translation-loss}
 \mathbb{P}[\text{path excluded}]=O\left(\frac{ph^2}{U^2}+\sum_{i_{\mathrm c}}\frac{H_{i_{\mathrm c}}}{U}\right)=O(\rho^{100})
\end{equation}
by \eqref{eq:four-losses} and $Uh\prec R^2$.

\paragraph{From paths to labels.}
Require the zero path in the $\boldsymbol{Y}-\boldsymbol{I}$ coordinates for $t\le0$ to pass with half-side $5h$. For each label check its initial path from $t=0$ to $t_0$ at $5h$. From $t_0$ through $t_f+\ell$ check its original trajectory at $1000h$, including the fading of the odd terms. This trajectory follows the prescribed block and grid motions without a new branch or a selected exchange. Discard labels failing either check. For each remaining even label $\boldsymbol{i}$ keep only leaves $\boldsymbol{Z}^{\mathrm{leaf}}_{\boldsymbol{i},\boldsymbol{j}'}$ whose terminal paths from $t_f+\ell$ through $t_a$ pass at $5h$. Discard the label if no leaf remains.
Retain or remove each label for the entire sequence. Call the labels retained by these checks present and the others absent.
Fix an even label and specify one of its leaves independently of the translation. If the label is absent, either its initial path fails, its original trajectory fails the $1000h$ check or every leaf fails the terminal check through $t_a$. In the last case the prespecified leaf fails. For an odd label only the first two checks are needed. Each label is therefore absent with probability $O(\rho^{100})$ by \eqref{eq:translation-loss}.
This union bound uses only the prescribed paths of the fixed label. The zero path is checked separately.

\paragraph{From labels to blocks.}
Let $\delta^{\mathrm{miss}}_{\boldsymbol{\iota},0},\delta^{\mathrm{miss}}_{\boldsymbol{\iota},1}$ be the absent fractions of even and odd labels in block $\boldsymbol{\iota}$ and $\delta^{\mathrm{miss}}_0$ the absent fraction among all even labels in the grid. By linearity of expectation the expected sum of these three fractions is $O(\rho^{100})$. Omit all candidate regions in block $\boldsymbol{\iota}$ if $\delta^{\mathrm{miss}}_{\boldsymbol{\iota},0}+\delta^{\mathrm{miss}}_{\boldsymbol{\iota},1}+\delta^{\mathrm{miss}}_0>\rho^{12}$, an event of probability $O(\rho^{88})$ by Markov's inequality.

For a candidate region write $(r_{i_{\mathrm t}},\boldsymbol{y}^{[i_{\mathrm t}]})$ for the old test points in its local coordinates, indexed by test. Use the constants $\eta_0,\eta>0$ fixed in Appendix~\ref{app:three-induction}. We first state the geometric checks and then bound the probability of failure under the original translation law.

\paragraph{Protected columns and number of old test points.}
Require the candidate region in \eqref{eq:candidate-region} to miss all protected columns and contain at most $\eta_0Rh^{-1}$ old test points. In both end windows check an $O(R)$ neighborhood in each transverse coordinate. In the moving part use time increments of order $B+H_{i_{\mathrm c}}$. By \eqref{eq:three-columns}, $BD=R^2\le UH_{i_{\mathrm c}}$ and $H_{i_{\mathrm c}}\le R$. Since $D=o(U)$,
\[
 \mathbb{P}[\text{candidate region meets protected column }i_{\mathrm c}]
 =O\left(\frac{R^2+(B+H_{i_{\mathrm c}})D}{U^2}\right)=O(H_{i_{\mathrm c}}/U).
\]
Summing over the protected columns gives $O(\rho^{100})$.

\paragraph{Horizontal intervals for the planar search.}
Put $\xi_*\coloneqq(R/(m_*^3h))^{1/8}$ and use lengths
\[
 \begin{array}{c|ccc}
 j & P_j^*&L_j^*&H_j^*\\ \hline
 1&m_*\xi_*^3 h&m_*\xi_*^2h&m_*P_1^*\\
 2&\xi_* h&\xi_*^{1/2}h&m_*P_2^*
 \end{array}
\]
on axes $y_2,y_1$, respectively. Require that no old test point satisfy $|r_{i_{\mathrm t}}|\le500h$ and $\|\boldsymbol{y}^{[i_{\mathrm t}]}\|_\infty\le10R$. Define
\[
 \mathcal P_0\coloneqq\{i_{\mathrm t}:\|\boldsymbol{y}^{[i_{\mathrm t}]}\|_\infty\le10R\text{ and }-500h\le r_{i_{\mathrm t}}\le H_1^*+H_2^*+500h\}
\]
and require $\#\mathcal P_0\,P_1^*\le\eta R$. On the $y_{3-j}$ axis keep the complete intervals $[k'P_j^*,(k'+1)P_j^*]\subseteq[-6R,6R]$, $k'\in\mathbb{Z}$, whose distance to the projection of every old test point indexed by $\mathcal P_0$ exceeds $200h$. Each such test point excludes at most three intervals, hence length at most $3\eta R$ is lost on each axis.

For each old test point with $-R\le r_{i_{\mathrm t}}\le6R$ require $\bigl|\|\boldsymbol{y}^{[i_{\mathrm t}]}\|_\infty-8R\bigr|>20h$. Set
$d(r)\coloneqq8R-(8R-8B)S_{3R,5R}(r)$ and require
\[
 \bigl|\|\boldsymbol{y}^{[i_{\mathrm t}]}-C(r_{i_{\mathrm t}})\|_\infty-d(r_{i_{\mathrm t}})\bigr|>20h\qquad(R\le r_{i_{\mathrm t}}\le t_d).
\]

\paragraph{Squares for the smaller box.}
Set
\[
 \begin{gathered}
 b_r\coloneqq B+(D_c-B)S_{t_d,t_d+2D_c}(r),\quad r_{\mathrm{flat}}\coloneqq t_d+2D_c,\\
 r_{\mathrm{box}}\coloneqq r_{\mathrm{flat}}+D_c,\quad l_{\mathrm{box}}\coloneqq 1000(n+1)u,\quad r_{\mathrm{end}}\coloneqq r_{\mathrm{box}}+l_{\mathrm{box}}+D_c .
 \end{gathered}
\]
For each old test point with $-R\le r_{i_{\mathrm t}}\le r_{\mathrm{end}}+2D_c$ and $\|\boldsymbol{y}^{[i_{\mathrm t}]}-C(r_{i_{\mathrm t}})\|_\infty\le2b_{r_{i_{\mathrm t}}}$ record the point and take a closed protected square with
\begin{equation}\label{eq:inner-squares}
 \boldsymbol{c}_{i_{\mathrm t}}\coloneqq D_c(\boldsymbol{y}^{[i_{\mathrm t}]}-C(r_{i_{\mathrm t}}))/b_{r_{i_{\mathrm t}}},\qquad H_{i_{\mathrm t}}^{\mathrm{in}}\coloneqq 10^6D_c h/b_{r_{i_{\mathrm t}}}
\end{equation}
as center and half-side. Write $\mathcal S$ for their union and $\Lambda\coloneqq\sum_{i_{\mathrm t}} H_{i_{\mathrm t}}^{\mathrm{in}}$, counting overlapping squares separately. For the following test of the translation use reference points, independently of any later choice of an actual entrance. Draw $\boldsymbol{y}_0$ and $\boldsymbol{\xi}$ independently and uniformly from $\mathcal{Q}_{\mathrm{in}}\coloneqq[-\beta_{\mathrm{pl}}R,\beta_{\mathrm{pl}}R]^2$ and $[-D_c/100,D_c/100]^2$. Put
\[
 q_{\mathrm{hit}}\coloneqq
 \mathbb{P}\bigl[\operatorname{dist}_\infty(\boldsymbol{y}^{[i_{\mathrm t}]},[\boldsymbol{y}_0,B\boldsymbol{\xi}/D_c])\le20h
            \text{ for some }i_{\mathrm t}\text{ with }-R\le r_{i_{\mathrm t}}\le6R\bigr].
\]
Require
\begin{equation}\label{eq:inner-screen}
 \Lambda+Rq_{\mathrm{hit}}\le\rho^{120}n\,u .
\end{equation}

\paragraph{Joint estimate for the old test points.}
Fix a candidate by its indices $(j,\boldsymbol{\iota},i_0)$. Under the original translation law each of the fewer than $p$ old test points has density at most $CU^{-3}$ in $(r,\boldsymbol{y})$. First sum four contributions, counting overlaps. For the count bound assign $h/(\eta_0R)$ per point in the candidate region. Count one per hit in the excluded region near $r=0$. For the two annulus checks together, count one per hit in either annulus. For the bound on $\#\mathcal P_0$ assign $P_1^*/(\eta R)$ per index in $\mathcal P_0$. Failure of any of these conditions contributes at least one. The fifth and sixth contributions sum to $q_{\mathrm{hit}}+\Lambda/R$. Failure of \eqref{eq:inner-screen} gives $q_{\mathrm{hit}}+\Lambda/R>\gamma\rho^{120}$ since $n\,u=\gamma R$.

The expectations of the first four contributions are bounded, up to fixed factors, by $pU^{-3}$ times
\[
 \frac hR(R^3+B^2D),\qquad R^2h,\qquad (R^2+DB)h,\qquad RP_1^*H_1^* .
\]
Indeed the annuli have radius $O(R)$ for time $O(R)$ and $O(B)$ for time $O(D)$. Also $BD=R^2$ and $P_1^*H_1^*/(Rh)=\xi_*^{-2}$. For $q_{\mathrm{hit}}$ condition on the independent trial points $\boldsymbol{y}_0,\boldsymbol{\xi}$, sum over old test points and then average. By \eqref{eq:curve-loss} the line segment gives an exclusion volume of $7R\cdot O(Rh)$. For $\Lambda/R$ integrate the area $O(b_r^2)$ times $O(h/b_r)$ from $-R$ to $r_{\mathrm{end}}+2D_c$, giving $O((BD+R^2)h)$ since $b_r=B$ up to $t_d$ and $b_r\le D_c$ for the remaining $O(R)$ time. Thus each expectation is $O_{\eta,\eta_0}(pR^2hU^{-3})$. Markov's inequality and \eqref{eq:four-losses} give
\[
 \mathbb{P}[\text{some condition on old test points fails}]
 =O_{\eta,\eta_0}\left(\rho^{-120}\frac{pR^2h}{U^3}\right)=o(\rho^{100}).
\]

\paragraph{Averaging over blocks and segments.}
Omit each candidate region that fails a check. Call a retained candidate pending until it is activated or fixed as unused. Forbid activation of a segment if more than $1/128$ of its candidate regions are omitted. Keep the original trajectories of its retained labels. Let $b_{\mathrm{bad}}$ count such segments. For each candidate the block, column and old-test checks together fail with probability $O(\rho^{88})$. Averaging the omitted fraction within each segment, applying Markov's inequality at $1/128$ and summing over segments gives
\[
 \mathbb{E}[b_{\mathrm{bad}}]=O(\rho^{88}K_s),\qquad
 \mathbb{P}[b_{\mathrm{bad}}>\rho K_s]=O(\rho^{87}).
\]
Use the same trial translation $(\tau,\boldsymbol{I})$ for these checks and the checks at the two ends.

\paragraph{Completing the initial selection.}
For each fixed translation $(\tau,\boldsymbol{I})$ draw the nominal fine center, leaf index and exit offset independently and uniformly from their respective sets
\[
 \boldsymbol{X}_*=\boldsymbol{A}_{\boldsymbol{i}}+\boldsymbol{\omega}\in\mathcal E_*,\qquad \boldsymbol{j}'\in[B_{\mathrm{out}}]_0^2,\qquad \boldsymbol{z}_{\boldsymbol{E}}\in[-U/8,U/8]^2 .
\]
For this translation let $D_{\mathrm{end}}$ be the probability under this product law before any label screening of failing the $5h$ check from the terminal moves through final rest. Use the prescribed paths also for absent labels. Under the uniform law on $\mathcal{D}_-$ before screening, \eqref{eq:translation-loss} bounds both the probability of excluding the zero path and $\mathbb{P}[D_{\mathrm{end}}>1/64]\le64\mathbb{E}[D_{\mathrm{end}}]$ by $O(\rho^{100})$. Retain the entrance parameters $(\tau,\boldsymbol{I})$ that pass the zero path check and satisfy $D_{\mathrm{end}}\le1/64$ and $b_{\mathrm{bad}}\le\rho K_s$. Since $\rho K_s<K_s$, a retained candidate region exists. Its block passed the label screen, so $\delta^{\mathrm{miss}}_0\le\rho^{12}<1/4$. The total fraction of discarded entrance parameters is $O(\rho^{87})<1/10$. Finite choices, minima of continuous distances on compact intervals and integrals over reference laws give measurable sets.
We fix a retained entrance parameter before receiving new tests. The product law used for the terminal check has not fixed the exit.

\subsection{Deferring the choice of entrance to the smaller box}
\label{app:graph-insertion}

For \Cref{result:protected-three} we use the planar answering rule of
\Cref{result:planar-tests} on graphs with horizontal coordinates
$\boldsymbol{y}$ and height $r$.
Fix a retained candidate region. In local time $r$ we have $G'=P'=1$ and $L'=-1$. For a given choice of planar center and horizontal image we describe how to add a branch to the trajectory of a selected even label and a fine passage on activation. Appendix~\ref{app:three-activation} will verify that the choices can be made compatibly with all provisional answers.

\paragraph{Folding the two coordinates.}
For $j=1,2$, use the lengths $P_j^*,L_j^*,H_j^*$ from Appendix~\ref{app:three-screen} on the $y_{3-j}$ axis. Measure the horizontal coordinate from the left end of each retained interval and write $\tau_{\mathrm f}$ for the parameter of the fold. Using $P_a$ of Appendix~\ref{app:planar-function}, set $\kappa_*\coloneqq1-m_*^{-2}$ and
\[
 U_*(\tau_{\mathrm f})\coloneqq P_{L_j^*}(\tau_{\mathrm f})-P_{L_j^*}(\tau_{\mathrm f}-H_j^*),\qquad
 S_*(\tau_{\mathrm f})\coloneqq S_{-L_j^*,-L_j^*/2}(\tau_{\mathrm f})(1-S_{H_j^*+L_j^*/2,H_j^*+L_j^*}(\tau_{\mathrm f})).
\]
For input offset $\delta$ and $(x_0,z_0,\sigma)=(P_j^*/4,0,1),(3P_j^*/4,H_j^*,-1)$ use the two pieces
\[
 \begin{gathered}
 x_{\mathrm f}\coloneqq x_0+\tau_{\mathrm f}+L_j^*-\kappa_*(U_*(\tau_{\mathrm f})+\sigma S_*(\tau_{\mathrm f})\delta),\\
 z_{\mathrm f}\coloneqq z_0+\sigma U_*(\tau_{\mathrm f})+\delta,\qquad -L_j^*\le \tau_{\mathrm f}\le H_j^*+L_j^*.
 \end{gathered}
\]
Since $H_j^*=m_*P_j^*$, each horizontal span is $2L_j^*+(1-\kappa_*)H_j^*=2L_j^*+P_j^*m_*^{-1}=o(P_j^*)$. Fill the remaining parts of the retained interval horizontally at unit speed at the current height plus $\delta$. On discarded intervals and beyond the grid use height $\delta$. Concatenate the parameter intervals to obtain maps $F_j$ with $F_j(\tau_{\mathrm f},0)=(x^{\mathrm f}_j(\tau_{\mathrm f}),z^{\mathrm f}_j(\tau_{\mathrm f}))$. Choose origins with $x^{\mathrm f}_1(11D/4)=x^{\mathrm f}_2(0)=0$ and define
\[
 (y_1,\delta)\coloneqq F_2(u_0,w_0),\qquad (y_2,r)\coloneqq F_1(v_0,\delta),\qquad
 \varPhi(u_0,v_0,w_0)\coloneqq (y_1,y_2,r).
\]
The second output of $F_2$ is the input offset for $F_1$. For $|w_0|<50h$ the input offsets for $F_2,F_1$ are bounded by $50h=o(L_2^*)$ and $H_2^*+51h=o(L_1^*)$, respectively. On each rise or fall, $0\le U_*'\le1$ and $S_*=1$ wherever $U_*'\ne0$. Hence
\[
 \det\mathrm D_{(\tau_{\mathrm f},\delta)}(x_{\mathrm f},z_{\mathrm f})=1-\sigma\kappa_*S_*'\delta\ge1/2,\qquad
 \frac{\partial x_{\mathrm f}}{\partial \tau_{\mathrm f}}=1-\kappa_*U_*'-\sigma\kappa_*S_*'\delta>0 .
\]
Indeed $|S_*'\delta|=o(1)$ and $U_*'S_*'=0$. On the horizontal pieces both displayed quantities are one.

At fixed offset the horizontal coordinate increases onto $\mathbb R$ by the unit-speed tails. At fixed horizontal coordinate the vertical derivative in the offset is the determinant divided by $\frac{\partial x_{\mathrm f}}{\partial \tau_{\mathrm f}}$, hence positive. Thus each fold is injective. Solving first at $y_1$ and then at $y_2$ gives a graph for each fixed $w_0$. At fixed $\boldsymbol{y}$ the graph height $r$ increases strictly with $w_0$.

For $1\le i\le3$ the derivatives of order $i$ of $F_j$ are $O((L_j^*)^{1-i})$ by the offset bounds. For the joint inverse of each two-variable fold the adjugate has bounded entries and the determinant is at least $1/2$. Thus the inverse differential is bounded, and differentiating the inverse identity twice more gives the same bounds for the inverse. Since $h=o(L_j^*)$, composition gives
\[
 \|\mathrm D^i\varPhi\|+\|\mathrm D^i\varPhi^{-1}\|=O(h^{1-i})\qquad(1\le i\le3).
\]
In parameter coordinates,
\begin{equation}\label{eq:fold-estimates}
 \begin{gathered}
 r=z^{\mathrm f}_1(v_0)+z^{\mathrm f}_2(u_0)+w_0,\qquad |r|=o(R),\\
  \frac{\partial r}{\partial w_0}=1,\qquad
  \|\nabla_{u_0,v_0}r\|\le\sqrt2,\qquad
  \left\|\frac{\partial\varPhi}{\partial w_0}\right\|\le\sqrt3 .
 \end{gathered}
\end{equation}
Here $H_1^*/R=m_*^{-1}\xi_*^{-5}$. The graph band is the image under $\varPhi$ of $|w_0|\le4h$. At fixed $\boldsymbol{y}$, below and above this band mean that $r$ lies below the graph for $w_0=-4h$ or above that for $w_0=4h$, respectively. To check separation from old test points over $\|\boldsymbol{y}\|_\infty\le9R$, suppose $|w_0|\le4h$ and $\max\{\|\boldsymbol{y}^{[i_{\mathrm t}]}-\boldsymbol{y}\|_\infty,|r_{i_{\mathrm t}}-r|\}\le100h$. Then $i_{\mathrm t}\in\mathcal P_0$. Since $|y_1-x^{\mathrm f}_2(u_0)|\le4h$, the $200h$ deletion rule on the first coordinate forces a zero-height piece, so $\delta=w_0$. Repeating on the second coordinate gives $r=w_0$, contrary to $|r_{i_{\mathrm t}}|>500h$.

\paragraph{The planar center and its horizontal image.}
The parameter interval for each retained horizontal interval has length $P_j^*+2\kappa_*H_j^*\in[1.9m_*P_j^*,4m_*P_j^*]$ for large $p$. On each axis use the three horizontal pieces outside the rise and fall, staying more than $100h$ from their ends. Call a trial point selected when both coordinates meet these conditions. The additional horizontal loss per interval is $O(L_j^*+P_j^*m_*^{-1}+h)=o(P_j^*)$. Thus a trial point $\boldsymbol{y}_0$ drawn uniformly from $\mathcal{Q}_{\mathrm{in}}$ misses the selection on at least one axis with probability $O(\eta/\beta_{\mathrm{pl}})+o(1)$. Within $20h$ of selected points and for $|w_0|\le4h$ both maps are translations.

For a selected trial point $\boldsymbol{y}_0$ put $b_{\mathrm{pl}}\coloneqq N_{\mathrm{pl}}^{1/2}$, $\alpha\coloneqq10^{-6}$, $u_{\mathrm{inv}}\coloneqq (x^{\mathrm f}_2)^{-1}(y_{0,1})$ and $v_{\mathrm{inv}}\coloneqq (x^{\mathrm f}_1)^{-1}(y_{0,2})$. Round
\[
 (v_{\mathrm{inv}}-D+u_{\mathrm{inv}}/\alpha)/(2b_{\mathrm{pl}}),\qquad
 (v_{\mathrm{inv}}-D-u_{\mathrm{inv}}/\alpha)/(2b_{\mathrm{pl}})
\]
to the nearest integers $i_{\mathrm{pl}},j_{\mathrm{pl}}$, breaking both ties downward. By the parameter length bound,
\[
 \max\{|u_{\mathrm{inv}}|,|v_{\mathrm{inv}}-11D/4|\}\le4m_*(\beta_{\mathrm{pl}}R+2P_1^*)\le5\beta_{\mathrm{pl}}D.
\]
Both unrounded numbers differ from $7N_{\mathrm{pl}}/8$ by at most $5\beta_{\mathrm{pl}}(1+\alpha^{-1})N_{\mathrm{pl}}/2$, hence $i_{\mathrm{pl}},j_{\mathrm{pl}}\in\{N_{\mathrm{pl}}-\lfloor N_{\mathrm{pl}}/4\rfloor,\ldots,N_{\mathrm{pl}}-1\}$. Define the planar center and its image in the horizontal coordinates by
\[
 \boldsymbol{\zeta}_{\mathrm{pl}}\coloneqq (\alpha b_{\mathrm{pl}}(i_{\mathrm{pl}}-j_{\mathrm{pl}}),D+b_{\mathrm{pl}}(i_{\mathrm{pl}}+j_{\mathrm{pl}})),\qquad
 \boldsymbol{E}_{\mathrm{pl}}\coloneqq (x^{\mathrm f}_2(\zeta_{\mathrm{pl},1}),x^{\mathrm f}_1(\zeta_{\mathrm{pl},2})).
\]
The two rounding errors are at most $1/2$, and $x^{\mathrm f}_1,x^{\mathrm f}_2$ are $1$-Lipschitz. Thus
\[
 \|\boldsymbol{E}_{\mathrm{pl}}-\boldsymbol{y}_0\|_\infty\le\|\boldsymbol{\zeta}_{\mathrm{pl}}-(u_{\mathrm{inv}},v_{\mathrm{inv}})\|_\infty\le b_{\mathrm{pl}}=o(h).
\]

Measure the selected trial points under the original law on $\mathcal{Q}_{\mathrm{in}}$. For any square of half-side $r_0\ge b_{\mathrm{pl}}$, enlargement by $b_{\mathrm{pl}}$ and disjoint translations bound the mass in each of the two images $\boldsymbol{\zeta}_{\mathrm{pl}}$ and $\boldsymbol{E}_{\mathrm{pl}}$ by $O(r_0^2R^{-2})$.

Fix the planar grid row $i_{\mathrm{pl}}$. Rounding requires
\[
 \big|v_{\mathrm{inv}}-D+u_{\mathrm{inv}}/\alpha-2b_{\mathrm{pl}}i_{\mathrm{pl}}\big|\le b_{\mathrm{pl}} .
\]
Each selected horizontal piece of $F_1$ restricts $u_{\mathrm{inv}}$ to an interval of length at most $\alpha(P_1^*+2b_{\mathrm{pl}})$. In a parameter interval of length $l_{\mathrm{par}}$ for $F_2$, selected pieces occupy at most $2P_2^*+l_{\mathrm{par}}m_*^{-1}$, allowing two partial intervals. Thus the selected $u_{\mathrm{inv}}$ length is $O(P_1^*m_*^{-1})$ since $m_*P_2^*/P_1^*=\xi_*^{-2}$ and $b_{\mathrm{pl}}=o(h)$. At fixed $u_{\mathrm{inv}}$ the allowed $v_{\mathrm{inv}}$ length is at most $2b_{\mathrm{pl}}$. Hence the area for this grid row is
\[
 O\left(\frac R{P_1^*}\frac{P_1^*}{m_*}\,2b_{\mathrm{pl}}\right)
 =O\left(\frac{Rb_{\mathrm{pl}}}{m_*}\right)=O(R^2/N_{\mathrm{pl}}).
\]
Each grid row has mass $O(N_{\mathrm{pl}}^{-1})$. Fixing $j_{\mathrm{pl}}$ reverses the slope and gives the same bound for each grid column.

In the graph band over $\|\boldsymbol{y}\|_\infty\le10R$, the length bound and $|y_2-x^{\mathrm f}_1(v_0)|\le H_2^*+4h$ give $|u_0|,|v_0|\le60D$. On each side of zero the retained intervals on each axis have total horizontal length at least $5R$, hence parameter length at least $9.5D$. Consequently
\[
 |y_1|\ge7R\ \Longrightarrow\ |u_0|>5D,\qquad
 |y_2|\ge7R\ \Longrightarrow\ |v_0|>5D .
\]
In each case the corresponding coordinate is on a horizontal unit-speed extension and has the sign of its parameter, also after the shift $11D/4$.

\paragraph{Reaching the graph.}
Start at the center $\boldsymbol{A}^{\boldsymbol{\iota}}_{\boldsymbol{z}'}=30D_c \boldsymbol{e}_1+\boldsymbol{V}_{\boldsymbol{z}'}$ of a present even label in block coordinates. Apply \Cref{result:branching} in its second coordinate relative to $\boldsymbol{A}^{\boldsymbol{\iota}}_{\boldsymbol{z}'}$, with parent center zero and child centers $0,30h$, $A=30h$, beginning at $r=-45D_c$ and taking time $1000h$. Replace~only~this~label's ordinary term by the branching formula. Keep its original branch and all other ordinary terms. The new branch uses $P$, starts at $\boldsymbol{A}^{\boldsymbol{\iota}}_{\boldsymbol{z}'}+30h \boldsymbol{e}_2$, and moves according to
\[
 \begin{array}{c|l}
 \text{time interval}&\text{destination}\\ \hline
 {[-44D_c,-14D_c]}&\boldsymbol{V}_{\boldsymbol{z}'}+6D_c \boldsymbol{e}_1+30h \boldsymbol{e}_2\\
 {[-13D_c,-D_c]}&100R \boldsymbol{e}_1+\boldsymbol{E}_{\mathrm{pl}}\\
 {[-195R,-2R]}&\boldsymbol{E}_{\mathrm{pl}}.
 \end{array}
\]
Put $\sigma_{\mathrm{br}}\coloneqq S_{-45D_c,-45D_c+1000h}(r)$. For incoming offset $\boldsymbol{\omega}_-\in \mathcal{Q}^{\mathrm{off}}_h$, on activation let the fine passage follow the new branch with offset $(1-\sigma_{\mathrm{br}})\boldsymbol{\omega}_-$. Use offset zero thereafter until interpolating to $\boldsymbol{y}_0-\boldsymbol{E}_{\mathrm{pl}}$ over $[-2R,-R]$. Without activation the fine passage may stay with any present even label.

The split lies within $32h$ of the original center. During the first move the separation from its grid row is $30h$ and from other grid rows at least $d_0-30h$. Thereafter the first coordinate is below $7D_c$. Thus the modification fits in the first part of \eqref{eq:candidate-region} and misses every other original cutoff. Apply \Cref{result:branching} and the bounds for \eqref{eq:three-passages}.

\paragraph{Superposition of the passages.}
From $r=-R$ until the outgoing branches begin, let $V_{\mathrm{orig}}$ consist of $G$ and the original label terms of \eqref{eq:three-passages} at that time. A fine term continuing straight stays with its original label. A fine term routed through the new branch occurs only in the central function $V_{\mathrm{cen}}$ defined below and in Appendix~\ref{app:inner-box}. Use
\[
 V_{\mathrm{tot}}\coloneqq V_{\mathrm{orig}}+(V_{\mathrm{cen}}-G).
\]
In particular, $V_{\mathrm{cen}}=G$ leaves all original terms in place. Provisional formulas omit the undetermined fine term.

The stationary label supports in this block lie within $D_c$ of $30D_c \boldsymbol{e}_1$ since $b_{\mathrm{blk}}d_0/D_c\to1/4$. The central correction below is confined to $\|\boldsymbol{y}\|_\infty\le9R$ at the graph, to the moving window in \eqref{eq:candidate-region} between the two end windows, and to $\|\boldsymbol{y}\|_\infty\le2D_c$ at the smaller box. During the transition to and from the moving window, $|[C(r)]_1|\le[C(r)]_2$ gives $\|C(r)-30D_c \boldsymbol{e}_1\|_\infty\ge15D_c$. The half-width around $C(r)$ is at most $10B=o(D_c)$ during motion and at most $2D_c$ elsewhere. Thus these supports are disjoint from the stationary ones. Distinct candidates are disjoint by Appendix~\ref{app:three-layout}. It suffices to estimate each correction with its own background.

\paragraph{Function on the graph.}
For $|r|\le R$ write $g_{\mathrm{pl}}(u_0,v_0)$ for the planar completion $g(u_0,v_0)$ of Appendix~\ref{app:planar-function} with $n_{\mathrm{pl}}=N_{\mathrm{pl}}$, $b_{\mathrm{pl}}=N_{\mathrm{pl}}^{1/2}$, $D_0=D$ and $\boldsymbol{\zeta}=\boldsymbol{\zeta}_{\mathrm{pl}}$. By \eqref{eq:three-comparisons}, $b_{\mathrm{pl}}\le h\le DN_{\mathrm{pl}}^{-1/2}$. Thus \Cref{result:planar-estimates} applies, and the choice of $K_0$ in Appendix~\ref{app:three-induction} gives $g_*\coloneqq K_{\mathrm{pl}}+c_{\mathrm{pl}}g_{\mathrm{pl}}\in[0,2K_{\mathrm{pl}}]$ on $[-60D,60D]^2$. For $d>0$ set
\[
 C^{\mathrm{sq}}_d(\boldsymbol{y})\coloneqq (1-S_{d,d+h}(|y_1|))(1-S_{d,d+h}(|y_2|)),\qquad
 A_0^{\mathrm{in}}\coloneqq C^{\mathrm{sq}}_{8R},\quad B_0\coloneqq C^{\mathrm{sq}}_{8R+3h}.
\]
Put $\widehat P\coloneqq P+\Delta_0$ and $J_*\coloneqq G-P$. Here $J_*$ is constant locally and exceeds $\Delta_0$ since $p=o(h^{3(1-\delta_*)})$. For old test points above the graph band with $-R\le r_{i_{\mathrm t}}\le6R$ and $\|\boldsymbol{y}^{[i_{\mathrm t}]}\|_\infty\le10R$, use $\varPi_{\mathrm{old}}\coloneqq1-P_{\mathrm{old}}$ from Appendix~\ref{app:changes-of-direction} with maximum-norm distance to the upward rays in $(\boldsymbol{y},r)$ and $\sigma=h$. Write $\varPi_\infty(\boldsymbol{y})$ for its value at $r\ge3R/4$. Below the graph band use $G-J_*C_h(\boldsymbol{y}-\boldsymbol{E}_{\mathrm{pl}})$. Above the graph band use
\[
 G+A_0^{\mathrm{in}}\varPi_{\mathrm{old}}(\widehat P-G)+\Delta_0(B_0-A_0^{\mathrm{in}}).
\]
In the graph band $|w_0|\le4h$ use the cutoff $C_{\mathrm{end}}$ in $(u_0,v_0)$ centered at $\boldsymbol{\zeta}_{\mathrm{pl}}$ from Appendix~\ref{app:planar-function}. Put
\begin{equation}\label{eq:graph-function}
 \begin{gathered}
 T_0\coloneqq S_{-h,0}(w_0)g_*+S_{h,2h}(w_0)(\Delta_0-g_*),\\
 V_{\mathrm{ord}}\coloneqq G+B_0T_0-J_*\big((1-S_{0,h}(w_0))C_{\mathrm{end}}+S_{0,h}(w_0)A_0^{\mathrm{in}}\big).
 \end{gathered}
\end{equation}
These three formulas define the ordinary central function $V_{\mathrm{ord}}$. Take $V_{\mathrm{cen}}=V_{\mathrm{ord}}$ without activation and $V_{\mathrm{cen}}=\operatorname{Interp}_{C_a(\boldsymbol{y}-\boldsymbol{y}_0)}(V_{\mathrm{ord}},L)$ on activation. In both cases $V_{\mathrm{cen}}=G$ for $\|\boldsymbol{y}\|_\infty\ge9R$.

Where the physical cutoffs vary, the affected coordinates are on horizontal extensions and hence constant along $w_0$. The local translations give $C_{\mathrm{end}}=C_h(\boldsymbol{y}-\boldsymbol{E}_{\mathrm{pl}})$ since both supports lie in the translation neighborhood. Old test points stay more than $100h$ from the graph band over $\|\boldsymbol{y}\|_\infty\le9R$. Over this range the $10h$ neighborhoods of old test points above the graph band remain above it under upward translation, even with the ray capped at $R/2$ since $|r|=o(R)$ in the graph band. Thus $\varPi_{\mathrm{old}}=1$ near the upper join.

Near $w_0=-4h$ and $4h$, \eqref{eq:graph-function} gives respectively $G-J_* C_h(\boldsymbol{y}-\boldsymbol{E}_{\mathrm{pl}})$ and $G+B_0\Delta_0-J_*A_0^{\mathrm{in}}$, agreeing with the formulas outside the graph band. There, at fixed $\boldsymbol{y}$, $\frac{\partial V_{\mathrm{ord}}}{\partial r}\ge1$ by monotonicity of $\varPi_{\mathrm{old}}$. The annulus check removes the extra term at old test points above the graph band. For old test points below the graph band, we impose the selection condition $\|\boldsymbol{y}^{[i_{\mathrm t}]}-\boldsymbol{E}_{\mathrm{pl}}\|_\infty>20h$.
The exclusion of physical squares in Appendix~\ref{app:three-activation} will enforce this condition.

Since $0\le C_{\mathrm{end}}\le A_0^{\mathrm{in}}\le B_0$, \eqref{eq:fold-estimates} gives, at fixed $u_0,v_0$,
\[
 \frac{\partial V_{\mathrm{ord}}}{\partial w_0}
 =1+B_0\frac{\partial T_0}{\partial w_0}-J_* S_{0,h}'(w_0)(A_0^{\mathrm{in}}-C_{\mathrm{end}}).
\]
The second term is nonnegative. If the last term vanishes, $\|\nabla_{\boldsymbol{y},r}V_{\mathrm{ord}}\|\ge1/\sqrt3$. Otherwise $0<w_0<h$, $C_{\mathrm{end}}<A_0^{\mathrm{in}}\le1$, $B_0=1$ and $T_0=g_*$. At fixed $w_0$ put $\nabla_\parallel\coloneqq\nabla_{u_0,v_0}$ and $S_0\coloneqq S_{0,h}(w_0)$. By \eqref{eq:graph-function},
\[
 \nabla_\parallel(V_{\mathrm{ord}}-G)
 =\nabla_\parallel\bigl(c_{\mathrm{pl}}g_{\mathrm{pl}}-J_*(1-S_0)C_{\mathrm{end}}\bigr)
  -J_*S_0\nabla_\parallel A_0^{\mathrm{in}} .
\]
Since $C_{\mathrm{end}}<1$ we are outside the square of half-side $h/2$. By \eqref{eq:planar-depth} at depth $J_*(1-S_0)/c_{\mathrm{pl}}\ge0$ the first vector has norm at least $c_{\mathrm{pl}}/8\ge20$. Each nonzero component of the second lies on a horizontal extension with parameter of magnitude greater than $5D$. There $C_{\mathrm{end}}$ vanishes locally, $g_{\mathrm{pl}}$ equals the planar background of Appendix~\ref{app:planar-function} and the coordinate depends only on its own parameter with derivative one. Thus the corresponding components have the same sign. Their inner product is nonnegative, so $\|\nabla_\parallel(V_{\mathrm{ord}}-G)\|\ge20$.

Using \eqref{eq:fold-estimates} for the strip background $G$ gives $\|\nabla_\parallel V_{\mathrm{ord}}\|\ge20-\|\nabla_\parallel G\|\ge20-\sqrt2$. The bounded derivative of $\varPhi$ and the fixed change to physical coordinates give a uniform positive lower bound.

For the third derivative use \Cref{result:planar-estimates}. A derivative of order $j$ of $g_{\mathrm{pl}}$ is $O(D b_{\mathrm{pl}}^{-j})$, and the other coordinate or cutoff differentiations each contribute a factor $O(h^{-1})$. Since $D=b_{\mathrm{pl}}^3$, $b_{\mathrm{pl}}\le h$ and $J_*\le C_0 h^3$,
\[
 \|\mathrm D^3 V_{\mathrm{ord}}\|
 =O_{C_0}\left(\sum_{j=0}^3\frac{D}{b_{\mathrm{pl}}^j h^{3-j}}+\frac{J_*}{h^3}\right)=O_{C_0}(1).
\]

Near the support of $C_a(\boldsymbol{y}-\boldsymbol{y}_0)$, after excluding old test points around $\boldsymbol{y}_0$, we have $a+b_{\mathrm{pl}}<h/8$, $C_{\mathrm{end}}=A_0^{\mathrm{in}}=B_0=1$ in the graph band and $\varPi_{\mathrm{old}}=1$ above. Here $g_{\mathrm{pl}}$ is constant and $w_0$ is a translate of $r$. The ordinary function $V_{\mathrm{ord}}$ depends only on $r$ and satisfies
\[
 0\le V_{\mathrm{ord}}-P\le\Delta_0,\qquad 1\le V_{\mathrm{ord}}'\le C(1+D/h),\qquad
 |(V_{\mathrm{ord}}-L)^{(i)}|\le C D/h^i\quad(1\le i\le3).
\]
Here $D=o(U)$, $a(1+Dh^{-1})=o(U)$ and $c_{\mathrm{seg}}U\le V_{\mathrm{ord}}-L\le C a^3$. Thus \Cref{result:opposite-slopes} with one cutoff of radius $a$ centered at $\boldsymbol{y}_0$ and the product rule give the bounds for the fine interpolation.

\paragraph{Provisional answers on the graph.}
While the planar center is undetermined, answer tests using only the original ordinary branches if $r<-R$ or if $|r|\le R$ and the test point lies below the graph band. In \eqref{eq:graph-function}, temporarily replace $C_{\mathrm{end}}$ by zero. We use a single planar test history for the entire graph band of this candidate region. Each new test in the graph band requires at most one planar test at $(u_0,v_0)$ to obtain the triple of $g_{\mathrm{pl}}$. By Appendix~\ref{app:reading-planar-tests}, each planar test uses at most one grid query. Above the graph band take $V_{\mathrm{cen}}=V_{\mathrm{ord}}$. In each case retain the original ordinary terms. Omit the fine term in all provisional answers.

\subsection{Joining the graph to a smaller box}
\label{app:inner-box}

We next connect the graph of Appendix~\ref{app:graph-insertion} to a smaller ordered box.
In the induction step at scale $p$, we will apply the construction of \Cref{result:ordered-completion} in Appendix~\ref{app:box-count} to the smaller box. The induction hypothesis at the smaller scale $p^{200/279}<p$ specified in \eqref{eq:recursive-scales} will supply the local completions for this application.

\paragraph{Expanding the passage.}
On $[R,r_{\mathrm{end}}+2D_c]$ apply Appendix~\ref{app:changes-of-direction} to the old test points used to define the squares in \eqref{eq:inner-squares}, with center $C(r)$, width $b_r$ and maximum-norm distance to the normalized points $(\boldsymbol{y}^{[i_{\mathrm t}]}-C(r_{i_{\mathrm t}}))/b_{r_{i_{\mathrm t}}}$, with $\sigma=h/b_r$. Set
\[
 M_b\coloneqq C_{b_r}(\boldsymbol{y}-C(r))
 \left(1-P_{\mathrm{old}}\left(\frac{\boldsymbol{y}-C(r)}{b_r},\frac{h}{b_r}\right)\right).
\]
Write $M_{\mathrm{flat}}(\boldsymbol{y})$ for the value of $M_b$ for $r\ge r_{\mathrm{flat}}$. The weight $M_b$ is nonincreasing in $r$ at fixed $(\boldsymbol{y}-C(r))/b_r$, has derivative bounds $O(h^{-j})$ for $1\le j\le3$, and vanishes near all old test points there. Unrecorded old test points in this interval lie outside the cutoff support. We claim
\begin{equation}\label{eq:inner-plateau}
 \begin{gathered}
 M_b\le A_0^{\mathrm{in}}\varPi_\infty \qquad (2R\le r\le3R),\\
 M_b=1 \qquad (2R\le r\le r_{\mathrm{end}}+2D_c,\quad
 \|\boldsymbol{y}-C(r)-b_r\boldsymbol{\xi}/D_c\|_\infty\le4\cdot10^4h)
 \end{gathered}
\end{equation}
where the second line assumes $\|\boldsymbol{\xi}\|_\infty\le D_c/100$ and $\boldsymbol{\xi}\notin\mathcal S$. For the first line, $C(r)=0$, $b_r=B$ and $A_0^{\mathrm{in}}=1$ on the support of $M_b$. If $\varPi_\infty(\boldsymbol{y})<1$, an old test point above the graph band satisfies $\|\boldsymbol{y}^{[i_{\mathrm t}]}-\boldsymbol{y}\|_\infty\le4h$, $C(r_{i_{\mathrm t}})=0$ and $b_{r_{i_{\mathrm t}}}=B$. Thus it was recorded, and
\[
 d_{\mathrm{old}}(\boldsymbol{y}/B)\ge(16h-\|\boldsymbol{y}-\boldsymbol{y}^{[i_{\mathrm t}]}\|_\infty)/B\ge12h/B,\qquad M_b=0 .
\]
For the second line $b_r/100+4\cdot10^4h<b_r/2$. An obstruction from the closed support of $P_{\mathrm{old}}$ would give, by the consequence of \eqref{eq:protected-point} with $\boldsymbol{v}=\boldsymbol{\xi}/D_c$ and $c_{\mathrm{err}}=4\cdot10^4$,
\[
 \|\boldsymbol{y}^{[i_{\mathrm t}]}-C(r_{i_{\mathrm t}})-b_{r_{i_{\mathrm t}}}\boldsymbol{\xi}/D_c\|_\infty
 \le16(1+4\cdot10^4)h<10^6h
\]
for some recorded $i_{\mathrm t}$, contradicting $\boldsymbol{\xi}\notin\mathcal S$ by \eqref{eq:inner-squares}. Thus the equality holds in a neighborhood.

For the trial point $\boldsymbol{y}_0\in \mathcal{Q}_{\mathrm{in}}$, consider a proposed entrance $\boldsymbol{\xi}_-\notin\mathcal S$ with $\|\boldsymbol{\xi}_-\|_\infty\le D_c/100$ such that
\[
 \operatorname{dist}_\infty\bigl(\boldsymbol{y}^{[i_{\mathrm t}]},[\boldsymbol{y}_0,B\boldsymbol{\xi}_-/D_c]\bigr)>20h
 \quad\text{for every old test point with }-R\le r_{i_{\mathrm t}}\le6R .
\]
This is a condition on the entrance. Appendix~\ref{app:three-activation} verifies that it can be met together with the other selection conditions.
Use $d(r),b_r$ from Appendix~\ref{app:three-screen} and the square cutoffs $C^{\mathrm{sq}}_d$, factor $\varPi_\infty$ and level $\widehat P=P+\Delta_0$ from Appendix~\ref{app:graph-insertion}. For the central function $V_{\mathrm{cen}}$ use $V^0$ without activation and $V^1$ on activation. On $[R,r_{\mathrm{flat}}]$ set
\begin{equation}\label{eq:from-graph}
 \begin{gathered}
 M_{\mathrm{tr}}\coloneqq (1-S_{2R,3R}(r))A_0^{\mathrm{in}}\varPi_\infty+S_{2R,3R}(r)M_b,\\
 V_{\mathrm{ann}}\coloneqq (1-S_{5R,5R+100K_{\mathrm{pl}}}(r))\Delta_0
 (C^{\mathrm{sq}}_{d(r)+3h}-C^{\mathrm{sq}}_{d(r)})(\boldsymbol{y}-C(r)),\\
 \boldsymbol{W}_r\coloneqq (1-S_{R,2R}(r))\boldsymbol{y}_0+S_{R,2R}(r)(C(r)+b_r\boldsymbol{\xi}_-/D_c),\\
 V^0\coloneqq G+V_{\mathrm{ann}}+M_{\mathrm{tr}}(\widehat P-G),\qquad
 V^1\coloneqq V^0+C_a(\boldsymbol{y}-\boldsymbol{W}_r)(L-\widehat P).
 \end{gathered}
\end{equation}
During the switch in $M_{\mathrm{tr}}$ on $[2R,3R]$, differentiate at fixed $\boldsymbol{y}$, equivalently at fixed $(\boldsymbol{y}-C(r))/b_r$ since $C(r)=0$ and $b_r=B$. Thereafter hold $(\boldsymbol{y}-C(r))/b_r$ fixed. By \eqref{eq:inner-plateau}, $M_{\mathrm{tr}}$ is nonincreasing in this direction, so $G+M_{\mathrm{tr}}(\widehat P-G)$ increases at rate at least one.

From $3R$ onward the square annulus supporting $V_{\mathrm{ann}}$ is disjoint from the central correction. On the annulus take the bounded direction in the coordinates $(r,\boldsymbol{y})$
\[
 \boldsymbol{T}_*\coloneqq(1,C'(r)+d'(r)\operatorname{sign}(\boldsymbol{y}-C(r)))
\]
with $\operatorname{sign}$ applied componentwise. Each varying factor of the square cutoffs in $V_{\mathrm{ann}}$ has zero directional derivative along $\boldsymbol{T}_*$, so $\mathrm{D}V^0(r,\boldsymbol{y})[\boldsymbol{T}_*]\ge1-35\Delta_0 K_{\mathrm{pl}}^{-1}/800>1/2$. The annulus disappears before $t_d$. The cutoff bounds $O(h^{-j})$ and multipliers $O_{C_0}(h^3)$ give bounded third derivatives. The annulus checks and \eqref{eq:inner-plateau} preserve the old test answers. During $D_c\le r\le t_d-D_c$ the outer half-width of the annulus is at most $8B+4h<10B$.

For $R\le r\le2R$ and throughout the switch, $\boldsymbol{W}_r\in[\boldsymbol{y}_0,B\boldsymbol{\xi}_-/D_c]$. By the segment avoidance condition, $A_0^{\mathrm{in}}\varPi_\infty=1$ near the fine correction. For $r\ge2R$ use \eqref{eq:inner-plateau}. Thus \Cref{result:opposite-slopes} applies in $(r,\boldsymbol{y}-\boldsymbol{W}_r)$ with bounded center speed, radius $a$, slopes $1,-1$ and $\widehat P-L\ge c_{\mathrm{seg}}U$.

\paragraph{Parameters for the smaller box.}
Use \eqref{eq:ordering-function} with $d=3$, $\omega_c=w$ and $u,a,n$ from \eqref{eq:three-scales} in coordinates $(\boldsymbol{y},T_c)\in[0,l_{\mathrm{box}}]^3$. Here $T_c$ is an independent coordinate until the embedding in \eqref{eq:isometric-insertion}. Take $\widehat P(r_{\mathrm{box}})$ and $L(r_{\mathrm{box}})$ as the intercepts of the background and the lower function, respectively. Write $P_c$ for the inner-box background $\widehat G$ and $V_c$ for the inner-box completion. By $10^{-4}U\le10p$, $K_s \Delta_c\le p$, $\Delta_0=o(\Delta_c)$ and $t\le U/100$,
\[
 10^{-5}p^{1-\delta_*}\le \widehat P(r_{\mathrm{box}})-L(r_{\mathrm{box}})\le10^7p,\qquad
 |\varPsi(g)|=O(\Delta_c+D_c)=o(p^{1-\delta_*}) .
\]
The second estimate follows from \eqref{eq:ordering-function} on the extended domain. By \eqref{eq:ordering-derivatives}, $a^3=p$ and $n^2w^{1/3}\prec u$,
\[
 \|\mathrm D^i \varPsi(g)\|=O(n^{2i}w/u^i)=O(a^{3-i})
 \quad(1\le i\le3),\qquad
 \frac{an^2w}u=o(p^{1-\delta_*}).
\]
Thus \eqref{eq:ordered-gap} holds for the inner box. We still need the local hypotheses of \Cref{result:ordered-completion}. For the difference between the background and lower function in each child strip we obtain
\[
 10^{-6}a^{3(1-\delta_*)}\le \widehat P(r_{\mathrm{box}})-L(r_{\mathrm{box}})+2\varPsi(g)\le C_0 a^3 ,
\]
as required by \eqref{eq:three-lines} with the same $C_0$.

For a child at scale $w$ we use the recursive choice of half-length $u=w^{1-\delta_*}$ and the width $a=w^{93/200}$ from \eqref{eq:three-scales}.
At a location with nominal center $\bar {\boldsymbol{x}}=(b_{i_1},b_{i_2},b_{i_3})$, use the signs of Appendix~\ref{app:box-geometry} and set
\[
 X'\coloneqq \sigma_1(y_1-\bar x_1),\qquad \boldsymbol{Y}'\coloneqq (\sigma_2(y_2-\bar x_2),T_c-\bar x_3),\qquad s'\coloneqq X'+Y'_1+Y'_2 .
\]
The coordinates $Y'_1,Y'_2$ correspond to axes $2,3$ in Appendix~\ref{app:box-geometry}. In the child strip add $s'+wS_{0,u/10}(s')$ to the background intercept and subtract it from the intercept of the lower function. For each square $i'$ in \eqref{eq:inner-squares} with $|c_{i',2}-\bar x_2|\le100u$, apply \eqref{eq:row-protected-square} with $g=g_{\mathrm{row}}+\sigma_1\bar x_1+s'$, where $g_{\mathrm{row}}$ is the row constant of Appendix~\ref{app:box-count}. Pass to the child strip a protected column of half-side $2H_{i'}^{\mathrm{in}}$ with unit-speed center
\[
 (d_{i'},s'-\sigma_1(c_{i',1}-\bar x_1)-d_{i'}),\qquad
 d_{i'}\coloneqq\sigma_2(c_{i',2}-\bar x_2).
\]
By \eqref{eq:three-comparisons},
\[
 a\le H_{i'}^{\mathrm{in}}\le10^{11}m_*h\le R(w)=o(u),\qquad
 R(w)^2\le u H_{i'}^{\mathrm{in}}.
\]
By \eqref{eq:inner-screen} and Appendix~\ref{app:box-count} at most $\rho^{20}n$ rows per layer are forbidden. In each row with $\Lambda_{i_2}\le\rho^{100}u$, $\sum_{i'}H_{i'}^{\mathrm{in}}\le\rho^{100}u\le(w^{-\nu})^{100}u$ since $1<w<p$. This proves \eqref{eq:three-columns} at $w$. Avoidance of the protected vertical columns by the straight connecting columns is verified separately using \eqref{eq:column-loss}.

\paragraph{Local laws and the inner budget.}
The induction hypothesis at $w$ now supplies the local completions with $q_0=\beta w$. The coordinates $(X',\boldsymbol{Y}')$ are signed physical coordinates of this child, so the outer change of variables in Appendix~\ref{app:outer-boundary} is unnecessary here.
For the density bounds in Section~\ref{sec:local-problem}, use the volume guarantees of the induction hypothesis at $w$. Take the uniform law on the retained entrance pairs. Integrating over the translation coordinate of length $u/8$ gives a marginal density of the entrance center at most $10\cdot50^2/(9u^2)$. For each retained pair and allowed prefix, the uniform law on the corresponding set of exit centers has density at most $32/u^2$.

For sufficiently large $p$ we have $\rho n\ge8$. Since $nwa^2u^{-2}=O(\Delta_c a^2R^{-2})=o(\rho^{18})$, \eqref{eq:block-budgets} holds. With $d=3$, \eqref{eq:three-parameters} and $k_{\mathrm{cand}}=o(w)$ give
\begin{equation}\label{eq:inner-budget}
 q_{\mathrm{cand}}<\min\{\beta w,q_{\mathrm{seg}}\},\qquad
 q_{\mathrm{seg}}=q_3=(1-12\rho)^3\beta n^3w\le\beta\Delta_c .
\end{equation}
For histories within this inner budget we can now apply the assembly lemma. The tests transferred to the box are counted in Appendix~\ref{app:three-activation}.
By \Cref{result:ordered-completion}, the correction avoids the protected vertical columns over $\mathcal S$, that is,
\[
 \operatorname{supp}_{[0,l_{\mathrm{box}}]^3}(V_c-P_c)\cap\bigl(\mathcal S\times[0,l_{\mathrm{box}}]\bigr)=\varnothing .
\]
The entrance $\boldsymbol{\xi}_-$ to the smaller box is fixed at activation. The exit $\boldsymbol{\xi}_+$ from the smaller box may depend on the prefix. Both sets of choices in $[0,l_{\mathrm{box}}]^2$ have area at least
\[
 \frac{17}{20}(2u\rho n)^2=\frac{17}{5}\gamma^2\rho^2 R^2\ge\theta R^2 .
\]

\paragraph{An isometric insertion.}
Extend $P_c,V_c$ to $P^*,V^*$ as follows. For $0\le T_c\le l_{\mathrm{box}}$ use $P^*=P_c$, $V^*=V_c$, with both equal to the extended background outside $[0,l_{\mathrm{box}}]^2$ in the horizontal coordinates. Below and above the box put
\[
 P^*\coloneqq \widehat P(r_{\mathrm{box}})+T_c+\Delta_{\mathrm{ext}},\qquad
 V^*\coloneqq \operatorname{Interp}_{C_a(\boldsymbol{y}-\boldsymbol{\xi})}(P^*,L(r_{\mathrm{box}})-T_c-\Delta_{\mathrm{ext}})
\]
with $(\boldsymbol{\xi},\Delta_{\mathrm{ext}})=(\boldsymbol{\xi}_-,0)$ below and $(\boldsymbol{\xi}_+,\Delta_c)$ above. The end formulas agree by \eqref{eq:inner-intercept}.

To preserve the derivative bounds at every depth of the induction
(Appendix~\ref{app:three-budget}), we use an isometry near the support of $V_c-P_c$.
For $r_{\mathrm{flat}}\le r\le r_{\mathrm{end}}$ set
\begin{equation}\label{eq:isometric-insertion}
 \begin{gathered}
 \chi\coloneqq S_{r_{\mathrm{flat}},r_{\mathrm{box}}}(r)(1-S_{r_{\mathrm{box}}+l_{\mathrm{box}},r_{\mathrm{end}}}(r)),\\
 T_c\coloneqq r-r_{\mathrm{box}}-\chi\,(y_1+y_2)C_{D_c/25}(\boldsymbol{y}),\\
 V^0\coloneqq \operatorname{Interp}_{M_{\mathrm{flat}}(\boldsymbol{y})}(G,P^*(\boldsymbol{y},T_c)),\qquad
 V^1\coloneqq V^0+V^*(\boldsymbol{y},T_c)-P^*(\boldsymbol{y},T_c).
 \end{gathered}
\end{equation}
The switch $\chi$ controls the transverse correction to $r-r_{\mathrm{box}}$ in $T_c$.
These formulas again specify only $V_{\mathrm{cen}}$. For $\|\boldsymbol{y}\|_\infty\ge2D_c$ set $V_{\mathrm{cen}}=G$, retaining $V_{\mathrm{orig}}$ throughout. Since the switches vary on disjoint intervals and $2(35/8)/25=7/20$,
\[
 |T_c-(r-r_{\mathrm{box}})|\le\frac{2D_c}{25},\qquad
 \frac{13}{20}\le\frac{\partial T_c}{\partial r}\le\frac{27}{20},\qquad
 \|\mathrm D^j T_c\|=O(D_c^{1-j})\quad(1\le j\le3).
\]
If $0\le T_c\le l_{\mathrm{box}}$, then $-2D_c/25\le r-r_{\mathrm{box}}\le l_{\mathrm{box}}+2D_c/25$. Since $2/25<1/4$, the first switch in $\chi$ is locally one and the second locally zero by the plateau intervals of $S$. Thus $\chi=1$ locally. As $\frac{\partial P^*}{\partial T_c}\ge1$,
\[
 \frac{\partial V^0}{\partial r}
 =1-M_{\mathrm{flat}}+M_{\mathrm{flat}}\frac{\partial P^*}{\partial T_c}\frac{\partial T_c}{\partial r}
 \ge\frac{13}{20}.
\]
The chain rule with \eqref{eq:ordered-gap}, $P^*-G=O_{C_0}(h^3)$ and $a\le h$ gives bounded third derivatives. We have $M_{\mathrm{flat}}=1$ near the support of $V^*-P^*$ on the two extensions. For some $c_{\mathrm{ext}},C_{\mathrm{ext}}>0$ the two affine functions of $T_c$ there have difference in $[c_{\mathrm{ext}}U,C_{\mathrm{ext}}p]$. Apply \Cref{result:opposite-slopes} in $(T_c,\boldsymbol{y}-\boldsymbol{\xi})$ with radius $a$, slopes $1,-1$ and the inverse bound from $\frac{\partial T_c}{\partial r}\ge13/20$.

Near the support of $V_c-P_c$, $C_{D_c/25}=M_{\mathrm{flat}}=1$ by $l_{\mathrm{box}}<D_c/100$, avoidance of the protected vertical columns over $\mathcal S$ and \eqref{eq:inner-plateau}. Thus
\[
 T_c=r-r_{\mathrm{box}}-y_1-y_2=X+\text{constant},\qquad V^1=V_c .
\]
In this neighborhood the physical coordinates differ only by a permutation and a translation, so both recursive derivative bounds persist. At the original old test points $M_{\mathrm{flat}}$ and $V^*-P^*$ vanish locally. At the ends $T_c=r-r_{\mathrm{box}}$. The lower end joins \eqref{eq:from-graph}. At the upper end the two expressions become
\[
 G+M_{\mathrm{flat}}(P_1-G),\qquad G+M_{\mathrm{flat}}(P_1-G)+C_a(\boldsymbol{y}-\boldsymbol{\xi}_+)(L_1-P_1)
\]
because $P_1=P+\Delta_0+\Delta_c$ and $L_1=L-\Delta_c$.

\subsection{Activating a candidate without changing earlier answers}
\label{app:three-activation}

In the proof of \Cref{result:protected-three}, we show how to activate a retained candidate while preserving all prior answers.

\paragraph{Counting tests.}
Let $N_j$ count new tests in segment $j$ at this level. At a shared endpoint continue straight and count the test toward neither adjacent segment. We have
\[
 \sum_{j=0}^{K_s-1}N_j\le N^{\mathrm{new}},\qquad
 N^{\mathrm{old}}+N^{\mathrm{new}}<(1-100\rho)\beta p .
\]

Count each new test at this level before answering it. By \eqref{eq:candidate-region}, each such test lies in at most one candidate region.
A retained candidate starts pending, with the provisional answers below. While it is pending, its count is the number of these new tests in its region.
If a pending candidate's count first rises to at least $q_{\mathrm{cand}}$, fix an unused completion from the preceding prefix before answering the triggering test.
A pending candidate bypassed by a fixed connection is also fixed as unused.

When a test raises $N_j$ to at least $q_{\mathrm{seg}}$ in the active segment, advance before answering it.
Appendix~\ref{app:three-budget} verifies this rule using \Cref{result:advance}. We first specify the ordinary outgoing terms in all three states.

\paragraph{Selecting the ordinary outgoing branches.}
Measure local time $d'\coloneqq r-r_{\mathrm{end}}\in[0,40D_c]$ from the end of the insertion in \eqref{eq:isometric-insertion}. For each index $\boldsymbol{z}'$ of an odd label in this block define the exit cell center $\boldsymbol{Z}^{\mathrm{cell}}_{\boldsymbol{z}'}$ and the outgoing path $Z^{\mathrm{out}}_{\boldsymbol{z}'}$ by
\[
 \boldsymbol{Z}^{\mathrm{cell}}_{\boldsymbol{z}'}\coloneqq \boldsymbol{V}_{\boldsymbol{z}'}+200h \boldsymbol{e}_2,\qquad
 Z^{\mathrm{out}}_{\boldsymbol{z}'}(d')\coloneqq \boldsymbol{Z}^{\mathrm{cell}}_{\boldsymbol{z}'}+30D_c S_{2D_c,32D_c}(d')\boldsymbol{e}_1-200h S_{32D_c,36D_c}(d')\boldsymbol{e}_2 .
\]
Let $\mathcal J$ consist of the indices $\boldsymbol{z}'$ of the present odd labels in this block. Write $\mathcal L$ for the indices selected for outgoing branches. For a pending or unused candidate take $\mathcal L=\varnothing$. At activation select precisely the $\boldsymbol{z}'\in\mathcal J$ satisfying both conditions below.
\begin{enumerate}
\item $M_{\mathrm{flat}}=1$ on a neighborhood of $\boldsymbol{Z}^{\mathrm{cell}}_{\boldsymbol{z}'}+[-2d_0,2d_0]^2$.
\item Every earlier local test point $(d',\boldsymbol{y})$ of this terminal part satisfies
$\min\{\|\boldsymbol{y}-Z^{\mathrm{out}}_{\boldsymbol{z}'}(d')\|_\infty,\|\boldsymbol{y}-\boldsymbol{A}^{\boldsymbol{\iota}}_{\boldsymbol{z}'}\|_\infty\}>500h$.
For $d'\le2D_c$ also require $\|\boldsymbol{y}-\boldsymbol{Z}^{\mathrm{cell}}_{\boldsymbol{z}'}\|_\infty>2d_0$.
\end{enumerate}
In the ordinary part replace the central correction and the terms indexed by $\mathcal J$ together. Their new multiplier is
\begin{equation}\label{eq:odd-branches}
 \begin{gathered}
 (1-S_{0,2D_c}(d'))\left(M_{\mathrm{flat}}(\boldsymbol{y})+\sum_{\boldsymbol{z}'\in\mathcal L}C_h(\boldsymbol{y}-\boldsymbol{A}^{\boldsymbol{\iota}}_{\boldsymbol{z}'})\right)\\
 {}+S_{0,2D_c}(d')\sum_{\boldsymbol{z}'\in\mathcal L}C_h(\boldsymbol{y}-Z^{\mathrm{out}}_{\boldsymbol{z}'}(d'))
       +\sum_{\boldsymbol{z}'\in\mathcal J\setminus\mathcal L} C_h(\boldsymbol{y}-\boldsymbol{A}^{\boldsymbol{\iota}}_{\boldsymbol{z}'})
 \end{gathered}
\end{equation}
on $P_1-G$. The labels indexed by $\mathcal J\setminus\mathcal L$ keep their original ordinary terms. Retain all other ordinary terms, in particular those of the even labels. Count the strip background $G$ only once. At $d'=0$ this matches the upper extension of the smaller box and the ordinary terms at the original odd centers. For $d'\ge36D_c$ only the original centers remain.

While $S_{0,2D_c}$ changes, the new centers stay at $\boldsymbol{Z}^{\mathrm{cell}}_{\boldsymbol{z}'}$. The cutoffs centered there have disjoint supports on which $M_{\mathrm{flat}}=1$. Thus $\sum_{\boldsymbol{z}'\in\mathcal L}C_h(\boldsymbol{y}-\boldsymbol{Z}^{\mathrm{cell}}_{\boldsymbol{z}'})\le M_{\mathrm{flat}}(\boldsymbol{y})$. The multiplier in \eqref{eq:odd-branches} lies in $[0,1]$ and is nonincreasing during the switch, so the interpolated function has derivative at least one. Motion begins after the corresponding original terms vanish. The moving centers stay $200h$ off their original grid rows and at least $d_0-200h$ off all other grid rows, descending only at empty places. Thus the changes fit in \eqref{eq:candidate-region} and both selection conditions preserve all earlier answers.

\paragraph{Activating a pending candidate.}
The old tests at this level were answered by $G$. Fix a history of fewer than $q_{\mathrm{cand}}$ new tests in a pending candidate region.
Before activation use the provisional graph answers of Appendix~\ref{app:graph-insertion}, $V_{\mathrm{cen}}=V^0$ in \eqref{eq:from-graph} and \eqref{eq:isometric-insertion}, and \eqref{eq:odd-branches} with $\mathcal L=\varnothing$.

Among the new tests received before activation, transfer those with $\boldsymbol{y}\in[0,l_{\mathrm{box}}]^2$ and $0\le T_c\le l_{\mathrm{box}}$ in \eqref{eq:isometric-insertion} to the inner box as virtual old tests answered by $P_c$ at $(\boldsymbol{y},T_c)$. For $0\le T_c\le l_{\mathrm{box}}$ outside this horizontal square, $V^*=P^*$, so the known common formula suffices. At the original old test points $M_{\mathrm{flat}}$ and $V^*-P^*$ vanish locally. Since $q_{\mathrm{cand}}<q_3$ by \eqref{eq:inner-budget}, the available entrance set of the smaller box has area at least $\theta R^2$.

Use the parameter choices for $\delta_{\mathrm{act}}$ in Appendix~\ref{app:three-induction}. Draw independently and uniformly an even label from the block, $\boldsymbol{y}_0$ from $\mathcal{Q}_{\mathrm{in}}$ and $\boldsymbol{\xi}_-$ from the available entrance set of the smaller box. We show that the total discarded probability is at most $\delta_{\mathrm{act}}$ and that every retained choice works for all incoming offsets $\boldsymbol{\omega}_-\in \mathcal{Q}^{\mathrm{off}}_h$.

\begin{enumerate}
\item Obtain the planar center $\boldsymbol{\zeta}_{\mathrm{pl}}$ and its horizontal image $\boldsymbol{E}_{\mathrm{pl}}$ from $\boldsymbol{y}_0$ as in Appendix~\ref{app:graph-insertion}. The new tests in this history give rise to $q<\beta k_{\mathrm{cand}}\le N_{\mathrm{pl}}/32$ planar tests, each using at most one grid query. Exclude the grid rows and columns of the queried vertices and the squares about the planar test points. For $\boldsymbol{E}_{\mathrm{pl}}$ also exclude $q'\le\eta_0Rh^{-1}+\beta k_{\mathrm{cand}}$ physical squares of half-side $10^4h$ about the horizontal coordinates of local old and new test points. Measure all three exclusions under the original trial law, before conditioning on selection. After the initial loss $O(\eta/\beta_{\mathrm{pl}})+o(1)$, use \eqref{eq:planar-loss} with $p_{\mathrm{line}}=O(N_{\mathrm{pl}}^{-1})$ and $p_{\mathrm{sq}}=O(h^2R^{-2})$ for both images. The planar completion then restores $C_{\mathrm{end}}$. The physical squares protect the lower branch, the fine passage in the graph band and the answers at old test points above it.
\item At the split and during the first horizontal move, grid separation ensures that each test point excludes only a bounded number of labels at the corresponding time. For $r\in[-14D_c,-R]$, put $\sigma_{\mathrm{pl}}\coloneqq S_{-13D_c,-D_c}(r)$. The ordinary center of the new branch is $(1-\sigma_{\mathrm{pl}})\boldsymbol{V}_{\boldsymbol{z}'}+\sigma_{\mathrm{pl}}\boldsymbol{E}_{\mathrm{pl}}+\boldsymbol{b}(r)$. The translation $\boldsymbol{b}(r)$ depends only on $r$ and the fixed scales and equals $100R\boldsymbol{e}_1$ at $r=-D_c$. Subtract $\boldsymbol{b}(r)$ from the transverse coordinates of the test point. Increase the half-side of the exclusion square by $h$ since the fine offset has $\ell_\infty$-norm at most $b_{\mathrm{pl}}<h$. Condition on the endpoint with the smaller coefficient as in Appendix~\ref{app:choice-counts}. For each of the $O(k_{\mathrm{cand}}+R/h)$ old and new test points in the candidate region, grid separation and the image bounds give an exclusion probability of $O(h^2R^{-2})$ uniformly over offsets. Including absent labels, the additional loss for both steps after the initial selection is at most
\[
 2q p_{\mathrm{line}}+(q+q')p_{\mathrm{sq}}+\rho^{12}
 +O\left((k_{\mathrm{cand}}+R/h)\frac{h^2}{R^2}\right)=O(\beta)+o(1)
\]
by \eqref{eq:four-losses}.
\item The density of $\boldsymbol{\xi}_-$ is at most $C\theta^{-1}$ times that of the reference point $\boldsymbol{\xi}$. By \eqref{eq:inner-screen}, the probability of failing the segment avoidance condition is at most $C\theta^{-1}q_{\mathrm{hit}}=O(\rho^{118})$. In \eqref{eq:from-graph} and the lower extension of \eqref{eq:isometric-insertion}, only the fine term can change a previous answer to a new test. Since $b_r\ge B$, the densities of $\boldsymbol{y}_0$ and $C(r)+b_r\boldsymbol{\xi}_-/D_c$ in the interpolation defining $\boldsymbol{W}_r$ are $O(R^{-2})$ and $O(\theta^{-1}B^{-2})$, respectively. By $B=R/m_*$, $m_*a\prec h$ and \eqref{eq:four-losses}, the loss is
\[
 O\left(\frac{q_{\mathrm{cand}} a^2}{\theta B^2}\right)
 =O\left(\frac{\beta k_{\mathrm{cand}}(m_*a)^2}{\theta R^2}\right)=o(1).
\]
\item At each test point transferred to the inner box, $\mathrm D^j(V_c-P_c)(\boldsymbol{y},T_c)=0$ for $0\le j\le2$. By the chain rule the correction in \eqref{eq:isometric-insertion} preserves the triple. For a subsequent test in the box, use one child answer to evaluate the correction by the chain rule and add it to the known triple. Keep $V^0$ on the upper extension until the exit from that box is fixed. Select the outgoing branches at activation as in \eqref{eq:odd-branches}. Appendix~\ref{app:three-return} bounds the exit loss after each prefix.
\end{enumerate}

These estimates give the claimed loss. By taking sections of the success event, we find that at least $1-\delta_{\mathrm{act}}$ of the block's even labels each admit a single choice of $\boldsymbol{y}_0,\boldsymbol{\xi}_-$ valid for every incoming offset $\boldsymbol{\omega}_-\in \mathcal{Q}^{\mathrm{off}}_h$.

\paragraph{Unused candidates and tests in the inner box.}
When fixing a pending candidate as unused, use one successful choice for the preceding history and omit the routed fine passage. Keep its resulting ordinary branch and the common central formula $V^0$ above the graph for later tests. Straight continuation along an original even trajectory changes only its fine term, counted in Appendix~\ref{app:three-budget}.

An active candidate uses the inner box and the outgoing rule.
Consider a prefix at which segment $j$ is active and $N_j<q_{\mathrm{seg}}$.
Let $N_j^{\mathrm{in}}$ count the tests in the inner box, including virtual old tests and repetitions. At activation and while segment $j$ remains active, each test counted toward $N_j$ gives rise to at most one such test, so $N_j^{\mathrm{in}}\le N_j<q_{\mathrm{seg}}=q_3$.
Thus the exit guarantee for the smaller box is available for every such prefix.
We use it in Appendix~\ref{app:three-return} to return to the grid.

\subsection{Returning to the original grid with enough exits}
\label{app:three-return}

For \Cref{result:protected-three} we return from the inner-box exits of \Cref{result:ordered-completion} to the grid and estimate the area of attainable nominal fine centers in $\mathcal E_*$ for the next segment.

\paragraph{Transferring the exit offset.}
Use the ordinary outgoing branches selected in Appendix~\ref{app:three-activation}.
The open exit cell at $\boldsymbol{Z}^{\mathrm{cell}}_{\boldsymbol{z}'}$ is $\boldsymbol{Z}^{\mathrm{cell}}_{\boldsymbol{z}'}+(-d_0,d_0)^2$. Discard cell boundaries and require the inner-box exit $\boldsymbol{\xi}_+$ to lie in such a cell with $\boldsymbol{z}'\in\mathcal L$. For this exit cell set the outgoing offset $\boldsymbol{\omega}_+\coloneqq h(\boldsymbol{\xi}_+-\boldsymbol{Z}^{\mathrm{cell}}_{\boldsymbol{z}'})/(16d_0)$. While $0\le d'\le D_c/3$, $S_{0,2D_c}(d')=0$. Interpolate the fine center from $\boldsymbol{\xi}_+$ to $\boldsymbol{Z}^{\mathrm{cell}}_{\boldsymbol{z}'}+\boldsymbol{\omega}_+$, then use
\[
 C_a(\boldsymbol{y}-Z^{\mathrm{out}}_{\boldsymbol{z}'}(d')-\boldsymbol{\omega}_+)(L_1-P_1).
\]
During the switch both cutoffs being interpolated in \eqref{eq:odd-branches} are one near the support of this fine term. Thus the estimates of \eqref{eq:three-passages} apply. Carry the offset unchanged to the next activation or, if there is none, into the terminal construction of Appendix~\ref{app:three-ends}.

\paragraph{One exchange.}
For the outgoing odd label $\boldsymbol{i}=b_{\mathrm{blk}}\boldsymbol{\iota}+\boldsymbol{z}'=(2j_1+1,2j_2+1)$ use the row $s_*$ of \eqref{eq:exchange-row} and the original sweep of Appendix~\ref{app:three-layout}.
Choose an even grid column $r_*\in\{0,2,\ldots,m_{\mathrm g}-2\}$.
Write $j_2+\nu_1=s_*/2+\delta_{\mathrm{col}} M_0$ with $\delta_{\mathrm{col}}\in\{0,1\}$. On the sweep at displacement $D_{\mathrm{col}}-\delta_{\mathrm{col}} T$,
\[
 (2j_2+1)d_0+D_{\mathrm{col}}-\delta_{\mathrm{col}} T
 =2(j_2+\nu_1-\delta_{\mathrm{col}} M_0)d_0+600h=s_*d_0+600h.
\]
The horizontal displacement ranges between $-2T$ and $2T$ and $|(2j_1+1-r_*)d_0|<T$. Strict monotonicity of $S$ on its transition gives a unique time $v_{\mathrm{ex}}$ when the odd center is directly above the target grid point $\boldsymbol{A}_{(r_*,s_*)}$.

For $|v-v_{\mathrm{ex}}|\le10h$ let $\boldsymbol{Z}_{\mathrm{odd}},\boldsymbol{Z}_{\mathrm{even}}$ be the moving odd and resting even centers, respectively. Let $\operatorname{Rot}(\vartheta)$ rotate vectors about the origin by $\vartheta$ radians counterclockwise in the ordered $(Y_1,Y_2)$ plane. Replace the pair by
\[
 \frac{\boldsymbol{Z}_{\mathrm{odd}}+\boldsymbol{Z}_{\mathrm{even}}}{2}\pm\frac12\operatorname{Rot}(\vartheta(v))(\boldsymbol{Z}_{\mathrm{odd}}-\boldsymbol{Z}_{\mathrm{even}}),\qquad
 \vartheta(v)\coloneqq\pi S_{v_{\mathrm{ex}}-10h,v_{\mathrm{ex}}+10h}(v).
\]
Carry the fine term with the rotated center starting at $\boldsymbol{Z}_{\mathrm{odd}}$, keeping its offset fixed. Both types use the same pair of functions during the exchange. At the end the two ordinary terms are restored as an unordered pair and the fine term is on the even center.

Speed is at most $35/2$ before the exchange. Encounters at one target grid point during a sweep are separated by at least $4d_0/35>20h$, and a vertical move separates the sweeps. Distinct target grid points are at least $2d_0$ apart. Thus the possible modification regions
\begin{equation}\label{eq:exchange-regions}
 |v-v_{\mathrm{ex}}|\le10h,\qquad \|\boldsymbol{Y}_{\mathrm{grid}}-\boldsymbol{A}_{(r_*,s_*)}\|_\infty\le800h
\end{equation}
are disjoint. The horizontal gap is at most $175h$ and the vertical gap $600h$, so $\|\boldsymbol{Z}_{\mathrm{odd}}-\boldsymbol{Z}_{\mathrm{even}}\|\le(175^2+600^2)^{1/2}h=625h$. Rotation preserves the separation. The supports of the modified cutoffs lie in \eqref{eq:exchange-regions} away from the other centers. The original $1000h$ checks keep these supports away from old test points and protected columns. Differentiating the rotation gives center bounds $O(h^{1-j})$ for $1\le j\le3$.

\paragraph{Measuring available exits.}
Fix a prefix with fewer than $q_{\mathrm{seg}}$ new tests in the segment. Use the exit layer of the smaller box given by \Cref{result:ordered-completion}. Partition all odd labels of the block into $\lambda_0^2$ arrays, each with $\lambda_{\mathrm g}$ consecutive values of $j_1$ and of $j_2$. Since $l_{\mathrm{box}}<D_c/100$ and $b_{\mathrm{blk}}d_0/D_c\to1/4$, their open exit cells $\boldsymbol{Z}^{\mathrm{cell}}_{\boldsymbol{z}'}+(-d_0,d_0)^2$ cover the box projection up to boundaries. Call an array complete if all its cells lie in the nominal squares of side $2u$ in that layer. Keep the complete arrays before screening for available exits. Let $\mathcal{Q}_{\mathrm{out}}$ be the union of the open cells in these arrays. Up to cell boundaries, only boundary strips are lost, of relative area $\delta_{\mathrm{bd}}=O(\lambda_{\mathrm g}d_0/u)=o(1)$. Thus $\operatorname{vol}_2(\mathcal{Q}_{\mathrm{out}})\ge c_{\mathrm{out}}\theta R^2$ for a fixed $c_{\mathrm{out}}>0$.

Choose one of these complete arrays uniformly and, independently, draw the nominal fine center $\boldsymbol{X}_*=\boldsymbol{A}_{(r_*,s_*)}+\boldsymbol{\omega}_+$ uniformly on $\mathcal E_*$. Invert \eqref{eq:exchange-row} within the array by solving successively
\[
 j_2\equiv s_*/2\pmod{\lambda_{\mathrm g}},\qquad
 j_1\equiv\frac{s_*/2-j_2}{\lambda_{\mathrm g}}\pmod{\lambda_{\mathrm g}} .
\]
Each run of consecutive indices has a unique representative of the required residue class. For the resulting $\boldsymbol{i}=b_{\mathrm{blk}}\boldsymbol{\iota}+\boldsymbol{z}'$ take the trial inner-box exit $\boldsymbol{\xi}_+\coloneqq \boldsymbol{Z}^{\mathrm{cell}}_{\boldsymbol{z}'}+(16d_0/h)\boldsymbol{\omega}_+$. Since $M_0=\lambda_{\mathrm g}^2$, the uniform even grid row selects a uniform exit cell within the array. The independent offset has the same scaling in every cell. Thus $\boldsymbol{\xi}_+$ is uniform on $\mathcal{Q}_{\mathrm{out}}$ and independent of $r_*$. Both $\boldsymbol{\xi}_+$ and $\boldsymbol{X}_*$ use the same row and offset. By the $17/20$ lower bound on the volume fraction in \Cref{result:ordered-completion},
\[
 \mathbb{P}[\boldsymbol{\xi}_+\text{ is outside the available inner-box exit set}]\le\frac{1-17/20}{1-\delta_{\mathrm{bd}}}<\frac16 .
\]

Under the same unconditioned trial, each exit cell has probability
$4d_0^2/\operatorname{vol}_2(\mathcal{Q}_{\mathrm{out}})=O(h^2/(\theta R^2))$.
There are $b_{\mathrm{blk}}^2/4$ odd labels in the block, $b_{\mathrm{blk}}d_0=\Theta(R)$, and the target even label is uniform on $\mathcal G_0$. The block screen thus bounds the loss from absent labels by $O(\rho^{12}/\theta)$. For $\boldsymbol{\xi}_+$ in the available exit set of the smaller box, \eqref{eq:inner-plateau} covers the square of half-side $2d_0$ about $\boldsymbol{Z}^{\mathrm{cell}}_{\boldsymbol{z}'}$ since $3d_0<4\cdot10^4h$. Each of the $O(R/h+k_{\mathrm{cand}})$ test points recorded before activation in the terminal part excludes only a bounded number of exit cells by separation.

We bound the remaining exclusion probabilities for each test point.
\begin{enumerate}
\item On the upper extension and during contraction, exit cell interiors stay disjoint and the scale factor is at least $h/(16d_0)$. The excluded area in $\boldsymbol{\xi}_+$ is $O(a^2)$, giving exclusion probability $O(a^2/(\theta R^2))$.
\item On unmodified trajectories, including return and rest, at most one center can contribute to the exclusion at a given test point. Multiply the probability of the odd exit cell or the even label probability $4/m_{\mathrm g}^2=O(h^2/\ell^2)$ by the independent offset bound $4a^2/\operatorname{vol}_2(\mathcal{Q}^{\mathrm{off}}_h)=256a^2/h^2$.
\item By \eqref{eq:exchange-regions} a test point lies in at most one exchange region. Multiply the exit cell probability by $2/m_{\mathrm g}=O(h/\ell)$ for the independent even grid column, giving $O(h^3/(\theta\ell R^2))$.
\end{enumerate}
Using $q_{\mathrm{seg}}\le\Delta_c$ from \eqref{eq:inner-budget}, the loss in addition to $1/6$ is at most
\begin{equation}\label{eq:exit-loss}
 \frac C\theta\left(\rho^{12}+(R/h+k_{\mathrm{cand}})\frac{h^2}{R^2}
 +\Delta_c\left(\frac{a^2}{R^2}+\frac{h^3}{\ell R^2}\right)\right)=o(1)
\end{equation}
by \eqref{eq:four-losses} and $h^3\prec\ell a^2$. Under this trial $\boldsymbol{X}_*$ is uniform on $\mathcal E_*$, and the successful choices are measurable by the congruences and cell maps. Applying Appendix~\ref{app:choice-counts} with density ratio one gives a measurable set of attainable nominal fine centers in $\mathcal E_*$ with relative area at least \mbox{$1-1/6-o(1)>3/4$}.

\subsection{Connecting the grid to the two ends of the strip}
\label{app:three-ends}

For \Cref{result:protected-three} we join both ends to the grid, use the entrance parameters retained in Appendix~\ref{app:three-screen} and obtain the required area of strip exit centers from the area of compatible fine centers on the grid.

\paragraph{Formulas on the retained paths.}
Use the trees and time intervals of Appendix~\ref{app:three-layout}.
Use transverse coordinates $\boldsymbol{Y}-\boldsymbol{I}$. Start with the single end formula at zero in these coordinates, corresponding to entrance center $\boldsymbol{I}$ in the $\boldsymbol{Y}$ coordinates. For $-h\le t\le0$ use the following formula with both cutoffs evaluated at $\boldsymbol{Y}-\boldsymbol{I}$.
\begin{equation}\label{eq:end-width}
 \operatorname{Interp}_{C_h}\big(G,\operatorname{Interp}_{C_{r_{\mathrm{tip}}}}(P,L)\big),\qquad
 r_{\mathrm{tip}}\coloneqq 2h+(a-2h)S_{-h,0}(t).
\end{equation}
Here $L=H$, $G'=P'=-L'=1$, $P-L=\Theta(U)$, $h=o(U)$ and $|r_{\mathrm{tip}}'|=O(1)$. Apply \Cref{result:opposite-slopes} with fixed outer cutoff radius $h$. At $r_{\mathrm{tip}}=2h$ we recover the single passage, and at $r_{\mathrm{tip}}=a$ the two corrections in \eqref{eq:three-passages} with zero offset.

On $[0,10^3\ell]$ use the fixed tree and retain only paths to present labels. Carry the fine term along the path of a selected present even label with offset $S_{0,10^3\ell}(t)\boldsymbol{\omega}$, waiting at the end for the rest of the interval.
By \Cref{result:branching} the branching support stays within $2h$ of retained paths in the maximum norm.

On $[t_f,t_f+\ell]$ decrease the coefficients of the ordinary terms for the odd labels to zero by multiplying them by $1-S_{t_f,t_f+\ell}(t)$.
For the next three intervals of length $D_{\mathrm{out}}$ ending at $t_a$, use the prescribed paths for present even labels and their retained leaves. Keep the original fine offset during the first two intervals.
On the third interval put $S_{\mathrm{fade}}\coloneqq S_{t_a-D_{\mathrm{out}},t_a}(t)$. For provisional answers multiply the coefficients of all ordinary terms by $1-S_{\mathrm{fade}}$. In the completion let the other terms fade, keep the chosen leaf's ordinary term at full weight and use offset $(1-S_{\mathrm{fade}})\boldsymbol{\omega}$ there. Later provisional answers use $G$.

From $t_a$ use \eqref{eq:end-width} with both cutoffs centered at the chosen leaf and with $r_{\mathrm{tip}}=a+(2h-a)S_{t_b',t_b'+T_r}(t)$. By Appendix~\ref{app:three-layout}, $G'\ge P'=1$ and $-9/8\le L'\le-7/8$ after $t_f$, preserving $G>P$ and $P-L\ge c_{\mathrm{seg}}U$. Apply \Cref{result:opposite-slopes} to the separate fine cutoff of radius $a$ before widening. During widening apply it with outer cutoff radius $h$. Here $L=H$, $G'=P'=-H'=1$, $|r_{\mathrm{tip}}'|=O(h/U)$ and, for some $C_{\mathrm{term}}>0$, $P-L\le C_{\mathrm{term}}p$.

Move from the chosen leaf $\boldsymbol{Z}^{\mathrm{leaf}}_{\boldsymbol{i},\boldsymbol{j}'}$ to the exit offset $\boldsymbol{z}_{\boldsymbol{E}}\in[-U/8,U/8]^2$ during $[t_b'+4T_r,t_b'+6T_r]$. Since $\tau+t_b'+6T_r=29U/40<U$, the final formula holds near $s=U$ with strip exit center $\boldsymbol{E}=\boldsymbol{I}+\boldsymbol{z}_{\boldsymbol{E}}$. The fading weights are nonincreasing and the moving portions obey the estimates for \eqref{eq:three-passages}. The bounds $t_a<U/50$, $\|\boldsymbol{Z}^{\mathrm{leaf}}_{\boldsymbol{i},\boldsymbol{j}'}\|_\infty\le10\ell+D_{\mathrm{out}}$ and $\|\boldsymbol{I}\|_\infty\le U/100$, together with the candidate sizes, keep the support of $V-G$ in $\|\boldsymbol{Y}\|_\infty<U$.

\paragraph{Converting available area to exits.}
Fix a retained translation and a prefix. Call a nominal fine center compatible if it has a present even label and can be reached through the preceding segments with this history. Suppose a measurable set of such centers occupies at least half of $\mathcal E_*$. First use the product law for $\boldsymbol{X}_*,\boldsymbol{j}',\boldsymbol{z}_{\boldsymbol{E}}$ before restricting $\boldsymbol{X}_*$. While the coefficients of the ordinary odd terms decrease to zero and during the first two subsequent intervals, only the fine term can change an answer. For fixed $\boldsymbol{j}'$ the paths from different roots are separated, so a test point excludes at most $4a^2$ of offset area over all roots.

From the third interval on, the ordinary term may change. The quotient and remainder in $B_{\mathrm{out}} \boldsymbol{i}+\boldsymbol{j}'$ recover $\boldsymbol{i},\boldsymbol{j}'$ uniquely. The $m_{\mathrm g}^2 B_{\mathrm{out}}^2/4$ nominal leaves are equally likely and separated by $d_0$, so
\[
 \sup_{\boldsymbol{z}}\mathbb{P}[\|\boldsymbol{Z}^{\mathrm{leaf}}_{\boldsymbol{i},\boldsymbol{j}'}-\boldsymbol{z}\|_\infty\le10h]\le\frac{4}{m_{\mathrm g}^2B_{\mathrm{out}}^2}
 =O(h^2/U^2)
\]
since $m_{\mathrm g}B_{\mathrm{out}}d_0/D_{\mathrm{out}}\to1$. During the last interpolation condition on the endpoint with the smaller coefficient for the same bound. For a present even label, a trial leaf that passes the terminal check through $t_a$ is retained.

Condition only on $\boldsymbol{X}_*$ belonging to the compatible set. The leaf index $\boldsymbol{j}'$ and the exit offset $\boldsymbol{z}_{\boldsymbol{E}}$ remain independent and uniform, and the failure probability increases by at most a factor of two. By \eqref{eq:four-losses} and \eqref{eq:three-comparisons} it is at most
\[
 2\left(D_{\mathrm{end}}+O\left(\frac{pa^2}{\ell^2}+\frac{ph^2}{U^2}\right)\right)
 \le\frac1{32}+o(1)<\frac12 .
\]
Appendix~\ref{app:choice-counts} with density ratio one for $\boldsymbol{z}_{\boldsymbol{E}}$ and translation by $\boldsymbol{I}$ gives a set of strip exit centers $\boldsymbol{E}=\boldsymbol{I}+\boldsymbol{z}_{\boldsymbol{E}}$ of area at least $(U/4)^2/2=U^2/32$.

\subsection{Advancing between segments and completing the induction}
\label{app:three-budget}

To complete \Cref{result:protected-three}, apply \Cref{result:advance} to the segment counts
of Appendix~\ref{app:three-activation} with $(M_{\mathrm{pos}},q,b_{\mathrm{ban}},\kappa)=(K_s,q_{\mathrm{seg}},b_{\mathrm{bad}},1)$.
We first verify entry, continuation and completion.

\paragraph{Entry and continuation.}
A segment is permitted if the screening conditions allow activation. It is eligible if also $N_j<q_{\mathrm{seg}}$. For entry to an eligible segment fix, in each block with a pending candidate, the one with least $i_0$ for the following comparison. A block with none has lost each of its $J_t$ choices at screening or to at least $q_{\mathrm{cand}}$ tests. Using $q_{\mathrm{seg}},q_{\mathrm{cand}}$ from \eqref{eq:three-parameters} and the third bound in \eqref{eq:four-losses},
\[
 \frac{\#\{\text{blocks with no pending choice}\}}{J_0^2}
 \le\frac1{128}+\frac{q_{\mathrm{seg}}}{q_{\mathrm{cand}} J_0^2 J_t}
 \le\frac1{128}+\frac{\Delta_c}{k_{\mathrm{cand}}J_0^2J_t}\le\frac1{64}.
\]
On the union $\mathcal E_*$ of the nominal even offset squares measure fractions by area divided by $\operatorname{vol}_2(\mathcal E_*)$. Initially the present even labels account for a fraction $1-\delta^{\mathrm{miss}}_0\ge3/4$. After each activation the attainable fraction is at least $3/4$ at every allowed prefix by Appendix~\ref{app:three-return}.

For each prospective incoming even label $\boldsymbol{i}$, continue straight across the skipped segments, including shared endpoints, and through the target segment up to the start of the split in its block. At a given earlier test, consider only labels still on this straight portion. Different splitting times can only reduce this set. Since the original even centers are at least $d_0$ apart and $2(a+h/16)<d_0$, at most one label can satisfy
\[
 \|\boldsymbol{Y}-Z_{\boldsymbol{i}}-\boldsymbol{\omega}\|_\infty\le a\qquad\text{for some }\boldsymbol{\omega}\in \mathcal{Q}^{\mathrm{off}}_h .
\]
For that label the map $\boldsymbol{\omega}\mapsto \boldsymbol{X}_*=\boldsymbol{A}_{\boldsymbol{i}}+\boldsymbol{\omega}$ is a translation. Thus each test excludes area at most $4a^2$ in $\mathcal E_*$. Taking the union over at most $p$ earlier tests costs at most $4pa^2$ in total. Appendix~\ref{app:three-return} covers departure from the preceding active segment. From the split onward Appendix~\ref{app:three-activation} protects the earlier answers simultaneously for all incoming offsets of each successful label.

All blocks have equal nominal area, with independent uniform choices of even label and offset within each block. By Appendix~\ref{app:three-activation} with $\delta_{\mathrm{act}}=1/64$, in every block with a pending choice all but a fraction $1/64$ of the even labels admit entry for every incoming offset. Thus the fraction allowing an advance is at least
\[
 \frac34-\frac1{64}-\frac1{64}-\frac{4pa^2}{\operatorname{vol}_2(\mathcal E_*)}>0 .
\]
Indeed $pa^2/\ell^2=o(1)$ by $pR^2\prec\Delta_c\ell^2$ and $\Delta_c a^2\prec R^2$. The first activation precedes the first new answer, so the initial tree has no earlier new tests. On an actual advance fix jointly a compatible exit from the preceding active segment, a straight continuation and an entrance to the new segment, using just the initial continuation and entrance for the first activation. Fix ordinary completions for all other pending candidates on these portions, leaving them unused, and answer by the actual formulas there. Each new activation restores the $3/4$ bound by \eqref{eq:exit-loss} and the area estimate following it.

\paragraph{Completion after a prefix.}
For a completion to the end after any allowed prefix, use the same straight continuation estimate through the remaining segments without a new split.
The compatible centers have relative area at least $3/4-o(1)>1/2$ in $\mathcal E_*$,
so Appendix~\ref{app:three-ends} applies.
Such a completion witnesses attainability for this prefix. Fix the current segment's exit for subsequent answers only when an advance is triggered.

\paragraph{The segment count and the induction.}
We have $b_{\mathrm{bad}}\le\rho K_s$. Appendix~\ref{app:three-induction} gives $n^3w\ge\Delta_c/(1+\rho^2)$ and $K_s\Delta_c\ge(1-\rho^2)p$ for large $p$. Thus by \eqref{eq:inner-budget},
\[
 \begin{aligned}
 (K_s-b_{\mathrm{bad}})q_{\mathrm{seg}}
 &\ge(1-\rho)(1-12\rho)^3\frac{1-\rho^2}{1+\rho^2}\,\beta p\\
 &\ge(1-37\rho-2\rho^2)\beta p\ge(1-100\rho)\beta p .
 \end{aligned}
\]
Hence \eqref{eq:advance} holds. Fix the entrance to the first eligible segment before any new test. By \Cref{result:advance}, when a test fills the active segment, fix its exit and the connection to the first eligible successor from the preceding prefix. Answer after making all triggered choices. The candidate and segment threshold rules also apply when the respective threshold is at most one.

All estimates are uniform over $0<\beta\le\beta_{\max}$ for the choices fixed in Appendix~\ref{app:three-induction} and verified in Appendix~\ref{app:three-activation}. Take the minimum of the direct gradient bounds and the maximum of the direct third derivative bounds. The isometry near the support of the inner correction in \eqref{eq:isometric-insertion} preserves them at every depth. All joins agree locally and the end formulas extend to open neighborhoods. Apply the recursion after \eqref{eq:recursive-scales} with the empty-history construction as base. This proves \Cref{result:protected-three}.
\end{proof}

\subsection{The local requirements at the outer scale}
\label{app:three-outer-application}

\begin{proof}[Proof of \Cref{result:three-local}]
We deduce the lemma from \Cref{result:protected-three}.
For $d=3$, \eqref{eq:outer-scales} gives $p=n_{\mathrm{out}}^9$ and $h=n_{\mathrm{out}}^4=p^{4/9}$. Use $x=4/9$ in \eqref{eq:three-scales} and $(U,b_*)=(10^5p,0)$ in Appendix~\ref{app:three-induction}.
At the outer scale take no protected columns and choose $C_0\ge\max\{10^8,K\}$. Then $20h^3\le G-H\le Kh^3$ implies \eqref{eq:three-lines}. For this $C_0$, the strict budget $q_p=c(1+p^{-\nu})p$ covers the prefixes in Section~\ref{sec:local-problem} with $b=c$. Let $(X,Y_1,Y_2)$ denote the physical coordinates and put $t\coloneqq X+Y_1+Y_2$. The linear map $(X,Y_1,Y_2)\mapsto(t,Y_1,Y_2)$ and its inverse have Euclidean operator norms bounded by absolute constants. The induction uses $s=t$ and bounds derivatives in the physical coordinates. Composing with the inverse map gives the strip bounds in $(t,\boldsymbol{Y})$ and transforms each test triple. This conversion is made only at the outer scale. Use the uniform law on $\mathcal{A}_-$ and, for each retained entrance parameter $(\tau,\boldsymbol{I})$ and allowed prefix of new tests, the uniform law on the corresponding $\mathcal{A}_+$. The marginal density of $\boldsymbol{I}$ and the conditional density of $\boldsymbol{E}$ with respect to planar Lebesgue measure are bounded, respectively, by
\[
 \frac{U/8}{\operatorname{vol}_3(\mathcal{A}_-)}
 \le\frac{10\cdot50^2}{9U^2},\qquad
 \frac{1}{\operatorname{vol}_2(\mathcal{A}_+)}\le\frac{32}{U^2}.\qedhere
\]
\end{proof}

\section{Completion of the proof of the main theorem}
\label{app:completion-of-the-main-theorem}

We first verify the local requirements for an arbitrary fixed $K>20$ in the upper bound on $G-H$ in Section~\ref{sec:local-problem}. We then specialize that parameter to finish the higher-dimensional lower bound and combine the bounds across dimensions.

\subsection{Verification of the local requirements}
\label{app:verifying-the-local-requirements}

\begin{proof}[Proof of \Cref{result:local-requirements-all-dimensions}]
Fix $d\ge3$ and $K>20$. For $d\ge4$, apply \Cref{result:straight-local}. Use the uniform law on the retained entrance set and, for each retained entrance and allowed prefix, the uniform law on the corresponding exit set. The volume bounds give the density bounds of Section~\ref{sec:local-problem} for both laws.

For $d=3$, apply \Cref{result:three-local}. Keep the full pair $(\tau,\boldsymbol{I})$ fixed for the answering rule. The entrance law for $\boldsymbol{I}$ is the marginal of the law on the retained pairs $(\tau,\boldsymbol{I})$. Appendix~\ref{app:three-outer-application} verifies the bounds on this marginal and on the exit law for each retained pair and allowed prefix.

In each case the local requirements hold for all sufficiently large $n\in8\mathbb{Z}_{\ge1}$, with the constants and the threshold depending only on $d$ and $K$.
\end{proof}

\subsection{Combining the upper and lower bounds}
\label{app:proof-of-the-main-theorem}

\begin{proof}[Proof of \Cref{result:deterministic-complexity}]
For each fixed $d\ge3$ take $K=K_d$ from \Cref{result:outer-box}. By \Cref{result:local-requirements-all-dimensions}, the local requirements hold for this $K$ and all sufficiently large $n\in8\mathbb{Z}_{\ge1}$. Hence \Cref{result:conditional-query-lower-bound} gives the claimed lower bound.

Combining it with the one- and two-dimensional lower bounds in Appendices~\ref{app:interval-family} and~\ref{app:reading-planar-tests} and the upper bound in Appendix~\ref{app:subdivision-query-count} proves the theorem.
\end{proof}

\addtocontents{toc}{\protect\setcounter{tocdepth}{1}}

\end{document}